\documentclass[11pt]{amsart}
\usepackage{amsmath}
\usepackage{a4wide}
\usepackage[utf8]{inputenc}                
\usepackage{amssymb}
\usepackage{amsopn}
\usepackage{epsfig} 
\usepackage{amsfonts}
\usepackage{latexsym}
\usepackage{amsthm}
\usepackage{enumerate}
\usepackage[UKenglish]{babel}
\usepackage{bm}
\usepackage{verbatim}
\usepackage{color}
\usepackage{pgf}
\usepackage{tikz}
\usepackage{amsthm}
\newtheorem{question}{Question}

\usepackage{mathrsfs} 

 \usepackage{mathtools}
 \usepackage{graphicx} 

\usetikzlibrary{arrows,automata}

\newtheorem{theorem}{Theorem}[section]
\newtheorem{lemma}[theorem]{Lemma}
\newtheorem{proposition}[theorem]{Proposition}

\theoremstyle{definition}

\newtheorem{example}[theorem]{Example}

\theoremstyle{remark}
\newtheorem{remark}[theorem]{Remark}

\numberwithin{equation}{section}

\newcommand{\R}{\ensuremath{\mathbb{R}}}

\newcommand{\N}{\ensuremath{\mathbb{N}}}

\newcommand{\sd}{\mathbf{d}}
\renewcommand{\sc}{\mathbf{c}}

\newcommand{\set}[1]{\left\{#1\right\}}

\newcommand{\f}{\infty}

\newcommand{\om}{\omega}

\newcommand{\si}{\sigma}

\newcommand{\diam}{\operatorname{diam}}
\begin{document}

\title[Survivor sets with a time-dependent forbidden word]
{Survivor sets with a time-dependent forbidden word}

\author[B. Sun]{Beibei Sun}
\address[B. Sun]{College of Mathematics and Statistics, Chongqing University, Chongqing, 401331, P.R.China}
\email{beibeisun9@163.com}

\dedicatory{}


\begin{abstract}
For any integers $m,b\geq2$ and any $\omega=\omega^0\omega^1\cdots\in(\{0,1,\ldots,b-1\}^m)^{\mathbb N_0}$, we consider the survivor set
\begin{equation*}
K^\omega=\left\{\sum_{i=1}^{\infty}\frac{d_i}{b^i}:
(d_i)_{i\ge1}\in\{0,1,\ldots,b-1\}^{\mathbb N},
d_{n+1}\cdots d_{n+m}\ne\omega^n\ \forall n\ge0\right\}.
\end{equation*}
We establish Hausdorff and packing dimension formulas for all $b\ge2$, including the binary case left open by Kong, Sun and Wang (Adv. Math., 2026).
We introduce overlap indicators for the forbidden words and derive a recurrence of order $m$ for the number of admissible words.
This recurrence reduces the order of the matrices in the dimension formulas from $b^{m-1}$ to $m$.
We show that the Hausdorff, packing and Assouad dimensions of $K^\omega$ depend on $\omega$ only through these indicators.
In the binary case, however, the overlap indicators alone need not determine whether the lower dimension is positive.
We characterize when $\dim_L K^\omega=0$ by also considering overlaps between prefixes of length $m-1$.
We obtain formulas for the Assouad and lower dimensions and study their spectra.
 We further establish stability results under sparse and uniformly sparse perturbations of the overlap indicators.
For fixed $b,m\ge2$, we simultaneously prescribe the lower, Hausdorff, packing and Assouad dimensions within an explicit range.
For any $s\in(0,1)$, we construct $s$-Ahlfors regular survivor sets in base $2$ for some $m$.
In both cases, the corresponding sets of sequences $\omega$ have positive Hausdorff dimension.
Finally, we apply our approach to the joint spectral radius of pairs of adjacency matrices, each associated with $k$ forbidden words of length two.
For $k=1$, the finiteness property holds with a maximizing product of length at most two.
Using Li's counterexample (2026), we show that the finiteness property can fail for every sufficiently large $k$.
\end{abstract}


\maketitle
\section{Introduction}

The study of \emph{open dynamical systems} was initiated by Pianigiani and Yorke \cite{Pianigiani-Yorke-1979}.
Let $(X,T)$ be a dynamical system and let $H\subseteq X$ be a \emph{hole}.
The corresponding \emph{survivor set} consists of all points whose forward orbits avoid $H$, i.e.,
\begin{equation*}
K(H):=\{x\in X:T^n(x)\notin H\ \forall n\ge0\}.
\end{equation*}
Much attention has been paid to escape rates and hitting-time statistics \cite{Demers-2005,Demers-Young-2006,Keller-Liverani-2009,Demers-Wright-Young-2012,Bruin-Demers-Todd-2018,Demers-Todd-2021,Demers-Todd-2025}, as well as to the Hausdorff dimension of survivor sets \cite{Urbanski-1986,Glendinning-Sidorov-2015,Koivusalo-Rams-2019}.
For fixed holes, the Hausdorff dimension of survivor sets and the associated bifurcation sets have been studied for $\beta$-transformations \cite{Clark-2016,Kalle-Kong-Langeveld-Li-2020,Baker-Kong-2020,Allaart-Kong-2023,Langeveld-Samuel-2023,Allaart-Kong-2026}, with related results on binary shifts with a hole \cite{Lu-Steiner-Zou-2026}.
Time-dependent holes have also been studied in periodic and random settings \cite{Livorati-Georgiou-Dettmann-Leonel-2014,Bahsoun-Schmeling-Vaienti-2015,Atnip-Froyland-GonzalezTokman-Vaienti-2023}.
In symbolic dynamics, a time-dependent cylinder hole can be described by specifying a forbidden word at each time.

Recently, Kong, Sun and Wang \cite{Kong-Sun-Wang-2026} studied survivor sets with time-dependent forbidden words for $b\geq3$.
They obtained formulas for the Hausdorff and packing dimensions in terms of products of adjacency matrices of order $b^{m-1}$, where $m$ is the length of the forbidden words.
They also established sharp dimension bounds and an intermediate value property, and proved Ahlfors regularity for certain overlap patterns.
Related dimension results for inhomogeneous iterated function systems were obtained in \cite{Kong-Li-Ma-Simon-2026}.

In their final remarks, Kong, Sun and Wang \cite{Kong-Sun-Wang-2026} pointed out that their argument for comparing the numbers of admissible descendants breaks down for $b=2$ and suggested that their main results remain valid in this case.
In this paper, we show that their Hausdorff and packing dimension formulas extend to the binary case, whereas their lower bound for the lower dimension and their Ahlfors regularity result for totally distinct sequences can fail.
We further investigate how the overlap structure of the forbidden words determines the fractal geometry of survivor sets for all $b\ge2$.

For $b\ge3$, the argument in \cite{Kong-Sun-Wang-2026} relies on the uniform comparability of the numbers of admissible descendants of words of the same length, but such comparability can fail for $b=2$.
We overcome this difficulty by establishing a sharp upper bound for descendant counts in terms of their average.

\subsection{Survivor sets with a time-dependent forbidden word}\label{subsec:open-dynamics}

Throughout, let $\N:=\{1,2,3,\ldots\}$ and $\N_0:=\N\cup\{0\}$.
For $k\in\N$, write $\N_{\ge k}:=\N\cap[k,+\infty)$.

Fix $b\in\N_{\geq2}$ and set $D_b:=\{0,1,\ldots,b-1\}$.
For $n\in\N$, let $D_b^n:=\{d_1d_2\cdots d_n:d_i\in D_b~\forall 1\leq i\leq n\}$ and $D_b^*:=\bigcup_{n=1}^\f D_b^n$.
Moreover, let $D_b^\N:=\{(d_i)_{i=1}^\f:d_i\in D_b~\forall i\in\N\}$ denote the set of all infinite sequences over the alphabet $D_b$, and let $\si$ be the left shift map on $D_b^\N$ given by $\si((d_i)_{i=1}^\f)=(d_{i+1})_{i=1}^\f$.
For a finite word $\sd=d_1d_2\cdots d_n\in D_b^*$, we define the \emph{cylinder set} by $\mathcal{C}_\sd:=\{(\omega_i)_{i=1}^\f\in D_b^\N:\omega_i=d_i~\forall 1\leq i\leq n\}$.

Given $m\in\N$, let $\om=\om^0\om^1\cdots\in(D_b^m)^{\N_0}$ with $\om^k=\om_1^k\cdots\om_m^k\in D_b^m$ for all $k\in\N_0$.
We define the \emph{survivor set} of the symbolic dynamical system $(D_b^\N,\si)$ with moving holes $(\mathcal C_{\om^k})_{k\in\N_0}$ by
\begin{equation*}
\Sigma^\om:=\big\{(d_i)_{i=1}^\f\in D_b^\N:\si^k\big((d_i)_{i=1}^\f\big)\notin\mathcal{C}_{\om^k}~\forall k\in\N_0\big\}.
\end{equation*}
Equivalently,
\begin{equation}\label{eq:survivor-set-symbolic}
\Sigma^\om=\big\{(d_i)_{i=1}^\f\in D_b^\N:d_{k+1}d_{k+2}\cdots d_{k+m}\ne\om^k~\forall k\in\N_0\big\}.
\end{equation}
For $k\in\N$, the set of \emph{admissible words} of length $k$ is
\begin{equation}\label{eq:Sigma-k-om-def}
\Sigma_k^\om:=\big\{d_1d_2\cdots d_k:(d_i)_{i=1}^\f\in\Sigma^\om\big\}.
\end{equation}
We set $\Sigma_0^\om:=\{\emptyset\}$, where $\emptyset$ denotes the empty word.

Let $\pi:D_b^\N\to[0,1]$ be the coding map given by $\pi\big((d_i)_{i=1}^\f\big):=\sum_{i=1}^\f d_i b^{-i}$.
For any $\sd\in D_b^*$, write $I_\sd:=\pi(\mathcal C_\sd)$.
The corresponding survivor set in $[0,1]$ is
\begin{equation*}
K^\om:=\pi(\Sigma^\om).
\end{equation*}
Since $\Sigma^\om$ is compact and $\pi$ is continuous, we obtain
\begin{equation}\label{eq:survivor-set-K}
K^\om=\bigcap_{k=1}^\f\bigcup_{\sd\in\Sigma_k^\om}I_\sd.
\end{equation}

For the map $T=T_b:[0,1)\to[0,1)$ given by $T(x)=bx\bmod 1$, the hole at time $k$ is $\mathrm{int}(I_{\om^k})$.
The corresponding dynamical survivor set is
\begin{equation*}
 \widetilde{K}^\om := \big\{ x \in [0,1): T^k(x) \not\in \mathrm{int}(I_{\omega^k}) ~\forall k \in \N_0 \big\}.
\end{equation*}
Every $x\in[0,1]$ that is not a $b$-adic endpoint has a unique $b$-adic expansion $x=\pi(\mathbf d)$ with $\mathbf d\in D_b^\N$.
For such $x$, we have $T^k(x)=\pi(\sigma^k(\mathbf d))$ for all $k\in\N_0$ (cf.~\cite{Lind_Marcus_1995}).
Thus $K^\om$ and $\widetilde K^\om$ can differ only at the countably many $b$-adic endpoints.
Throughout this paper we work with $K^\om$.
The compact set $K^\om$ has empty interior.
When $b=2$, it may have isolated points or even be countable, neither of which is possible for $b\ge3$.

When $m=1$, $K^\om$ is a homogeneous Moran set for $b\ge3$ and degenerates to a singleton for $b=2$.
For results on the Hausdorff, packing, Assouad and lower dimensions of Moran sets, see \cite{Feng-Wen-Wu-97,Li-Li-Miao-Xi-2016,Chen-Wu-Wei-2017}.
The Assouad spectra and generalized Assouad dimensions of homogeneous Moran sets have been studied in \cite{Rutar-2024,Banaji-Rutar-Troscheit-2025}.
See also \cite{GuHouMiao2025,Kaenmaki-Rutar-2025} for related non-autonomous constructions.
Henceforth we assume that $m\ge2$.

For a nonempty bounded set $F\subset\R^n$, we write $\dim_H F$ and $\dim_P F$ for its Hausdorff and packing dimensions and $\underline{\dim}_B F$ and $\overline{\dim}_B F$ for its lower and upper box dimensions (cf.~\cite{Falconer-14}).
When the lower and upper box dimensions agree, we denote their common value by $\dim_B F$.
The lower and Assouad dimensions are denoted by $\dim_L F$ and $\dim_A F$, respectively (cf.~\cite{Fraser-2021}).
For a compact set $F$, these fractal dimensions have the following relation (cf.~\cite[Lemma 2.4.3, Theorem 3.4.3]{Fraser-2021})
\begin{equation}\label{eq:fractal-dimension}
  \begin{aligned}
 \dim_L F &\leq \dim_H F \leq\min\set{\underline{\dim}_B F,\dim_P F}\\
 &\le \max\set{\underline{\dim}_B F,\dim_P F} \le \overline{\dim}_B F\leq \dim_A F.
  \end{aligned}
\end{equation}
Neither $\underline{\dim}_B F$ nor $\dim_P F$ bounds the other in general.

To extend the Hausdorff and packing dimension formulas of \cite{Kong-Sun-Wang-2026} to the binary case, we establish a sharp upper bound for the number of admissible extensions of a given word.
For $k\ge m$, $n\ge1$ and $\sd\in\Sigma_k^\om$, let $\Sigma_{k+n}^\om(\sd)$ denote the set of words in $\Sigma_{k+n}^\om$ with prefix $\sd$.
For a finite set $F$, let $|F|$ denote its cardinality.
For $b\ge3$, Kong, Sun and Wang \cite[Lemma~2.2]{Kong-Sun-Wang-2026} showed that $|\Sigma_{k+n}^\om(\sd)|$ is uniformly comparable to its average $|\Sigma_{k+n}^\om|/|\Sigma_k^\om|$ over $\sd\in\Sigma_k^\om$.
Their proof uses a connecting word $u_1\cdots u_{m-1}$ satisfying
\begin{equation*}
u_i\in D_b\setminus\{\om_m^{k-m+i},\om_1^{k+i-1}\}\quad\forall\,1\le i\le m-1.
\end{equation*}
When $b=2$, such a word need not exist, and the uniform comparison itself can fail.
To overcome this difficulty, we use a matrix argument (see Lemma~\ref{lem:average}) to show that there exists $C_1\ge1$ such that
\begin{equation*}
|\Sigma_{k+n}^\om(\sd)|\le C_1\min\{k+1,n+1\}\frac{|\Sigma_{k+n}^\om|}{|\Sigma_k^\om|}\quad\forall\,k\ge m,\ n\ge1,\ \sd\in\Sigma_k^\om.
\end{equation*}
The factor $\min\{k+1,n+1\}$ is optimal, and in general there is no uniform lower bound comparable to the average (see Remark~\ref{rem:average-optimal}).

To derive a recurrence for $|\Sigma_{k+m}^\om|$, we need to determine how many of the $b|\Sigma_{k+m-1}^\om|$ one-digit extensions end in $\om^k$.
Since each such extension is of the form $\sd\om^k$ with $\sd\in\Sigma_k^\om$, we need only consider earlier forbidden words that overlap with $\om^k$.
For $k\in\N_0$, define the \emph{overlap indicator} $\boldsymbol{\chi}(\omega^k):=(\chi_1(\omega^k),\ldots,\chi_{m-1}(\omega^k))\in\left\{0,1\right\}^{m-1}$ by
\begin{equation}\label{eq:overlap indicator}
\chi_j(\omega^k):=
\begin{cases}
1,& k\geq j\text{ and }\omega_1^k\cdots\omega_{m-j}^k=\omega_{j+1}^{k-j}\cdots\omega_m^{k-j},\\
0,&\text{otherwise},
\end{cases}
\quad  \forall 1\le j\le m-1.
\end{equation}

We derive a recurrence of order $m$ for $|\Sigma_n^\om|$ whose coefficients depend only on $b$ and the overlap indicators (see Lemma~\ref{lem:bound-cardinality}).
For $\boldsymbol x=(x_1,\ldots,x_{m-1})\in\{0,1\}^{m-1}$, define
\begin{equation}\label{eq:A_{m,b}^{(n)}}
A_{m,b}(\boldsymbol x):=
\begin{pmatrix}
b-x_1 & 1 & 0 & \cdots & 0\\
bx_1-x_2 & 0 & 1 & \cdots & 0\\
\vdots & \vdots & \vdots & \ddots & \vdots\\
bx_{m-2}-x_{m-1} & 0 & 0 & \cdots & 1\\
bx_{m-1}-1 & 0 & 0 & \cdots & 0
\end{pmatrix}.
\end{equation}
For $m=2$, the first column consists of $b-x_1$ and $bx_1-1$.
This allows us to reduce the order of the matrices in the dimension formulas of \cite{Kong-Sun-Wang-2026} from $b^{m-1}$ to $m$.

For a real matrix $A=(a_{i,j})$, we use the norm $\| A \|=\sum_{i,j}|a_{i,j}|$.
For a square matrix $A$, let $\rho(A)$ denote its spectral radius.
Throughout, we use the convention $\prod_{i=1}^n A_i=A_1A_2\cdots A_n$.

\begin{theorem}\label{thm:general-result}
For any $m,b\in \N_{\geq 2}$ and any $\om=\om^0\om^1\cdots\in(D_b^m)^{\N_0}$, we have
\begin{equation*}
\dim_H K^\om=\underline{\dim}_B K^\om =\liminf_{n\to\infty}\frac{\log|\Sigma_n^\om|}{n\log b} =\liminf_{n\to\infty} \frac{\log\left\|\prod_{i=1}^n A_{m,b}(\boldsymbol{\chi}(\omega^i))\right\|}{n\log b},
\end{equation*}
and
\begin{equation*}
\dim_P K^\om=\overline{\dim}_B K^\om =\limsup_{n\to\infty}\frac{\log|\Sigma_n^\om|}{n\log b} =\limsup_{n\to\infty} \frac{\log\left\|\prod_{i=1}^n A_{m,b}(\boldsymbol{\chi}(\omega^i))\right\|}{n\log b}.
\end{equation*}
\end{theorem}

The Assouad and lower dimensions describe the local scaling properties of fractal sets \cite{Fraser-2014,Kaenmaki-Rutar-2025}.
When $b=2$, any admissible word of length $k+m-1$ ending in $\om_1^k\cdots\om_{m-1}^k$ must be followed by $1-\om_m^k$.
To determine whether arbitrarily many consecutive digits can be forced in this way, we also consider overlaps between the prefixes of length $m-1$.

Let $\mathbf 1^n:=(1,\ldots,1)\in\mathbb N^{n}$ and $\mathbf 0^n:=(0,\ldots,0)\in\mathbb N_0^{n}$ for $n\in \N$.
For $k\in\N_0$, write $\omega^k_{-}:=\omega_1^k\cdots\omega_{m-1}^k$.
Let $\omega_{-}:=\omega^0_{-}\omega^1_{-}\cdots\in(D_b^{m-1})^{\N_0}$.
The indicator $\boldsymbol\chi(\omega^k_{-})$ is computed from this truncated sequence.
When $m=2$, both $\boldsymbol\chi(\omega^k_{-})$ and $\mathbf1^0$ are understood as empty vectors.
A sequence $\om\in(D_b^m)^{\N_0}$ is called \emph{bad} if $b=2$ and the set
\begin{equation*}
\left\{ j\in\mathbb N_{\ge m} : \boldsymbol{\chi}(\omega^j)=\mathbf 0^{m-1} \ \text{and}\ \boldsymbol{\chi}\bigl(\omega^j_{-}\bigr)=\mathbf 1^{m-2} \right\}
\end{equation*}
contains arbitrarily long consecutive integers.

For a nonempty compact set $F\subseteq[0,1]$ and $0<\theta<1$, let $\dim_L^\theta F$ and $\dim_A^\theta F$ denote the lower and Assouad spectra of $F$, respectively (cf.~\cite{Fraser-Yu-2018}).
The spectra are obtained by restricting the two covering scales to $r=R^{1/\theta}$ with $0<R<1$.
The following theorem gives formulas for the Assouad and lower dimensions of $K^\om$ and characterizes when $\dim_L K^\om=0$.

\begin{theorem}\label{thm:local-dimension-spectra}
For any $m,b\in \N_{\geq 2}$ and any $\om\in(D_b^m)^{\N_0}$, we have
\begin{equation*}
\dim_A K^\om =\lim_{n\to\infty}\sup_{k\ge m} \frac{\log\bigl(|\Sigma_{k+n}^\om|/|\Sigma_k^\om|\bigr)}{n\log b} =\lim_{n\to\infty}\sup_{k\ge m} \frac{\log\left\|\prod_{i=k+1}^{k+n} A_{m,b}(\boldsymbol{\chi}(\omega^i))\right\|}{n\log b}.
\end{equation*}
Moreover, for any $0<\theta<1$, we have
\begin{equation*}
\dim_A^\theta K^\om=\limsup_{k\to\infty} \frac{\log\bigl( |\Sigma_{\lceil k/\theta\rceil}^\om| /|\Sigma_k^\om|\bigr)} {(\lceil k/\theta\rceil-k)\log b}=\limsup_{k\to\infty} \frac{\log\left\| \prod_{i=k+1}^{\lceil k/\theta\rceil} A_{m,b}(\boldsymbol{\chi}(\omega^i))\right\|} {(\lceil k/\theta\rceil-k)\log b}.
\end{equation*}

We have $\dim_L K^\om=0$ if and only if $\om$ is a bad sequence.
If $\om$ is not bad, then
\begin{equation*}
\dim_L K^\om =\lim_{n\to\infty}\inf_{k\ge m} \frac{\log\bigl(|\Sigma_{k+n}^\om|/|\Sigma_k^\om|\bigr)}{n\log b} =\lim_{n\to\infty}\inf_{k\ge m} \frac{\log\left\|\prod_{i=k+1}^{k+n} A_{m,b}(\boldsymbol{\chi}(\omega^i))\right\|}{n\log b},
\end{equation*}
and, for any $0<\theta<1$, we have
\begin{equation*}
\dim_L^\theta K^\om=\liminf_{k\to\infty} \frac{\log\bigl( |\Sigma_{\lceil k/\theta\rceil}^\om| /|\Sigma_k^\om|\bigr)} {(\lceil k/\theta\rceil-k)\log b}=\liminf_{k\to\infty} \frac{\log\left\| \prod_{i=k+1}^{\lceil k/\theta\rceil} A_{m,b}(\boldsymbol{\chi}(\omega^i))\right\|} {(\lceil k/\theta\rceil-k)\log b}.
\end{equation*}
\end{theorem}

For a bad sequence, the lower spectrum may attain its maximal possible value for every $0<\theta<1$, even though the lower dimension vanishes.
Indeed, for $b=m=2$, there exists a bad sequence $\om$ such that
\begin{equation*}
\dim_L K^\om=0\quad\text{and}\quad\dim_L^\theta K^\om=\dim_A^\theta K^\om=\frac{\log\lambda_{2,2}}{\log2}\quad\forall\,0<\theta<1,
\end{equation*}
where $\lambda_{2,2}=(1+\sqrt5)/2$ (see Example~\ref{ex:bad-lower-spectrum}).

The following sharp bounds extend those of \cite{Kong-Sun-Wang-2026} to $b=2$, except that the lower bound for $\dim_L K^\om$ may fail when $\om$ is bad.

\begin{theorem}\label{thm:dimension-bounds}
For any $m,b\in\N_{\ge2}$, let $\lambda_{m,b},\eta_{m,b}$ be the largest real roots of $x^m-(b-1)(x^{m-1}+x^{m-2}+\cdots+x+1)=0$ and $x^m-bx^{m-1}+1=0$, respectively.
For any $\om\in(D_b^m)^{\N_0}$,
\begin{equation*}
\frac{\log\eta_{m,b}}{\log b} \le\dim_H K^\om\le\dim_P K^\om\le\dim_A K^\om \le\frac{\log\lambda_{m,b}}{\log b}.
\end{equation*}
Moreover, if $\om$ is not bad, then $\dim_L K^\om\geq\frac{\log\eta_{m,b}}{\log b}$.
\end{theorem}

For $s\ge0$, recall that a nonempty compact set $F\subset\R^n$ is \emph{$s$-Ahlfors regular} if there exists a constant $c\ge1$ such that for all $x\in F$ and all $0<r<1$,
\begin{equation*}
c^{-1} r^s \le \mathcal{H}^s\big( F \cap B(x,r) \big) \le c r^s,
\end{equation*}
where $\mathcal{H}^s$ is the $s$-dimensional Hausdorff measure, and $B(x,r)$ is the closed ball centered at $x$ with radius $r$.
If $F$ is $s$-Ahlfors regular, then all the dimensions in \eqref{eq:fractal-dimension} are equal to $s$.

Kong, Sun and Wang \cite{Kong-Sun-Wang-2026} proved Ahlfors regularity for specific periodic overlap patterns.
For arbitrary eventually periodic sequences of overlap indicators, we show that $K^\om$ is Ahlfors regular if and only if $\dim_L K^\om>0$.

\begin{theorem}\label{thm:H=P=B=AOPup}
Let $p,n_0\in\N$ and $\om=\om^0\om^1\cdots\in(D_b^m)^{\N_0}$ satisfy $\boldsymbol{\chi}(\omega^{k+p})=\boldsymbol{\chi}(\omega^k)$ for all $k\ge n_0$.
Then
\begin{equation*}
\dim_H K^\om=\dim_A K^\om=\frac{\log\rho\left(\prod_{i=1}^p A_{m,b}(\boldsymbol{\chi}(\omega^{n_0+i}))\right)}{p\log b}.
\end{equation*}
Moreover, $K^\om$ is Ahlfors regular if and only if $\om$ is not bad.
\end{theorem}

\begin{remark}
For $n_0\in\N$, let $\omega\in(D_2^2)^{\N_0}$ satisfy $\boldsymbol{\chi}(\omega^k)=\mathbf0^1$ for all $k\geq n_0$.
By Theorem \ref{thm:H=P=B=AOPup},
\begin{equation*}
\dim_A K^\om =\frac{\log\rho(A_{2,2}(\mathbf0^1))}{\log2}=0.
\end{equation*}
In fact, $K^\om$ is countable.
Indeed, $1-\omega^{k-1}_2=\omega^k_1$ for all $k\geq n_0$.
For any $\left(d_i\right)_{i=1}^{\infty}\in\Sigma^\omega$, if $d_k=\omega^{k-1}_1$ for some $k\geq n_0$, then $d_{k+1}=1-\omega^{k-1}_2=\omega^k_1$.
Applying this argument repeatedly, we obtain $d_i=\omega^{i-1}_1$ for all $i\geq k$ whenever $k\geq n_0$ and $d_k=\omega^{k-1}_1$.
Consequently,
\begin{equation*}
\left(|d_i-\omega^{i-1}_1|\right)_{i=n_0}^{\infty} \in\{1^n0^\infty:n\in\N_0\}\cup\{1^\infty\}.
\end{equation*}
Hence $\Sigma^\omega$, and therefore $K^\om$, is countable.
\end{remark}

We next study the stability of dimensions and dimension spectra under sparse and uniformly sparse perturbations of the overlap indicators.

\begin{theorem}\label{thm:invariance of dimensions}
For any $\om,\tau\in(D_b^m)^{\mathbb N_0}$, define
\begin{equation*}
\Gamma_{k,k+n}(\om,\tau):=\#\left\{k\le i\le k+n:\boldsymbol\chi(\om^i)\ne\boldsymbol\chi(\tau^i)\right\}\quad\forall\, k,n\in\N.
\end{equation*}
\begin{enumerate}[\rm(i)]
\item If $\lim_{n\to\infty}\frac{1}{n}\Gamma_{1,n}(\om,\tau)=0$, then
\begin{equation*}
\dim_H K^\om=\dim_H K^\tau,\quad \dim_P K^\om=\dim_P K^\tau,\quad \dim_A^\theta K^\om=\dim_A^\theta K^\tau\quad(0<\theta<1).
\end{equation*}
Moreover, if neither $\om$ nor $\tau$ is bad, then $\dim_L^\theta K^\om=\dim_L^\theta K^\tau$ for all $0<\theta<1$.
\item If $\lim_{n\to\infty}\sup_{k\ge1}\frac{1}{n}\Gamma_{k,k+n}(\om,\tau)=0$, then $\dim_A K^\om=\dim_A K^\tau$.
Moreover, if neither $\om$ nor $\tau$ is bad, then $\dim_L K^\om=\dim_L K^\tau$.
\end{enumerate}
\end{theorem}

\begin{remark}
Theorem~\ref{thm:invariance of dimensions} implies that the overlap indicators determine the Hausdorff, packing and Assouad dimensions.
The conclusion about the lower dimension in part~{\rm(ii)} can fail if one sequence is bad and the other is not, even when their overlap indicators agree at every position.
Let $\om=\om^0\om^1\cdots,\tau=\tau^0\tau^1\cdots \in(D_2^3)^{\mathbb N_0}$ be defined by $\om^k=001$ and $\tau^k=011$ for all $k\in\N_0$.
Then $\boldsymbol\chi(\om^k)=\boldsymbol\chi(\tau^k)=\mathbf0^2$ for all $k\in\N_0$.
By Lemma \ref{lem:bound-cardinality}, it is easy to check that $|\Sigma_n^\om|=|\Sigma_n^\tau|$ for all $n\in\N$.
However,
\begin{equation*}
\boldsymbol\chi(\omega^k_{-})=\mathbf1^1, \qquad \boldsymbol\chi(\tau^k_{-})=\mathbf0^1 \quad\forall k\in\N.
\end{equation*}
Thus $\om$ is bad, whereas $\tau$ is not bad.
By Theorem~\ref{thm:local-dimension-spectra}, we have $\dim_L K^\om=0<\dim_L K^\tau$.
Since both sequences of overlap indicators are constant, Theorem~\ref{thm:H=P=B=AOPup} also shows that $K^\tau$ is Ahlfors regular whereas $K^\om$ is not.
\end{remark}

For fixed $b\ge3$ and $m\ge2$, Kong, Sun and Wang \cite{Kong-Sun-Wang-2026} constructed Ahlfors regular survivor sets whose dimensions form a dense subset of the interval in Theorem~\ref{thm:dimension-bounds}.
For every $s\in(0,1)$, we construct $s$-Ahlfors regular survivor sets in base $2$ by choosing a suitable $m$.
For fixed $b,m\ge2$, we also extend their intermediate value property by prescribing the lower, Hausdorff, packing and Assouad dimensions simultaneously.
We equip $(D_b^m)^{\N_0}$ with the metric
\begin{equation}\label{eq:metric-varrho}
\varrho(\om,\tau) =b^{-m\cdot\inf\{k\in\N_0:\omega^k\ne\tau^k\}} \quad\text{for}\quad \om=\om^0\om^1\cdots,\; \tau=\tau^0\tau^1\cdots\in(D_b^m)^{\N_0},
\end{equation}
with the conventions $\inf\emptyset=+\infty$ and $b^{-\infty}=0$.

\begin{theorem}\label{thm:intermediate value}
\begin{enumerate}[{\rm(i)}]
\item For any $s\in(0,1)$, there exists $m\in \N_{\ge2}$ such that
\begin{equation*}
\dim_H\left\{\omega\in(D_2^m)^{\mathbb N_0}: K^\omega\text{ is }s\text{-Ahlfors regular}\right\} \ge\frac1m.
\end{equation*}

\item For any $m,b\in \N_{\ge2}$ and any $\frac{\log\eta_{m,b}}{\log b} \le s_L\le s_H\le s_P\le s_A \le\frac{\log\lambda_{m,b}}{\log b}$, we have
\begin{equation*}
\dim_H\left\{\om\in(D_b^m)^{\N_0}:
\begin{aligned}
&\dim_L K^\omega=s_L,\quad \dim_H K^\omega=s_H,\\
&\dim_P K^\omega=s_P,\quad \dim_A K^\omega=s_A
\end{aligned}
\right\}\ge\frac1m.
\end{equation*}
\end{enumerate}
\end{theorem}

\subsection{The finiteness property of the joint spectral radius}\label{subsec:joint-spectral-radius}

The matrix products associated with time-dependent forbidden words are also related to the finiteness property of the joint spectral radius.
For a nonempty finite family $\mathcal M=\{M_1,M_2,\ldots,M_q\}$ of square matrices of the same order, Rota and Strang \cite{Rota-Strang-1960} introduced the \emph{joint spectral radius}
\begin{equation*}
\widehat\rho(\mathcal M) =\lim_{n\to\infty} \max_{i_1,i_2,\ldots,i_n\in\{1,2,\ldots,q\}} \|M_{i_1}M_{i_2}\cdots M_{i_n}\|^{1/n}.
\end{equation*}
The family $\mathcal M$ has the \emph{finiteness property} if there exist $n\in\N$ and $i_1,i_2,\ldots,i_n\in\{1,2,\ldots,q\}$ such that $\widehat\rho(\mathcal M) =\rho(M_{i_1}M_{i_2}\cdots M_{i_n})^{1/n}$.
Lagarias and Wang \cite{Lagarias-Wang-1995} conjectured that every nonempty finite family of real square matrices of a common order has the finiteness property.
Although this conjecture fails in general \cite{Bousch-Mairesse-2002,Hare-Morris-Sidorov-Theys-2011}, the finiteness property has been established for all pairs of binary matrices of orders $2$ and $3$ by Jungers and Blondel \cite{Jungers-Blondel-2008} and Mejstrik \cite{Mejstrik-2022}, respectively.
Du \cite{Du-2026} proposed a candidate counterexample to the finiteness conjecture for rational matrices.
Li \cite{Li-2026} subsequently disproved the conjecture for pairs of binary matrices.

We now relate the finiteness property of pairs of binary matrices to forbidden words.
For any $\mathcal F\subseteq D_b^m$, let $X_{\mathcal F}$ be the corresponding shift of finite type \cite{Lind_Marcus_1995}.
For $u,v\in D_b^{m-1}$, define the adjacency matrix $A_{\mathcal F}$ by
\begin{equation}\label{eq:adjacency}
(A_{\mathcal F})_{u,v}=
\begin{cases}
1,&u_2\cdots u_{m-1}=v_1\cdots v_{m-2},\quad u_1\cdots u_{m-1}v_{m-1}\notin\mathcal F,\\
0,&\text{otherwise}.
\end{cases}
\end{equation}
Thus $A_{\mathcal F}$ is a $b^{m-1}\times b^{m-1}$ binary matrix.
In particular, when $m=2$, we have $(A_{\mathcal F})_{i,j}=1$ if $ij\notin\mathcal F$ and $0$ otherwise.
Hence $\{A_{\mathcal F}:\mathcal F\subseteq D_b^2\} =\{0,1\}^{b\times b}$.
Therefore, every binary square matrix of order at least two can be represented as the adjacency matrix associated with a set of forbidden words of length two.
Jungers and Blondel \cite[Theorem 4]{Jungers-Blondel-2008} proved that the finiteness property for all finite families of  nonnegative rational matrices is equivalent to that for all pairs of binary matrices.
The following theorem shows that one may further restrict attention to pairs of sets of forbidden words of equal cardinality.

\begin{theorem}\label{thm:finiteness-property}
The following assertions are equivalent.
\begin{enumerate}[\rm(i)]
\item For any $d\in\N$ and $\mathcal A\subseteq\mathbb Q_{\ge0}^{d\times d}$ with $0<|\mathcal A|<\infty$, $\mathcal A$ has the finiteness property.

\item For any $d\in\N_{\ge2}$ and $B_0,B_1\in\{0,1\}^{d\times d}$, $\{B_0,B_1\}$ has the finiteness property.

\item There exists $m\in\N_{\ge2}$ such that $\{A_{\mathcal F_0},A_{\mathcal F_1}\}$ has the finiteness property for all $b\in\N_{\ge2}$ and $\mathcal F_0,\mathcal F_1\subseteq D_b^m$ with $|\mathcal F_0|=|\mathcal F_1|$.
\end{enumerate}
\end{theorem}

By Li's counterexample \cite{Li-2026}, assertion {\rm(ii)} is false.
Thus, for any $m\in\N_{\ge2}$, there exist $b\in\N_{\ge2}$ and $\mathcal F_1,\mathcal F_2\subseteq D_b^m$ with $|\mathcal F_1|=|\mathcal F_2|$ such that $\{A_{\mathcal F_1},A_{\mathcal F_2}\}$ does not have the finiteness property.

The system studied in this paper forbids a single word at each step.
By the path-counting argument in \cite[Lemma 2.3]{Kong-Sun-Wang-2026}, admissible words of length $n+m-1$ are in one-to-one correspondence with directed paths counted by the matrix product $A_{\{\omega^0\}}\cdots A_{\{\omega^{n-1}\}}$.
Consequently,
\begin{equation*}
|\Sigma_{n+m-1}^\omega| =\left\|A_{\{\omega^0\}}\cdots A_{\{\omega^{n-1}\}}\right\| \quad\forall n\in\N.
\end{equation*}
We will show that the same counts satisfy a recurrence governed by the $m\times m$ matrices $A_{m,b}(\boldsymbol x)$ defined in \eqref{eq:A_{m,b}^{(n)}}.
Kong, Sun and Wang \cite[Theorem 1.13]{Kong-Sun-Wang-2026} established the finiteness property for the family $\{A_{\{\mathbf d\}}:\mathbf d\in D_b^m\}$ when $b\ge3$.
We consider pairs of adjacency matrices, each associated with a single forbidden word.
\begin{theorem}\label{thm:FPb=2}
For any $b\in\N_{\ge2}$ and any $\omega^0,\omega^1\in D_b^2$, we have
\begin{equation*}
\widehat\rho(\{A_{\{\omega^0\}},A_{\{\omega^1\}}\}) =\max\left\{ \rho(A_{\{\omega^0\}}),\rho(A_{\{\omega^1\}}), \rho(A_{\{\omega^0\}}A_{\{\omega^1\}})^{1/2} \right\}.
\end{equation*}
\end{theorem}

To prove Theorem~\ref{thm:FPb=2}, we consider a more general setting in Section~\ref{sec:proof-FP}.
Let $\mathcal F_1,\mathcal F_2\subseteq D_b^2$ with $|\mathcal F_1|=|\mathcal F_2|=k$.
Using the overlaps between forbidden words, we express the spectral radius of any product of $A_{\mathcal F_1}$ and $A_{\mathcal F_2}$ as that of a cyclic product of matrices of order $k+1$, independent of $b$ (see Proposition~\ref{prop:finite-overlap}).
For every sufficiently large $k$, however, we adapt Li's counterexample \cite{Li-2026} to construct, for some $b\ge2$, a pair $\{A_{\mathcal F_1},A_{\mathcal F_2}\}$ without the finiteness property.

\section{Dimensions and spectra of $K^\om$}\label{sec:dimension-K}
In this section, we prove Theorems~\ref{thm:general-result} and \ref{thm:local-dimension-spectra}, which give formulas for the dimensions and dimension spectra of $K^\om$.
Note that $m,b\in\N_{\ge2}$.
For a sequence $\om=\om^0\om^1\cdots\in(D_b^m)^{\N_0}$, recall the definitions of $\Sigma^\om$ and $\Sigma_k^\om$ from \eqref{eq:survivor-set-symbolic} and \eqref{eq:Sigma-k-om-def}, and one can easily check that
\begin{equation*}
\Sigma_k^\om=
\begin{cases}
D_b^k,&1\le k<m,\\
\{d_1d_2\cdots d_k\in D_b^k:d_{i+1}d_{i+2}\cdots d_{i+m}\ne\om^i\text{ for all }0\le i\le k-m\},&k\ge m.
\end{cases}
\end{equation*}
For any $k,n\in\N_0$ and any $\sc\in\Sigma_k^\om$, let
\begin{equation}\label{eq:Gsc}
\Sigma_{k+n}^\om(\sc):=\{d_1d_2\cdots d_{k+n}\in\Sigma_{k+n}^\om:d_1d_2\cdots d_k=\sc\}.
\end{equation}
In particular, $\Sigma_n^\om(\emptyset)=\Sigma_n^\om$ for $n\in \N_0$.
By the same argument as in \cite[Lemma 3.2]{Kong-Sun-Wang-2026}, we have
\begin{equation}\label{eq:upperandlower}
b|\Sigma_n^\omega|-|\Sigma_{n-m+1}^\omega| \le|\Sigma_{n+1}^\omega| \le(b-1)\sum_{j=0}^{m-1}|\Sigma_{n-j}^\omega| \quad\forall n\ge m-1.
\end{equation}

By taking into account the overlap indicators, we obtain an exact recurrence relation valid for arbitrary sequences of forbidden words.
Moreover, the same recurrence holds for the numbers of admissible descendants of any fixed admissible word.

\begin{lemma}\label{lem:bound-cardinality}
Let $\om=\om^0\om^1\cdots\in(D_b^m)^{\N_0}$.
For any $k,n\in\N_0$ with $n\ge k$ and any $\sd\in\Sigma_k^\om$,
\begin{equation*}
  \begin{aligned}
|\Sigma_{n+m}^\om(\sd)| &=(b-\chi_1(\omega^n))|\Sigma_{n+m-1}^\om(\sd)|+\sum_{j=2}^{m-1}(b\chi_{j-1}(\omega^n)-\chi_j(\omega^n))|\Sigma_{n+m-j}^\om(\sd)|\\
&\quad +(b\chi_{m-1}(\omega^n)-1)|\Sigma_n^\om(\sd)|.
     \end{aligned}
\end{equation*}
In particular, taking $k=0$ and $\mathbf d=\emptyset$, we obtain for any $n\in\N_0$
\begin{equation*}
|\Sigma_{n+m}^{\omega}| =(b-\chi_1(\omega^n))|\Sigma_{n+m-1}^{\omega}| +\sum_{j=2}^{m-1}(b\chi_{j-1}(\omega^n)-\chi_j(\omega^n))|\Sigma_{n+m-j}^{\omega}| +(b\chi_{m-1}(\omega^n)-1)|\Sigma_n^{\omega}| .
\end{equation*}
The sums are empty when $m=2$.
\end{lemma}

\begin{proof}
Fix $k\in\N_0$ and $\mathbf d\in\Sigma_k^\omega$.
For any $n\ge\max\{k+1,m\}$, let
\begin{equation*}
H_n^\omega(\mathbf d):= \left\{ d_1d_2\cdots d_n\in D_b^n: d_1d_2\cdots d_{n-1}\in\Sigma_{n-1}^\omega(\mathbf d), \quad d_{n-m+1}d_{n-m+2}\cdots d_n=\omega^{n-m} \right\}.
\end{equation*}
Then $H_n^\omega(\mathbf d)\cap\Sigma_n^\omega(\mathbf d) =\emptyset$.
For any $d_1d_2\cdots d_n\in \Sigma_n^\omega(\mathbf d)\cup H_n^\omega(\mathbf d)$, we have $d_1d_2\cdots d_{n-1}\in \Sigma_{n-1}^\omega(\mathbf d)$ and $d_n\in D_b$.
Conversely, for any $d_1d_2\cdots d_{n-1}\in \Sigma_{n-1}^\omega(\mathbf d)$ and any $d_n\in D_b$, if $d_{n-m+1}d_{n-m+2}\cdots d_n \neq \omega^{n-m}$, then $d_1d_2\cdots d_n\in\Sigma_n^\omega(\mathbf d)$; otherwise, we have $d_1d_2\cdots d_n\in H_n^\omega(\mathbf d)$.
Therefore, $\Sigma_{n-1}^\omega(\mathbf d)\times D_b =\Sigma_n^\omega(\mathbf d)\cup H_n^\omega(\mathbf d)$.
Since $H_n^\omega(\mathbf d)\cap\Sigma_n^\omega(\mathbf d) =\emptyset$, we have
\begin{equation}\label{eq:2nSIGn=SIGn+1+Hn+1}
b|\Sigma_{n-1}^\omega(\mathbf d)| =|\Sigma_n^\omega(\mathbf d)| +|H_n^\omega(\mathbf d)| \quad\forall n\ge\max\{k+1,m\}.
\end{equation}

For any $n\ge k$ and $c_1c_2\cdots c_n\in\Sigma_n^\omega(\mathbf d)$, write $c_1c_2\cdots c_{n+m} =c_1c_2\cdots c_n\omega^n$.
Define
\begin{equation*}
j:=\min\left\{ 0\le i\le n: c_{i+1}c_{i+2}\cdots c_{i+m}=\omega^i \right\}.
\end{equation*}
It follows that $j+m\ge\max\{m,n+1\}\ge\max\{m,k+1\}$ and $c_{i+1}c_{i+2}\cdots c_{i+m}\neq\omega^i$ for all $0\le i<j$.
Therefore, $c_1c_2\cdots c_{j+m}\in H_{j+m}^\omega(\mathbf d)$.
If $j<n$, we have $\omega_1^n\cdots\omega_{m-n+j}^n =c_{n+1}\cdots c_{j+m} =\omega_{n-j+1}^{j}\cdots\omega_m^{j}$, that is, $\chi_{n-j}(\omega^n)=1$.
Conversely, for any \(\max\{0,n-m+1\}\le j\le n\) and $c_1c_2\cdots c_{j+m}\in H_{j+m}^\omega(\mathbf d)$, we have \(c_{j+1}c_{j+2}\cdots c_{j+m}=\omega^j\) and \(c_{i+1}c_{i+2}\cdots c_{i+m}\ne\omega^i\) for all \(0\le i<j\).
Since $n\le j+m-1$, it follows that $c_1c_2\cdots c_n\in\Sigma_n^\omega(\mathbf d)$.
If $j=n$, then $c_1c_2\cdots c_{n+m} =c_1c_2\cdots c_n\omega^n$; if $j<n$ and $\chi_{n-j}(\omega^n)=1$, then $c_{n+1}\cdots c_{j+m} =\omega_{n-j+1}^{j}\cdots\omega_m^{j} =\omega_1^n\cdots\omega_{m-n+j}^n$ and hence $c_1c_2\cdots c_{j+m} \omega_{m-n+j+1}^n\cdots\omega_m^n =c_1c_2\cdots c_n\omega^n$.

By the uniqueness of $j$, it follows that
\begin{equation*}
  \begin{aligned}
|\Sigma_n^\omega(\mathbf d)|&=|H_{n+m}^\omega(\mathbf d)| +\sum_{j=\max\{0,n-m+1\}}^{n-1} \chi_{n-j}(\omega^n)|H_{j+m}^\omega(\mathbf d)|\\
&=|H_{n+m}^\omega(\mathbf d)| +\sum_{j=1}^{\min\{n,m-1\}} \chi_j(\omega^n)|H_{n+m-j}^\omega(\mathbf d)|.
  \end{aligned}
\end{equation*}
Since $\chi_j(\omega^n)=0$ for $n<j\le m-1$ by \eqref{eq:overlap indicator}, it follows from \eqref{eq:2nSIGn=SIGn+1+Hn+1} that
\begin{equation*}
|\Sigma_n^\omega(\mathbf d)| =b|\Sigma_{n+m-1}^\omega(\mathbf d)| -|\Sigma_{n+m}^\omega(\mathbf d)| +\sum_{j=1}^{m-1}\chi_j(\omega^n) \left( b|\Sigma_{n+m-j-1}^\omega(\mathbf d)| -|\Sigma_{n+m-j}^\omega(\mathbf d)| \right),
\end{equation*}
completing the proof.
\end{proof}

For any $m,b\in \N_{\ge2}$, by the same argument as in \cite[Lemma 2.1]{Kong-Sun-Wang-2026}, we have
\begin{equation}\label{eq:b-1leqn+1leqb}
(b-1)|\Sigma_n^\omega| \le|\Sigma_{n+1}^\omega| \le b|\Sigma_n^\omega| \quad\forall n\in\N_0,
\end{equation}
and
\begin{equation}\label{eq:b-1leqn+1leqb-sd}
(b-1)|\Sigma_n^\om(\sd)|\le|\Sigma_{n+1}^\om(\sd)|\le b|\Sigma_n^\om(\sd)|\quad\forall n\ge k\ge0,\quad\forall\sd\in\Sigma_k^\om.
\end{equation}
Moreover, if $(m,b)\ne(2,2)$, then
\begin{equation}\label{eq:uniform-step-growth}
\frac32|\Sigma_n^\om| \le|\Sigma_{n+1}^\om| \le b|\Sigma_n^\om| \quad\forall n\in\N_0.
\end{equation}
Indeed, for $b\ge3$, this follows from \eqref{eq:b-1leqn+1leqb}.
For $b=2$ and $m\ge3$, we prove the lower bound in \eqref{eq:uniform-step-growth} by induction on $n$.
For $0\le n<m-1$, we have $|\Sigma_{n+1}^\om|=2|\Sigma_n^\om|$.
For $n\ge m-1$, assuming that the lower bound holds for all $0\le i<n$, by \eqref{eq:upperandlower} we obtain
\begin{equation*}
\frac{|\Sigma_{n+1}^\om|}{|\Sigma_n^\om|} \ge2-\frac{|\Sigma_{n-m+1}^\om|}{|\Sigma_n^\om|} =2-\prod_{i=n-m+1}^{n-1} \frac{|\Sigma_i^\om|}{|\Sigma_{i+1}^\om|} \ge2-\left(\frac23\right)^{m-1} \ge\frac32.
\end{equation*}
This completes the induction.

For  any $\boldsymbol x=(x_1,\ldots,x_{m-1}) \in \{0,1\}^{m-1}$, define $  \widetilde A_{m,b}(\boldsymbol x):=T_m^{-1}A_{m,b}(\boldsymbol x)T_m $, where
\begin{equation}\label{eq:T}
T_m=\begin{pmatrix}
1&0&\cdots&0\\
-1&1&\ddots&\vdots\\
0&\ddots&\ddots&0\\
0&\cdots&-1&1
\end{pmatrix}_{m\times m}, \quad
T_m^{-1}=
\begin{pmatrix}
1&0&\cdots&0\\
1&1&\ddots&\vdots\\
\vdots&\vdots&\ddots&0\\
1&1&\cdots&1
\end{pmatrix}.
\end{equation}
Then, by \eqref{eq:A_{m,b}^{(n)}} and \eqref{eq:T},
\begin{equation}\label{eq:B}
\widetilde A_{m,b}(\boldsymbol x)=
\begin{pmatrix}
b-1-x_1 &1&0&\cdots&0&0\\
b-1+(b-1)x_1 -x_2 &0&1&\ddots&\vdots&\vdots\\
\vdots&\vdots&\ddots&\ddots&0&0\\
\displaystyle b-1+(b-1)\sum_{j=1}^{m-3}x_j -x_{m-2} &0&\cdots&0&1&0\\
\displaystyle b-1+(b-1)\sum_{j=1}^{m-2}x_j -x_{m-1} &0&\cdots&0&0&1\\
\displaystyle b-2+(b-1)\sum_{j=1}^{m-1}x_j &0&\cdots&0&0&1
\end{pmatrix}_{m\times m}.
\end{equation}
For $m=2$, the first column consists of $b-1-x_1$ and $b-2+(b-1)x_1$.
Since $b\ge2$ and $x_j \in\{0,1\}$, we have $\widetilde A_{m,b}(\boldsymbol x)\ge0$, where the inequality is understood entrywise.
Note that $1\leq \|T_m\|,\|T_m^{-1}\|\leq m^2$.
Then for $k\in \N_0$ and $n\in \N$, we obtain
\begin{equation}\label{eq:conjugate-products}
m^{-4}\left\|\prod_{i=k+1}^{k+n}\widetilde A_{m,b}(\boldsymbol{\chi}(\omega^i))\right\| \le \left\|\prod_{i=k+1}^{k+n}A_{m,b}(\boldsymbol{\chi}(\omega^i))\right\| \le m^4\left\|\prod_{i=k+1}^{k+n}\widetilde A_{m,b}(\boldsymbol{\chi}(\omega^i))\right\|.
\end{equation}

For $k,n\in\N_0$ and $\sd\in\Sigma_k^\om$, write 
\begin{equation}\label{eq:Nsd}
\mathbf N_{k+n}^\om(\sd)=(|\Sigma_{k+n+m}^\om(\sd)|,|\Sigma_{k+n+m-1}^\om(\sd)|,\ldots,|\Sigma_{k+n+1}^\om(\sd)|).
\end{equation}
In particular, we write 
\begin{equation}\label{eq:N}
\mathbf N_n^\om=\mathbf N_n^\om(\emptyset)=(|\Sigma_{n+m}^\om|,|\Sigma_{n+m-1}^\om|,\ldots,|\Sigma_{n+1}^\om|)\quad \forall n\in\N_0.
\end{equation}
For $\mathbf v=(v_1,\ldots,v_n)\in\R^n$ or $\mathbb C^n$, let $\|\mathbf v\|:=\sum_{i=1}^n|v_i|$.
By Lemma \ref{lem:bound-cardinality}, we have 
\begin{equation*}\label{eq:Nsd=NksdA}
  \mathbf N_{k+n}^\om(\sd)=\mathbf N_k^\om(\sd)\prod_{i=k+1}^{k+n}A_{m,b}(\boldsymbol{\chi}(\omega^i)) \quad \forall k,n\in\N_0,\quad \forall \sd\in\bigcup_{j=0}^k\Sigma_j^\om,
\end{equation*}
 with the empty product equal to the identity.
By \eqref{eq:b-1leqn+1leqb-sd} and \eqref{eq:T}, the entries of $\mathbf N_{k+n}^\om(\sd)T_m$ are nonnegative.
For any $k,n\in\N_0$ and any $\sd\in\bigcup_{j=0}^k\Sigma_j^\om$, by \eqref{eq:T} and \eqref{eq:Nsd} it follows that
\begin{equation}\label{eq:descendant-transfer}
  |\Sigma_{k+n+m}^\om(\sd)|=\|\mathbf N_{k+n}^\om(\sd)T_m\|=\|\mathbf N_k^\om(\sd)T_m\prod_{i=k+1}^{k+n}\widetilde A_{m,b}(\boldsymbol{\chi}(\omega^i))\|.
\end{equation}

The following lemma allows us to replace the adjacency matrices of order $b^{m-1}$ in \cite{Kong-Sun-Wang-2026} by matrices of order $m$.

\begin{lemma}\label{lem:matrix-count-comparison}
For any $\om\in(D_b^m)^{\N_0}$ and $k,n\in \N_0$ with $n\geq 1$, we have
\begin{equation*}
m^{-4}b^{-2m}\frac{|\Sigma_{k+n}^\om|}{|\Sigma_k^\om|} \le\left\|\prod_{i=k+1}^{k+n}A_{m,b}(\boldsymbol{\chi}(\omega^i))\right\| \le m^4b^{2m}(n+2)\frac{|\Sigma_{k+n}^\om|}{|\Sigma_k^\om|}.
\end{equation*}
If $(m,b)\ne(2,2)$, the factor $n+2$ can be omitted.
\end{lemma}
\begin{proof}
Fix $k,n\in \N_0$ with $n\geq 1$.
Suppose that $(m,b)\ne(2,2)$.
By \eqref{eq:T} and \eqref{eq:N}, we have
\begin{equation*}
\mathbf N_k^\omega T_m=\bigl(|\Sigma_{k+m}^\omega|-|\Sigma_{k+m-1}^\omega|,\ldots,|\Sigma_{k+2}^\omega|-|\Sigma_{k+1}^\omega|,|\Sigma_{k+1}^\omega|\bigr).
\end{equation*}
By \eqref{eq:uniform-step-growth},  it follows that $\bigl(\mathbf N_k^\om T_m\bigr)_m =|\Sigma_{k+1}^\om| \ge b^{-(m-1)}|\Sigma_{k+m}^\om|$ and for $1\le j<m$,
\begin{equation*}
\bigl(\mathbf N_k^\om T_m\bigr)_j =|\Sigma_{k+m-j+1}^\om|-|\Sigma_{k+m-j}^\om|\ge 2^{-1}|\Sigma_{k+m-j}^\om| \ge 2^{-1}b^{-j}|\Sigma_{k+m}^\om| \ge b^{-m}|\Sigma_{k+m}^\om|,
\end{equation*}
where the last inequality follows from $b\geq 2$ and $j\le m-1$.
Thus,
\begin{equation*}
b^{-m}|\Sigma_{k+m}^\om| \le\bigl(\mathbf N_k^\om T_m\bigr)_j \le|\Sigma_{k+m}^\om| \quad \forall 1\le j\le m.
\end{equation*}
Since $\widetilde A_{m,b}(\boldsymbol x)$ is nonnegative, by \eqref{eq:descendant-transfer}, we have
\begin{equation*}
b^{-m}\left\|\prod_{i=k+1}^{k+n}\widetilde A_{m,b}(\boldsymbol{\chi}(\omega^i))\right\| \le\frac{|\Sigma_{k+n+m}^\om|}{|\Sigma_{k+m}^\om|} \le\left\|\prod_{i=k+1}^{k+n}\widetilde A_{m,b}(\boldsymbol{\chi}(\omega^i))\right\|.
\end{equation*}
 Combining \eqref{eq:b-1leqn+1leqb} and \eqref{eq:conjugate-products} proves the result when $(m,b)\ne(2,2)$.

Now suppose that $(m,b)=(2,2)$.
Let $\mathcal M= \left\{ \begin{pmatrix}1&1\\0&1\end{pmatrix}, \begin{pmatrix}0&1\\1&1\end{pmatrix} \right\}$.
We claim that for any $n\in \N$ and any $M_1,M_2,\ldots,M_n\in\mathcal M$,
\begin{equation*}
0<\sum_{j=1}^2(M_1M_2\cdots M_n)_{1,j} \le(n+1)\sum_{j=1}^2(M_1M_2\cdots M_n)_{2,j}.
\end{equation*}

The claim is immediate for $n=1$.
Suppose that it holds for some $n\in\N$.
For any $M_1,M_2,\ldots,M_{n+1}\in\mathcal M$, by the definition of $\mathcal M$ and the induction hypothesis, we have
\begin{equation*}
\begin{aligned}
0&<\sum_{j=1}^2 \left(\prod_{i=1}^{n+1}M_i\right)_{1,j}=\sum_{j=1}^2\sum_{\ell=1}^2 (M_1)_{1,\ell} \left(\prod_{i=2}^{n+1}M_i\right)_{\ell,j}\le\sum_{j=1}^2 \left( \left(\prod_{i=2}^{n+1}M_i\right)_{1,j} +\left(\prod_{i=2}^{n+1}M_i\right)_{2,j} \right)\\
&\le(n+2)\sum_{j=1}^2 \left(\prod_{i=2}^{n+1}M_i\right)_{2,j}\le(n+2)\sum_{j=1}^2 \left(\prod_{i=1}^{n+1}M_i\right)_{2,j}.
\end{aligned}
\end{equation*}
Thus the assertion holds for $n+1$, completing the induction.

Since $\chi_1(\omega^i)\in\{0,1\}$, by \eqref{eq:B}, we obtain $\widetilde A_{2,2}(\boldsymbol{\chi}(\omega^i))=\begin{pmatrix}1-\chi_1(\omega^i)&1\\\chi_1(\omega^i)&1\end{pmatrix}\in\mathcal M$ for $i\in \N$.
Note that $\mathbf N_k^\om T_2 =\bigl(|\Sigma_{k+2}^\om|-|\Sigma_{k+1}^\om|,|\Sigma_{k+1}^\om|\bigr)$.
By \eqref{eq:descendant-transfer}, we have
\begin{equation*}
  |\Sigma_{k+n+2}^\om|=(|\Sigma_{k+2}^\om|-|\Sigma_{k+1}^\om|)\sum_{j=1}^2(\prod_{i=k+1}^{k+n}\widetilde A_{2,2}(\boldsymbol{\chi}(\omega^i)))_{1,j}+|\Sigma_{k+1}^\om|\sum_{j=1}^2(\prod_{i=k+1}^{k+n}\widetilde A_{2,2}(\boldsymbol{\chi}(\omega^i)))_{2,j}.
\end{equation*}
Together with the claim, it follows that
\begin{equation*}
  \begin{aligned}
\frac{|\Sigma_{k+1}^\om|}{n+2} \left\|\prod_{i=k+1}^{k+n}\widetilde A_{2,2}(\boldsymbol{\chi}(\omega^i))\right\| &\le|\Sigma_{k+1}^\om| \sum_{j=1}^2\left(\prod_{i=k+1}^{k+n}\widetilde A_{2,2}(\boldsymbol{\chi}(\omega^i))\right)_{2,j} \\
&\le|\Sigma_{k+n+2}^\om| \le|\Sigma_{k+2}^\om| \left\|\prod_{i=k+1}^{k+n}\widetilde A_{2,2}(\boldsymbol{\chi}(\omega^i))\right\|.
  \end{aligned}
\end{equation*}
Combining \eqref{eq:b-1leqn+1leqb} and \eqref{eq:conjugate-products}, we obtain the result under the assumption that $(m,b)=(2,2)$.
\end{proof}

For $b\ge3$ and $k\ge m$, the proof of \cite[Lemma~2.2]{Kong-Sun-Wang-2026} relies on a connecting word $u_1\cdots u_{m-1}\in D_b^{m-1}$ satisfying
\begin{equation*}
u_i\in D_b\setminus\{\om_m^{k-m+i},\om_1^{k+i-1}\}\quad\forall\,1\le i\le m-1.
\end{equation*}
However, if $b=2$ and $\chi_{m-1}(\omega^{k+i-1})=0$ for some $1\le i\le m-1$, then $\{\om_m^{k-m+i},\om_1^{k+i-1}\}=D_2$.
To overcome this difficulty, we exploit the overlap structure of the forbidden words and their prefixes.
For $k\in\N$, let
\begin{equation*}
\Sigma_{k,1}^\om:=\{\sd\in\Sigma_k^\om:\sd c\in\Sigma_{k+1}^\om\text{ for all }c\in D_b\}.
\end{equation*}

\begin{lemma}\label{lem:DitoDi+1}
Suppose that $\om\in(D_b^m)^{\N_0}$ is not bad.
There exists $M\in\N$ such that, for any $k\in\N_0$, there exist $1\le j\le M$ and  $d_{k+1}\cdots d_{k+j}\in D_b^j$ such that
\begin{equation*}
\sd d_{k+1}\cdots d_{k+j}\in\Sigma_{k+j,1}^\om \quad\forall\sd\in\Sigma_k^\om.
\end{equation*}
\end{lemma}
\begin{proof}
Write $\om=\om^0\om^1\cdots\in(D_b^m)^{\N_0}$ with each $\om^i=\om_1^i\cdots\om_m^i\in D_b^m$.
If $b\ge3$, choose $u\in D_b\setminus\{\om_{k+1-i}^i:i\in\{k-m+1,k-m+2\}\cap\N_0\}$.
Then $\sd ud_{k+2}\in\Sigma_{k+2}^\om$ for all $\sd\in\Sigma_k^\om$ and $d_{k+2}\in D_b$, and hence $\sd u\in\Sigma_{k+1,1}^\om$.

It remains to consider $b=2$.
Since $\om$ is not bad, there exists $\ell \in\N$ such that for any $k\in \N_{\geq m}$, there exists $n_k\in\N_{\ge m}$ with $k+m-2\le n_k\le k+\ell $ satisfying
\begin{equation}\label{eq:contra of nk}
\boldsymbol{\chi}(\omega^{n_k})\ne\mathbf0^{m-1}\quad\text{or}\quad\boldsymbol{\chi}(\omega^{n_k}_-)\ne\mathbf1^{m-2}.
\end{equation}
For any $\sd\in\Sigma_k^\om$, write $c_1c_2\cdots c_{n_k+m-1}=\sd (1-\om_m^{k-m+1})\cdots(1-\om_m^{n_k-1})$.
It is easy to check that $c_1c_2\cdots c_{n_k+m-1}\in\Sigma_{n_k+m-1}^\om$.
It suffices to show that
\begin{equation*}
c_{i+1}\cdots c_{i+m-1}\ne\om_-^i\quad\text{for some }k\le i\le n_k.
\end{equation*}
Suppose on the contrary that $c_{i+1}\cdots c_{i+m-1}=\om_-^i$ for all $k\le i\le n_k$.
It follows that
\begin{equation*}
\begin{aligned}
\om_{m-j}^{n_k}&=c_{n_k+m-j}=1-\om_m^{n_k-j}
&&\forall 1\le j\le m-1,\\
\om_1^{n_k}\cdots\om_{m-1-j}^{n_k}&=c_{n_k+1}\cdots c_{n_k+m-1-j}=\om_{j+1}^{n_k-j}\cdots\om_{m-1}^{n_k-j}
&&\forall 1\le j\le m-2.
\end{aligned}
\end{equation*}
Hence, by \eqref{eq:overlap indicator}, we have $\boldsymbol{\chi}(\omega^{n_k})=\mathbf0^{m-1}$ and $\boldsymbol{\chi}(\omega^{n_k}_-)=\mathbf1^{m-2}$, contradicting \eqref{eq:contra of nk}.
\end{proof}

The following lemma compares $|\Sigma_{k+n}^\om(\sd)|$ with the average $|\Sigma_{k+n}^\om|/|\Sigma_k^\om|$ over $\sd\in\Sigma_k^\om$.
We obtain an upper bound with an additional factor $\min\{k+1,n+1\}$, which suffices to establish the Hausdorff, packing and Assouad dimension formulas.

\begin{lemma}\label{lem:average}
For any $\om\in(D_b^m)^{\N_0}$, there exists $C_1\ge1$ such that
\begin{equation}\label{eq:average-upper}
|\Sigma_{k+n}^\om(\sd)| \le C_1\min\{k+1,n+1\} \frac{|\Sigma_{k+n}^\om|}{|\Sigma_k^\om|} \quad\forall k,n\in\N_0,\quad\forall\sd\in\Sigma_k^\om.
\end{equation}
Moreover, if $\om$ is not bad, then
\begin{equation}\label{eq:nonbad-count-comparison}
C_1^{-1}\frac{|\Sigma_{k+n}^\om|}{|\Sigma_k^\om|} \le|\Sigma_{k+n}^\om(\sd)| \le C_1\frac{|\Sigma_{k+n}^\om|}{|\Sigma_k^\om|} \quad\forall k,n\in\N_0,\quad\forall\sd\in\Sigma_k^\om.
\end{equation}
\end{lemma}

\begin{proof}
Both inequalities are immediate when $n=0$.
Fix $k\in\N_0$, $n\in\N$ and $\sd\in\Sigma_k^\om$.
We first prove \eqref{eq:average-upper}.
Since $b\ge2$, by \eqref{eq:upperandlower} and \eqref{eq:b-1leqn+1leqb}, we have
\begin{equation*}
|\Sigma_{j+1}^\om|-|\Sigma_j^\om|\ge(b-1)|\Sigma_j^\om|-|\Sigma_{j-m+1}^\om|\ge|\Sigma_j^\om|-|\Sigma_{j-1}^\om| \quad\forall j\ge m-1.
\end{equation*}
Note that $|\Sigma_i^\om|=b^i$ for $0\le i<m$.
It follows that $|\Sigma_{j+1}^\om|-|\Sigma_j^\om|\ge|\Sigma_j^\om|-|\Sigma_{j-1}^\om|$ for all $j\in\N$.
Since $|\Sigma_1^\om|-|\Sigma_0^\om|=b-1\geq 1$, we obtain
\begin{equation}\label{eq:kleqk+1}
k+1\leq |\Sigma_k^\om|=1+\sum_{j=1}^k(|\Sigma_j^\om|-|\Sigma_{j-1}^\om|)\le(k+1)(|\Sigma_{k+1}^\om|-|\Sigma_k^\om|) \quad\forall k\in\N_0.
\end{equation}
By \eqref{eq:T} and \eqref{eq:N}, we have $$\mathbf N_k^\om T_m=\bigl(|\Sigma_{k+m}^\om|-|\Sigma_{k+m-1}^\om|,\ldots,|\Sigma_{k+2}^\om|-|\Sigma_{k+1}^\om|,|\Sigma_{k+1}^\om|\bigr).$$
Note that $|\Sigma_{k+m}^\om(\sd)|\le b^m$ by \eqref{eq:Gsc}. By \eqref{eq:kleqk+1}, it follows that
\begin{equation*}
(\mathbf N_k^\om T_m)_j\geq|\Sigma_{k+1}^\om|-|\Sigma_k^\om|\geq\frac{|\Sigma_k^\om|}{k+1}\geq\frac{|\Sigma_k^\om|}{b^m(k+1)}(\mathbf N_k^\om(\sd)T_m)_j\geq0\quad\forall\,1\le j\le m.
\end{equation*}
Note that $\widetilde A_{m,b}(\boldsymbol x)$ is nonnegative. Together with \eqref{eq:descendant-transfer} we obtain
\begin{equation*}\label{eq:k+nleqk+1}
  \begin{aligned}
|\Sigma_{k+n}^\om(\sd)|&\leq \|\mathbf N_{k+n}^\om(\sd)T_m\|=\|\mathbf N_k^\om(\sd) T_m\prod_{i=k+1}^{k+n}\widetilde A_{m,b}(\boldsymbol{\chi}(\omega^i))\|\\
&\le\frac{b^m(k+1)}{|\Sigma_k^\om|}\|\mathbf N_k^\om T_m\prod_{i=k+1}^{k+n}\widetilde A_{m,b}(\boldsymbol{\chi}(\omega^i))\|=\frac{b^m(k+1)}{|\Sigma_k^\om|}|\Sigma_{k+n+m}^\om|.
 \end{aligned}
\end{equation*}
Moreover, since $(\mathbf N_k^\om(\sd))_j\le b^m$ for all $1\le j\le m$, by Lemmas \ref{lem:bound-cardinality} and \ref{lem:matrix-count-comparison}, we obtain
\begin{equation*}
  \begin{aligned}
|\Sigma_{k+n}^\om(\sd)|\le\|\mathbf N_{k+n}^\om(\sd)\|\le b^m\left\|\prod_{i=k+1}^{k+n}A_{m,b}(\boldsymbol{\chi}(\omega^i))\right\|\le m^4b^{3m}(n+2)\frac{|\Sigma_{k+n}^\om|}{|\Sigma_k^\om|}.
     \end{aligned}
\end{equation*}

Next we prove \eqref{eq:nonbad-count-comparison}.
Suppose that $\om$ is not bad.
By Lemma \ref{lem:DitoDi+1}, there exists $M\in\N$ such that, for any $k\in\N_0$, there exist $1\le j\le M$ and $d_{k+1}\cdots d_{k+j}\in D_b^j$ satisfying
\begin{equation*}
\sc:=\sd d_{k+1}\cdots d_{k+j}\in\Sigma_{k+j,1}^\om \quad\forall\sd\in\Sigma_k^\om.
\end{equation*}
Then $|\Sigma_{k+j+1}^\om(\sc)|=b$.
By \eqref{eq:Gsc}, we have $\left| \bigl(\Sigma_{\ell-1}^\om(\sc)\times D_b\bigr) \setminus\Sigma_\ell^\om(\sc) \right|\le1$ for $k+j+2\le\ell\le k+j+m$.
Since $|\Sigma_{k+j+1}^\om(\sc)|=b\geq 2$, for $k+j+2\le\ell\le k+j+m$, we have
\begin{equation*}
|\Sigma_\ell^\om(\sc)| -|\Sigma_{\ell-1}^\om(\sc)| \ge(b-1)|\Sigma_{\ell-1}^\om(\sc)|-1\geq (b-1)|\Sigma_{k+j+1}^\om(\sc)|-1 \ge b(b-1)-1\ge1.
\end{equation*}
By \eqref{eq:T} and \eqref{eq:Nsd}, we obtain $\min_{1\le i\le m}\bigl(\mathbf N_{k+j}^\om(\sc)T_m\bigr)_i\ge1$.
Then, for any $\mathbf d'\in\Sigma_k^\om$, by \eqref{eq:descendant-transfer} we have
\begin{equation*}
\max_{1\le i\le m}\bigl(\mathbf N_{k+j}^\om(\mathbf d')T_m\bigr)_i\leq \|\mathbf N_{k+j}^\om(\mathbf d')T_m\|=|\Sigma_{k+j+m}^\om(\mathbf d')|\le b^{j+m}\le b^{M+m}\min_{1\le i\le m}\bigl(\mathbf N_{k+j}^\om(\sc)T_m\bigr)_i.
\end{equation*}
Since $\widetilde A_{m,b}(\boldsymbol x)$ is nonnegative, by \eqref{eq:descendant-transfer} we obtain for $n>M$,
\begin{equation*}
  \begin{aligned}
|\Sigma_{k+n+m}^\om(\mathbf d')|&=\|\mathbf N_{k+j}^\om(\mathbf d')T_m\prod_{i=k+j+1}^{k+n}\widetilde A_{m,b}(\boldsymbol{\chi}(\omega^i))\|\le b^{M+m}\|\mathbf N_{k+j}^\om(\sc)T_m\prod_{i=k+j+1}^{k+n}\widetilde A_{m,b}(\boldsymbol{\chi}(\omega^i))\|\\
&=b^{M+m}|\Sigma_{k+n+m}^\om(\sc)|\le b^{M+m}|\Sigma_{k+n+m}^\om(\sd)| \quad \forall \mathbf d,\mathbf d'\in\Sigma_k^\om.
  \end{aligned}
\end{equation*}
Interchanging $\sd$ and $\mathbf d'$, we obtain
\begin{equation*}
b^{-(M+m)}|\Sigma_{k+n}^\om(\mathbf d')|\le|\Sigma_{k+n}^\om(\sd)|\le b^{M+m}|\Sigma_{k+n}^\om(\mathbf d')| \quad\forall \mathbf d,\mathbf d'\in\Sigma_k^\om \quad\forall n>M+m.
\end{equation*}
Since $\Sigma_{k+n}^\om=\bigcup_{\mathbf d'\in\Sigma_k^\om}\Sigma_{k+n}^\om(\mathbf d')$ is a disjoint union, it follows that
\begin{equation*}
b^{-(M+m)}\frac{|\Sigma_{k+n}^\om|}{|\Sigma_k^\om|}\le|\Sigma_{k+n}^\om(\sd)|\le b^{M+m}\frac{|\Sigma_{k+n}^\om|}{|\Sigma_k^\om|}  \quad\forall n>M+m.
\end{equation*}
For $0\le n\le M+m$, by \eqref{eq:Gsc} and \eqref{eq:b-1leqn+1leqb}, we have $1\leq |\Sigma_{k+n}^\om(\sd)|,|\Sigma_{k+n}^\om|/|\Sigma_k^\om|\leq b^{M+m}$.
Thus, taking $C_1=\max\{2m^4b^{3m},b^{M+m}\}$, we obtain \eqref{eq:average-upper} and \eqref{eq:nonbad-count-comparison}.
\end{proof}

\begin{remark}\label{rem:average-optimal}
The factor $\min\{k+1,n+1\}$ in \eqref{eq:average-upper} is optimal up to a multiplicative constant.
Indeed, let $b=m=2$ and $\om^j=01$ for all $j\in\N_0$.
Since $\Sigma_n^\om=\{1^i0^{n-i}:0\le i\le n\}$, for any $k,n\in\N$ we have
\begin{equation*}
\Sigma_{k+n}^\om(1^k)=\{1^{k+i}0^{n-i}:0\le i\le n\},\qquad \Sigma_{k+n}^\om(0^k)=\{0^{k+n}\}.
\end{equation*}
Hence
\begin{equation*}
\frac{|\Sigma_{k+n}^\om(1^k)|}{|\Sigma_{k+n}^\om|/|\Sigma_k^\om|}=\frac{(k+1)(n+1)}{k+n+1}\ge\frac12\min\{k+1,n+1\}.
\end{equation*}
Moreover, since $|\Sigma_{k+n}^\om(0^k)|=1$, no uniform lower bound comparable to the average exists.
\end{remark}

For a bounded set $F\subseteq\mathbb R^n$ and $r>0$, let $N_r(F)$ denote the smallest number of closed balls of diameter $r$ required to cover $F$.

\begin{proof}[Proof of Theorem \ref{thm:general-result}]
Note by \eqref{eq:survivor-set-K} that for any $n\in \N$, we have $K^\om\subseteq\bigcup_{\sd\in\Sigma_n^\om}I_\sd$ and $K^\om\cap I_\sd\ne\emptyset$ for all $\sd\in\Sigma_n^\om$.
Since any interval of diameter $b^{-n}$ meets at most four level-$n$ intervals, $4^{-1}|\Sigma_n^\om|\le N_{b^{-n}}(K^\om)\le|\Sigma_n^\om|$.
Since $|\Sigma_0^{\om}|=1$, by the definition of box dimension (cf.~\cite{Falconer-14}) and Lemma \ref{lem:matrix-count-comparison}, we obtain
\begin{equation*}
\underline{\dim}_B K^{\om} = \liminf_{n \to \f} \frac{\log |\Sigma_n^{\om}|}{n \log b }=\liminf_{n\to\infty}\frac{1}{n \log b}\log \left\|\prod_{i=1}^{n}A_{m,b}(\boldsymbol{\chi}(\omega^i))\right\|,
\end{equation*}
and
\begin{equation}\label{eq:overlindimB=dimP}
\overline{\dim}_B K^{\om} = \limsup_{n \to \f} \frac{\log |\Sigma_n^{\om}|}{n \log b}=\limsup_{n\to\infty}\frac{1}{n \log b}\log \left\|\prod_{i=1}^{n}A_{m,b}(\boldsymbol{\chi}(\omega^i))\right\|.
\end{equation}

Note by \eqref{eq:fractal-dimension} that $\dim_H K^\om\le\underline{\dim}_B K^\om=:s$.
We only need to show that $\dim_H K^\om\ge s$.
The case $s=0$ is trivial, so we assume $s>0$ and take $0<t<s$.
Since $s>t$, by \eqref{eq:average-upper}, there exists $k_0\in\N_{\ge m}$ such that
\begin{equation}\label{eq:t-n-2}
\frac{|\Sigma_n^\om(\sd)|}{|\Sigma_n^\om|} \le\frac{C_1(k+1)}{|\Sigma_k^\om|}\le b^{-kt} \quad\forall n>k\ge k_0, \quad\forall\sd\in\Sigma_k^\om.
\end{equation}
We will prove that $\mathcal H^t(K^\om)>0$.
Note that $K^\om$ is compact.
By the definition of Hausdorff measure (cf.~\cite{Falconer-14}), it suffices to show that for any finite open $b^{-k_0}$-covering of $K^\om$, we have
\begin{equation*}
\sum_{i=1}^q\diam(U_i)^t\ge b^{-2}.
\end{equation*}

Let $\{U_i\}_{i=1}^q$ be an open $b^{-k_0}$-covering of $K^\om$.
For each $1\leq i\leq q$, choose $k_i\in \N_{\ge k_0}$ such that
\begin{equation}\label{eq:U-i}
b^{-(k_i+1)}\le\diam(U_i)<b^{-k_i}.
\end{equation}
Fix $k>\max\{k_1,k_2,\ldots,k_q\}$.
Since $\left\{U_i\right\}_{i=1}^q$ is a covering of $K^\om$, by \eqref{eq:survivor-set-K} we have
\begin{equation}\label{eq:covering-K}
  \Sigma_k^\om = \bigcup_{i=1}^q \{ \sd \in \Sigma_k^\om:   I_\sd \cap U_i \ne \emptyset\}.
\end{equation}
For each $1 \le i \le q$, since $\diam(U_i) < b^{-k_i}$, the set $U_i$ intersects at most two intervals in $\{ I_\sd : \sd \in \Sigma_{k_i}^\om \}$, denoted by $I_{\sc_i}, I_{\widetilde{\sc}_i}$ with $\sc_i, \widetilde{\sc}_i \in \Sigma_{k_i}^\om$.
Recall the definitions of $\Sigma_{k}^\om(\sc_i)$ and $ \Sigma_{k}^\om(\widetilde{\sc}_i)$ in \eqref{eq:Gsc}.
Then for each $1\le i\le q$ we have $  \{ \sd \in \Sigma_k^\om:  I_\sd \cap U_i \ne \emptyset\} \subset \Sigma_{k}^\om(\sc_i) \cup \Sigma_{k}^\om(\widetilde{\sc}_i)$.
By \eqref{eq:t-n-2}, \eqref{eq:U-i} and \eqref{eq:covering-K},  we obtain
\begin{equation*}
1\le\sum_{i=1}^{q} \frac{|\{ \sd \in \Sigma_k^\om:  I_\sd \cap U_i \ne \emptyset\}|}{|\Sigma_k^\om|} \le \sum_{i=1}^{q}\frac{|\Sigma_{k}^\om(\sc_i)| +|\Sigma_{k}^\om(\widetilde{\sc}_i)|}{|\Sigma_k^\om|} \le 2\sum_{i=1}^{q} b^{-k_it}\leq b^2 \sum_{i=1}^{q} \big(\diam(U_i)\big)^t,
 \end{equation*}
where the last inequality follows from $0<t<1$ and $b\geq 2$.
Thus we obtain $\dim_H K^\om \ge t$.
Since $t\in(0,s)$ was chosen arbitrarily, we conclude that $\dim_{H} K^\om \ge s$.

Next we prove that $\dim_P K^\om=\overline{\dim}_B K^\om$.
Note that $\dim_P K^\om\le\overline{\dim}_B K^\om=:s$.
Suppose that $\dim_P K^\om<s$, and take $\dim_P K^\om<t<s$.
By \cite[Proposition 3.9]{Falconer-14}, we have
\begin{equation*}
\dim_P K^\om=\inf\left\{\sup_{i\ge1}\overline{\dim}_B F_i: K^\om\subseteq\bigcup_{i=1}^\infty F_i,\ F_i\text{ bounded}\right\}.
\end{equation*}
Then there exist bounded sets $\{F_i\}_{i=1}^\infty$ such that
\begin{equation*}
K^\om\subseteq\bigcup_{i=1}^\infty F_i,\qquad \sup_{i\ge1}\overline{\dim}_B F_i<t.
\end{equation*}
By \eqref{eq:overlindimB=dimP} and $s>t$, for each $i\in\N$, we can choose $k_i\in\N$ such that
\begin{equation}\label{eq:dimb of Ki}
N_{b^{-k_i}}(F_i)\le b^{k_it},\qquad |\Sigma_{k_i}^\om|\ge b^{k_i(s+t)/2},\qquad 4C_1(k_i+1)b^{k_i(t-s)/2}\le b^{-i}.
\end{equation}
Note that $\bigcup_{i\in\N}\{\mathcal C_\sd: \sd\in\Sigma_{k_i}^\om,\ I_\sd\cap F_i\ne\emptyset\}$ forms an open cover of the compact space $\Sigma^\om$.
Then
\begin{equation*}
\Sigma^\om\subseteq\bigcup_{i=1}^q \ \bigcup_{\substack{\sd\in\Sigma_{k_i}^\om\\I_\sd\cap F_i\ne\emptyset}}\mathcal C_\sd.
\end{equation*}
Fix $k>\max_{1\le i\le q}k_i$.
It follows that
\begin{equation*}
\Sigma_k^\om=\bigcup_{i=1}^q \ \bigcup_{\substack{\sd\in\Sigma_{k_i}^\om\\I_\sd\cap F_i\ne\emptyset}}\Sigma_k^\om(\sd).
\end{equation*}
Together with \eqref{eq:average-upper} and \eqref{eq:dimb of Ki}, we obtain
\begin{equation*}
  \begin{aligned}
    1&\le\sum_{i=1}^q\sum_{\substack{\sd\in\Sigma_{k_i}^\om\\I_\sd\cap F_i\ne\emptyset}} \frac{|\Sigma_k^\om(\sd)|}{|\Sigma_k^\om|}\le\sum_{i=1}^q4N_{b^{-k_i}}(F_i)\frac{C_1(k_i+1)}{|\Sigma_{k_i}^\om|} \le\sum_{i=1}^q4b^{k_it}\frac{C_1(k_i+1)}{b^{k_i(s+t)/2}}\\
&\le\sum_{i=1}^q4C_1(k_i+1)b^{k_i(t-s)/2} \le\sum_{i=1}^q b^{-i} =\frac{1-b^{-q}}{b-1}<1,
  \end{aligned}
\end{equation*}
a contradiction.
\end{proof}

For a nonempty bounded set $F\subseteq\mathbb{R}^n$, the Assouad and lower dimensions of $F$ are defined by (cf.~\cite{Fraser-2021})
\begin{equation*}
  \begin{aligned}
&\dim_A F:=\inf\Big\{s\ge0:\exists C>0,\rho>0,\ \forall\,0<r<R<\rho,\ \sup_{x\in F}N_r(B(x,R)\cap F) \le C(R/r)^s\Big\},\\
&\dim_L F :=\sup\Big\{s\ge0:\exists C>0,\rho>0,\ \forall\,0<r<R<\rho,\ \inf_{x\in F}N_r(B(x,R)\cap F) \ge C(R/r)^s\Big\}.
\end{aligned}
\end{equation*}
For $0<\theta<1$, the Assouad and lower spectra are defined by (cf.~\cite{Fraser-Yu-2018})
\begin{equation*}
\begin{aligned}
\dim_A^\theta F &:=\inf\Big\{s\ge0:\exists C>0,\rho>0,\ \forall\,0<r<\rho,\ \sup_{x\in F}N_r(B(x,r^\theta)\cap F) \le Cr^{(\theta-1)s}\Big\},\\
\dim_L^\theta F &:=\sup\Big\{s\ge0:\exists C>0,\rho>0,\ \forall\,0<r<\rho,\ \inf_{x\in F}N_r(B(x,r^\theta)\cap F) \ge Cr^{(\theta-1)s}\Big\}.
\end{aligned}
\end{equation*}

\begin{proposition}\label{prop:dimA}
For any $\om\in(D_b^m)^{\N_0}$, we have
\begin{equation*}
\dim_A K^\om =\lim_{n\to\infty}\sup_{k\ge m} \frac{\log\bigl(|\Sigma_{k+n}^\om|/|\Sigma_k^\om|\bigr)} {n\log b} =\lim_{n\to\infty}\sup_{k\ge m} \frac{\log\left\|\prod_{i=k+1}^{k+n} A_{m,b}(\boldsymbol{\chi}(\omega^i))\right\|}{n\log b}.
\end{equation*}
Moreover, for any $0<\theta<1$, we have
\begin{equation}\label{eq:Assouad-spectrum-count}
\dim_A^\theta K^\om=\limsup_{k\to\infty} \frac{\log\bigl( |\Sigma_{\lceil k/\theta\rceil}^\om| /|\Sigma_k^\om|\bigr)} {(\lceil k/\theta\rceil-k)\log b}=\limsup_{k\to\infty} \frac{\log\left\| \prod_{i=k+1}^{\lceil k/\theta\rceil} A_{m,b}(\boldsymbol{\chi}(\omega^i))\right\|} {(\lceil k/\theta\rceil-k)\log b}.
\end{equation}
\end{proposition}

\begin{proof}
For any $k\in \N_{\ge m}$ and $n,\ell\in\N$, we have $\frac{|\Sigma_{k+n+\ell}^\om|}{|\Sigma_k^\om|}=\frac{|\Sigma_{k+n}^\om|}{|\Sigma_k^\om|}\cdot\frac{|\Sigma_{k+n+\ell}^\om|}{|\Sigma_{k+n}^\om|}$, and hence
\begin{equation*}
\sup_{k\ge m}\log\frac{|\Sigma_{k+n+\ell}^\om|}{|\Sigma_k^\om|} \le\sup_{k\ge m}\log\frac{|\Sigma_{k+n}^\om|}{|\Sigma_k^\om|} +\sup_{k\ge m}\log\frac{|\Sigma_{k+\ell}^\om|}{|\Sigma_k^\om|}.
\end{equation*}
By Fekete's lemma \cite{Fekete-1923} and \eqref{eq:b-1leqn+1leqb}, we have
\begin{equation}\label{eq:dimAs}
s:=\lim_{n\to\infty}\sup_{k\ge m} \frac{\log\bigl(|\Sigma_{k+n}^\om|/|\Sigma_k^\om|\bigr)}{n\log b} =\inf_{n\ge1}\sup_{k\ge m} \frac{\log\bigl(|\Sigma_{k+n}^\om|/|\Sigma_k^\om|\bigr)}{n\log b}\in[0,1].
\end{equation}
 By Lemma \ref{lem:matrix-count-comparison}, it suffices to prove $\dim_A K^\om=s$.

We first show that $\dim_A K^\om\le s$.
Let $t_1>s$.
By \eqref{eq:dimAs}, there exists $c_1\ge1$ such that
\begin{equation}\label{eq:cover}
4C_1(n+1)\sup_{k\ge m}\frac{|\Sigma_{k+n}^\om|}{|\Sigma_k^\om|} \le c_1b^{t_1n}\quad\forall n\in\N.
\end{equation}
Take $0<r<R\le b^{-m}$ and $x\in K^\om$.
Then there exist $k\in\N_{\ge m}$  and $n\in\N$ such that
\begin{equation}\label{eq:Randr}
b^{-(k+1)}<R\le b^{-k},\qquad b^{-(k+n)}\le r<b^{-(k+n-1)}.
\end{equation}
Choose $\sc_1,\sc_2,\sc_3,\sc_4\in\Sigma_k^\om$ such that $B(x,b^{-k})\cap K^\om\subseteq I_{\sc_1}\cup I_{\sc_2}\cup I_{\sc_3}\cup I_{\sc_4}$.
Then the family of intervals $\{I_{\sc}:\sc\in\bigcup_{i=1}^4\Sigma_{k+n}^\om(\sc_i)\}$ forms a $b^{-(k+n)}$-covering of $B(x,b^{-k})\cap K^\om$.
By \eqref{eq:average-upper} and \eqref{eq:Randr}, we have
\begin{equation*}
N_r(B(x,R)\cap K^\om)\le N_{b^{-(k+n)}}(B(x,b^{-k})\cap K^\om)\le\sum_{i=1}^4|\Sigma_{k+n}^\om(\sc_i)|\le4C_1(n+1)\frac{|\Sigma_{k+n}^\om|}{|\Sigma_k^\om|}.
\end{equation*}
Together with \eqref{eq:cover} and \eqref{eq:Randr}, we obtain
\begin{equation*}
N_r(B(x,R)\cap K^\om) \le4C_1(n+1)\sup_{k\ge m}\frac{|\Sigma_{k+n}^\om|}{|\Sigma_k^\om|} \le c_1b^{t_1n}\le c_1b^{2t_1}(R/r)^{t_1}.
\end{equation*}
Thus $\dim_A K^\om\le t_1$.
Since $t_1>s$ was arbitrary, we conclude that $\dim_A K^\om\le s$.

Conversely, let $t_2>\dim_A K^\om$.
There exists $c_2\ge1$ such that
\begin{equation}\label{eq:dimAgeq}
N_{b^{-(k+n)}}(B(x,b^{-k})\cap K^\om)\le c_2b^{t_2n} \quad\forall x\in K^\om,\quad\forall k\ge m,\quad\forall n\ge1.
\end{equation}
For any $\sc\in\Sigma_k^\om$, choose $x_\sc\in I_\sc\cap K^\om$.
Then $I_\sc\subseteq B(x_\sc,b^{-k})$.
By \eqref{eq:dimAgeq}, it follows that
\begin{equation*}
  \begin{aligned}
4^{-1}|\Sigma_{k+n}^\om|&\le N_{b^{-(k+n)}}(K^\om)\le\sum_{\sc\in\Sigma_k^\om}N_{b^{-(k+n)}}(I_\sc\cap K^\om)\\
&\le|\Sigma_k^\om|\sup_{x\in K^\om}N_{b^{-(k+n)}}(B(x,b^{-k})\cap K^\om)\leq c_2b^{t_2n}|\Sigma_k^\om|.
  \end{aligned}
\end{equation*}
Combining this with \eqref{eq:dimAs} gives
\begin{equation*}
s=\lim_{n\to\infty}\sup_{k\ge m} \frac{\log (|\Sigma_{k+n}^\om|/|\Sigma_k^\om|)}{n\log b} \le t_2+\lim_{n\to\infty}\frac{\log(4c_2)}{n\log b}=t_2.
\end{equation*}
Since $t_2>\dim_A K^\om$ was arbitrary, we conclude that $s\le\dim_A K^\om$.

Finally, fix $0<\theta<1$.
For $0<r<R=r^\theta\le b^{-m}$, choose $k\in\N_{\ge m}$ such that $b^{-(k+1)}<R\le b^{-k}$.
Then $b^{-(k+1)/\theta}<r\le b^{-k/\theta}$.
By the same argument as above, we obtain \eqref{eq:Assouad-spectrum-count}.
This completes the proof.
\end{proof}

\begin{proposition}\label{prop:dimL}
If $\om\in(D_b^m)^{\N_0}$ is not bad, then $\dim_L K^\om>0$ and
\begin{equation*}
\dim_L K^\om =\lim_{n\to\infty}\inf_{k\ge m} \frac{\log\bigl(|\Sigma_{k+n}^\om|/|\Sigma_k^\om|\bigr)}{n\log b}=\lim_{n\to\infty}\inf_{k\ge m}\frac{\log\left\|\prod_{i=k+1}^{k+n}A_{m,b}(\boldsymbol{\chi}(\omega^i))\right\|}{n\log b},
\end{equation*}
and, for any $0<\theta<1$, we have
\begin{equation}\label{eq:lower-spectrum-count}
\dim_L^\theta K^\om=\liminf_{k\to\infty} \frac{\log\bigl( |\Sigma_{\lceil k/\theta\rceil}^\om| /|\Sigma_k^\om|\bigr)} {(\lceil k/\theta\rceil-k)\log b}=\liminf_{k\to\infty} \frac{\log\left\| \prod_{i=k+1}^{\lceil k/\theta\rceil} A_{m,b}(\boldsymbol{\chi}(\omega^i))\right\|} {(\lceil k/\theta\rceil-k)\log b}.
\end{equation}
\end{proposition}

\begin{proof}
For any $k\in\N_{\ge m}$ and $n,\ell\in\N$, we have $\frac{|\Sigma_{k+n+\ell}^\om|}{|\Sigma_k^\om|}=\frac{|\Sigma_{k+n}^\om|}{|\Sigma_k^\om|}\cdot\frac{|\Sigma_{k+n+\ell}^\om|}{|\Sigma_{k+n}^\om|}$, and hence
\begin{equation*}
\inf_{k\ge m}\log\frac{|\Sigma_{k+n+\ell}^\om|}{|\Sigma_k^\om|} \ge\inf_{k\ge m}\log\frac{|\Sigma_{k+n}^\om|}{|\Sigma_k^\om|} +\inf_{k\ge m}\log\frac{|\Sigma_{k+\ell}^\om|}{|\Sigma_k^\om|}.
\end{equation*}
By Fekete's lemma \cite{Fekete-1923} and \eqref{eq:b-1leqn+1leqb}, it follows that
\begin{equation}\label{eq:dimLs}
s:=\lim_{n\to\infty}\inf_{k\ge m} \frac{\log\bigl(|\Sigma_{k+n}^\om|/|\Sigma_k^\om|\bigr)}{n\log b} =\sup_{n\ge1}\inf_{k\ge m} \frac{\log\bigl(|\Sigma_{k+n}^\om|/|\Sigma_k^\om|\bigr)}{n\log b}\in[0,1].
\end{equation}
By Lemma \ref{lem:matrix-count-comparison}, it suffices to prove $\dim_L K^\om=s$.

We first show that $s>0$.
If $(m,b)\ne(2,2)$, by \eqref{eq:uniform-step-growth}, we obtain $s\geq \log(3/2)/\log b>0$.
If $(m,b)=(2,2)$, since $\om$ is not bad, there exists $M\in\N_{\geq 2}$ such that, for any $k\in \N$, we have $\boldsymbol{\chi}(\omega^j)=\mathbf1^1$ for some $j\in\{k,k+1,\ldots,k+M-2\}$.
By Lemma \ref{lem:bound-cardinality} and \eqref{eq:b-1leqn+1leqb}, it follows that
\begin{equation*}
\frac{|\Sigma_{k+M}^\om|}{|\Sigma_k^\om|} \ge \frac{|\Sigma_{j+2}^\om|}{|\Sigma_{j}^\om|} =1+\frac{|\Sigma_{j+1}^\om|}{|\Sigma_{j}^\om|} \ge 2 \quad\forall k\in \N.
\end{equation*}
Therefore, by \eqref{eq:dimLs} we obtain
\begin{equation*}
s\ge \inf_{k\ge2} \frac{\log\bigl(|\Sigma_{k+M}^\om|/|\Sigma_k^\om|\bigr)} {M\log2} \geq M^{-1}>0.
\end{equation*}

To prove $\dim_L K^\om\ge s$, fix $t_1\in(0,s)$.
By \eqref{eq:dimLs}, there exists $c_1>0$ such that
\begin{equation}\label{eq:defofdimL}
|\Sigma_{k+n}^\om|/|\Sigma_k^\om|\ge c_1b^{t_1n}\quad\forall k\in \N_{\ge m},\quad n\in \N.
\end{equation}
Take $0<r<R\le b^{-m}$ and $x\in K^\om$.
Without loss of generality, we can assume $R/r>b$.
Then there exist $k\in\N_{\ge m}$ and $n\in\N$ such that
\begin{equation}\label{eq:Randr1}
b^{-(k+1)}<R\le b^{-k},\qquad b^{-(k+n+1)}\le r<b^{-(k+n)}.
\end{equation}
Since $R> b^{-(k+1)}$, we can find $\sd\in\Sigma_{k+1}^\om$ such that $x\in I_\sd\subseteq B(x,R)$.
Since $R/r\le b^{n+1}$, by \eqref{eq:nonbad-count-comparison}, \eqref{eq:defofdimL} and \eqref{eq:Randr1}, we have
\begin{equation*}
    N_r(B(x,R)\cap K^\om) \ge N_{b^{-(k+n)}}(I_\sd\cap K^\om)\ge\frac{|\Sigma_{k+n}^\om(\sd)|}{4} \ge \frac{|\Sigma_{k+n}^\om|}{4C_1|\Sigma_{k+1}^\om|}\ge\frac{c_1b^{t_1(n-1)}}{4C_1} \ge\frac{c_1(R/r)^{t_1}}{4C_1b^{2t_1}}.
\end{equation*}
Thus $\dim_L K^\om\ge t_1$.
Since $t_1<s$ was arbitrary, we conclude that $\dim_L K^\om\ge s$.

Conversely, let $0<t_2<\dim_L K^\om$.
There exists $c_2\ge1$ such that
\begin{equation}\label{eq:dimLleq}
N_{b^{-(k+n)}}(B(x,b^{-k})\cap K^\om)\ge c_2^{-1}b^{t_2n} \quad\forall x\in K^\om,\quad\forall k\ge m,\quad\forall n\ge1.
\end{equation}
Choose $\sc_1,\sc_2,\sc_3,\sc_4\in\Sigma_k^\om$ such that $B(x,b^{-k})\cap K^\om\subseteq I_{\sc_1}\cup I_{\sc_2}\cup I_{\sc_3}\cup I_{\sc_4}$.
Then the family of intervals $\{I_{\sc}:\sc\in\bigcup_{i=1}^4\Sigma_{k+n}^\om(\sc_i)\}$ forms a $b^{-(k+n)}$-covering of $B(x,b^{-k})\cap K^\om$.
By \eqref{eq:nonbad-count-comparison} and \eqref{eq:dimLleq}, it follows that
\begin{equation*}
c_2^{-1}b^{t_2n}\le N_{b^{-(k+n)}}(B(x,b^{-k})\cap K^\om)\le\sum_{i=1}^4|\Sigma_{k+n}^\om(\sc_i)|\le4C_1\frac{|\Sigma_{k+n}^\om|}{|\Sigma_k^\om|}.
\end{equation*}
Combining this with \eqref{eq:dimLs} gives
\begin{equation*}
s=\lim_{n\to\infty}\inf_{k\ge m} \frac{\log\bigl(|\Sigma_{k+n}^\om|/|\Sigma_k^\om|\bigr)}{n\log b} \ge t_2-\lim_{n\to\infty}\frac{\log(4C_1c_2)}{n\log b}=t_2.
\end{equation*}
Since $t_2<\dim_L K^\om$ was arbitrary, we conclude that $s\ge\dim_L K^\om$.

Finally, fix $0<\theta<1$.
For $0<r<R=r^\theta\le b^{-m}$, choose $k\in\N_{\ge m}$ such that $b^{-(k+1)}<R\le b^{-k}$.
Then $b^{-(k+1)/\theta}<r\le b^{-k/\theta}$.
By the same argument as above, we obtain \eqref{eq:lower-spectrum-count}.
This completes the proof.
\end{proof}

\begin{proof}[Proof of Theorem \ref{thm:local-dimension-spectra}]
  By Propositions \ref{prop:dimA} and \ref{prop:dimL}, it suffices to show that $\dim_L K^\om=0$ for any bad sequence $\om$.
Let $\om=\om^0\om^1\cdots \in(D_b^m)^{\N_0}$ be a bad sequence.
Then $b=2$ and for any $n\in\N_{\geq 2m+6}$, there exists $k_n\in\N_{\ge m}$ such that
\begin{equation}\label{eq:bad in k_n to k_n+n+m}
\boldsymbol{\chi}(\om^j)=\mathbf0^{m-1}, \quad \boldsymbol{\chi}(\omega^j_{-})=\mathbf1^{m-2} \quad\forall k_n\le j\le k_n+n.
\end{equation}
For any $\sd\in\Sigma_{k_n}^\om$, let $c_1c_2\cdots c_{k_n+n}:=\sd\om_1^{k_n}\om_1^{k_n+1}\cdots\om_1^{k_n+n-1}$.
Since $\boldsymbol{\chi}(\om^j)=\mathbf0^{m-1}$ for all $k_n\le j\le k_n+n$, by \eqref{eq:overlap indicator} we have
\begin{equation*}
c_1c_2\cdots c_{k_n+n} =\sd(1-\om_m^{k_n-m+1})(1-\om_m^{k_n-m+2})\cdots(1-\om_m^{k_n+n-m}) \in\Sigma_{k_n+n}^\om.
\end{equation*}
Since $\boldsymbol{\chi}(\omega^j_{-})=\mathbf1^{m-2}$ for all $k_n\le j\le k_n+n$, it follows that
\begin{equation*}
c_{j+i}=\om_1^{j+i-1}=\om_i^j \quad\forall k_n\le j\le k_n+n-m,\quad 1\le i\le m-1,
\end{equation*}
which implies $c_1c_2\cdots c_\ell\in\Sigma_\ell^\om\setminus\Sigma_{\ell,1}^\om$ for all $k_n+m-1\le\ell\le k_n+n-1$.
Since $b=2$, it follows that
\begin{equation}\label{eq:=1}
  |\Sigma_{k_n+n}^\om(\sd\om_1^{k_n}\om_1^{k_n+1}\cdots\om_1^{k_n+m-2})|=1.
\end{equation}

For any $\varepsilon>0$ and $C>0$, choose $n\in \N_{\ge 2m+6}$ such that $C2^{\varepsilon(n-m-\lfloor n/2\rfloor-1)}>3$ and take
\begin{equation}\label{eq:R and r}
  R=2^{-(k_n+m+\lfloor n/2\rfloor+1)},\quad r=2^{-(k_n+n)}.
\end{equation}
Note that $\om_1^{k_n+m-1}\in \{0,1\}$.
Without loss of generality, assume that $\om_1^{k_n+m-1}=0$.
We claim that there exist $x\in K^\om$ and $\sd\in\Sigma_{k_n}^\om$ such that
\begin{equation*}
K^\om\cap B(x,R)\subseteq  K^\om\cap I_{\sd\om_1^{k_n}\om_1^{k_n+1}\cdots\om_1^{k_n+m-2}}.
\end{equation*}
We consider three cases:
(I) $\om_1^{k_n+m-1}\cdots\om_1^{k_n+m+j-1}\om_1^{k_n+m+j}=0^{j+1}1$ for some $0\le j\le\lfloor n/2\rfloor$;
(II) $\om_1^{k_n}\cdots\om_1^{k_n+m+\lfloor n/2\rfloor}=0^{\lfloor n/2\rfloor+m+1}$;
(III) $\om_1^{k_n}\cdots\om_1^{k_n+m-2}\ne0^{m-1}$ and $\om_1^{k_n+m-1}\cdots\om_1^{k_n+m+\lfloor n/2\rfloor}=0^{\lfloor n/2\rfloor+2}$.

Case (I).
Fix $\sd\in\Sigma_{k_n}^\om$ and take $x\in K^\om\cap I_{\sd\om_1^{k_n}\om_1^{k_n+1}\cdots\om_1^{k_n+m+j}}$.
By \eqref{eq:R and r}, the distance from $x$ to each endpoint of $I_{\sd\om_1^{k_n}\cdots\om_1^{k_n+m-2}}$ is at least $2^{-(k_n+m+j+1)}\ge R$, so the claim holds.

Case (II).
Let $\sd$ be the lexicographically smallest word in $\Sigma_{k_n}^\om$, and take $x\in K^\om\cap I_{\sd0^{m+1}}$.
By \eqref{eq:R and r}, we have $x+R<\pi(\sd0^\infty)+2^{-(k_n+m-1)}$, the claim follows.

Case (III).
Let $j=\max\{k_n\le i\le k_n+m-2:\om_1^i=1\}$.
Write
\begin{equation*}
v_1v_2\cdots v_{j}=(1-\om_1^0)\cdots(1-\om_1^{j-m})\om_1^{j-m+1}\cdots\om_{m-1}^{j-m+1}.
\end{equation*}
Since $v_{i+1}=1-\om_1^i\ne\om_1^i$ for $0\le i\le j-m$, we obtain $v_1v_2\cdots v_{j}\in \Sigma_{j}^\om$.
By \eqref{eq:bad in k_n to k_n+n+m}, we have $\boldsymbol{\chi}(\om^j)=\mathbf0^{m-1}$.
It follows that $\om_m^{j-m+1}=1-\om_1^j=0$, and then $v_1v_2\cdots v_j1\in\Sigma_{j+1}^\om$ and $v_1v_2\cdots v_j0\notin\Sigma_{j+1}^\om$.
Take $\sd=v_1v_2\cdots v_{k_n}\in\Sigma_{k_n}^\om$.
By \eqref{eq:bad in k_n to k_n+n+m},  $\boldsymbol\chi(\omega^i_{-})=\mathbf1^{m-2}$ for $k_n\le i< j$, and hence $v_{i+1}=\om_{i-j+m}^{j-m+1}=\om_1^i$.
Together with $\om_1^j=1$, we obtain
\begin{equation*}
v_1v_2\cdots v_j1=v_1v_2\cdots v_j\om_1^j=\sd\om_1^{k_n}\cdots\om_1^j.
\end{equation*}
Since $\om_1^{k_n+m-1}\cdots\om_1^{k_n+m+\lfloor n/2\rfloor}=0^{\lfloor n/2\rfloor+2}$, we can choose $x\in K^\om\cap I_{\sd\om_1^{k_n}\cdots\om_1^{k_n+m+\lfloor n/2\rfloor}}=K^\om\cap I_{v_1\cdots v_j1\,0^{k_n+m+\lfloor n/2\rfloor-j}}$.
By \eqref{eq:R and r},  we obtain
\begin{equation*}
x+R\le\sum_{i=1}^j\frac{v_i}{2^i}+\frac1{2^{j+1}}+2^{-(k_n+m+\lfloor n/2\rfloor+1)}+R <\sum_{i=1}^j\frac{v_i}{2^i}+\frac1{2^{j+1}}+2^{-(k_n+m-1)}
\end{equation*}
 and
\begin{equation*}
x-R\ge\sum_{i=1}^j\frac{v_i}{2^i}+\frac1{2^{j+1}}-R>\sum_{i=1}^j\frac{v_i}{2^i}.
\end{equation*}
Combining this with $K^\om\cap\left(\sum_{i=1}^j\frac{v_i}{2^i},\sum_{i=1}^j\frac{v_i}{2^i}+\frac1{2^{j+1}}\right)=\emptyset$, which follows from $v_1\cdots v_j0\notin\Sigma_{j+1}^\om$, we prove the claim.
By \eqref{eq:=1}, \eqref{eq:R and r} and the claim, we obtain
\begin{equation*}
\begin{aligned}
N_r(K^\om\cap B(x,R)) &\le N_{2^{-(k_n+n)}}(K^\om\cap I_{\sd\om_1^{k_n}\cdots\om_1^{k_n+m-2}})\le \left|\Sigma_{k_n+n}^\om (\sd\om_1^{k_n}\cdots\om_1^{k_n+m-2})\right|+2\\
&=3<C2^{\varepsilon(n-m-\lfloor n/2\rfloor-1)} =C\left(R/r\right)^\varepsilon.
\end{aligned}
\end{equation*}
Therefore, since $\varepsilon>0$ and $C>0$ were arbitrary, we conclude that $\dim_L K^\om=0$.
\end{proof}

\begin{example}\label{ex:bad-lower-spectrum}
We construct a bad sequence $\om\in(D_2^2)^{\N_0}$ such that
\begin{equation*}
\dim_L K^\om=0,\qquad \dim_L^\theta K^\om=\dim_A^\theta K^\om=\frac{\log\lambda_{2,2}}{\log2}\quad\forall\,0<\theta<1.
\end{equation*}
Let $\Delta=\bigcup_{j\in\N} \bigl([2^{j^2},2^{j^2}+j)\cap\N\bigr)$.
For $n\in \N_{\ge2}$, if $j>\lfloor\sqrt{\log_2 n}\rfloor$, then $[2^{j^2},2^{j^2}+j)\cap[0,n)\cap\N=\emptyset$.
It follows that
\begin{equation}\label{eq:delta}
\#(\Delta\cap[0,n)) \le\sum_{j=1}^{\lfloor\sqrt{\log_2 n}\rfloor}j = \frac{\lfloor\sqrt{\log_2 n}\rfloor (\lfloor\sqrt{\log_2 n}\rfloor+1)}2 \le \frac{\log_2 n+\sqrt{\log_2 n}}2 \le\log_2 n.
\end{equation}

Define $\om=\om^0\om^1\cdots\in(D_2^2)^{\N_0}$ by setting $\om^n=00$ if $\#(\Delta\cap[0,n])$ is even, and $\om^n=11$ otherwise, for all $n\in\N_0$.
It follows that $\om^n\ne\om^{n-1}$ if and only if $n\in\Delta$, and hence $\boldsymbol{\chi}(\omega^n)=\mathbf0^1$ if and only if $n\in\Delta$ for any $n\in\N$.
Since $\Delta$ contains arbitrarily long consecutive integers, $\om$ is a bad sequence.

For any $k,n\in\N_{\geq 2}$ and $\sd\in\Sigma_k^\om$, by \eqref{eq:T} and \eqref{eq:Nsd}, we have $$\mathbf N_{k+n-2}^\om(\sd)T_2 =\bigl(|\Sigma_{k+n}^\om(\sd)|-|\Sigma_{k+n-1}^\om(\sd)|,|\Sigma_{k+n-1}^\om(\sd)|\bigr).$$
Since  $\lambda_{2,2}\in (1,2)$ and \(1\le|\Sigma_{k+1}^\om(\sd)|\le2\), by \eqref{eq:b-1leqn+1leqb-sd}, we obtain $$(0,1)\le\mathbf N_k^\om(\sd)T_2\le(2,2)\le2(1,\lambda_{2,2}).$$
Note that $\widetilde A_{2,2}(\boldsymbol x)$ is nonnegative. By \eqref{eq:descendant-transfer}, it follows that
\begin{equation}\label{eq:01leq Nleq 22}
\left\|(0,1)\prod_{i=k+1}^{k+n-2}\widetilde A_{2,2}(\boldsymbol{\chi}(\omega^i))\right\|\leq |\Sigma_{k+n}^\om(\sd)| \leq \left\|2(1,\lambda_{2,2})\prod_{i=k+1}^{k+n-2}\widetilde A_{2,2}(\boldsymbol{\chi}(\omega^i))\right\|.
\end{equation}
Recall that \(\lambda_{2,2}^2=\lambda_{2,2}+1\).
Since  $\widetilde A_{2,2}(\mathbf0^1) =\begin{pmatrix}1&1\\0&1\end{pmatrix}$ and $\widetilde A_{2,2}(\mathbf1^1) =\begin{pmatrix}0&1\\1&1\end{pmatrix}$, we have
\begin{equation}\label{eq:bad-vector-comparison}
  (1,\lambda_{2,2})\widetilde A_{2,2}(\mathbf1^1) =\lambda_{2,2}(1,\lambda_{2,2}),\quad (1,\lambda_{2,2}) \le(1,\lambda_{2,2})\widetilde A_{2,2}(\mathbf0^1) \le\lambda_{2,2}(1,\lambda_{2,2}).
\end{equation}
Since $(0,1)\widetilde A_{2,2}(\mathbf1^1) =(1,1)\ge\lambda_{2,2}^{-1}(1,\lambda_{2,2})$, we obtain
\begin{equation*}
\left\|(0,1)\widetilde A_{2,2}(\mathbf1^1)^n\right\| \ge\lambda_{2,2}^{-1} \left\|(1,\lambda_{2,2})\widetilde A_{2,2}(\mathbf1^1)^{n-1}\right\| =\lambda_{2,2}^{n-2}\left\|(1,\lambda_{2,2})\right\| =\lambda_{2,2}^n \quad\forall n\in\N.
\end{equation*}
Note that $\boldsymbol\chi^n=\mathbf0^1$ if and only if $n\in\Delta$.
By \eqref{eq:01leq Nleq 22} and \eqref{eq:bad-vector-comparison}, we have
\begin{equation}\label{eq:bad-descendant-polynomial1}
|\Sigma_{k+n}^\om(\sd)| \ge\left\|(0,1)\widetilde A_{2,2}(\mathbf1^1)^{n-2-\#(\Delta\cap[k+1,k+n-1))}\right\| \ge\lambda_{2,2}^{n-2-\#(\Delta\cap[k+1,k+n-1))},
\end{equation}
and
\begin{equation}\label{eq:bad-descendant-polynomial2}
|\Sigma_{k+n}^\om(\sd)|\le 2\left\|(1,\lambda_{2,2})\prod_{i=k+1}^{k+n-2}\widetilde A_{2,2}(\boldsymbol{\chi}(\omega^i))\right\| \le 2\lambda_{2,2}^{n-2}\|(1,\lambda_{2,2})\|=2\lambda_{2,2}^{n}.
\end{equation}
Fix $0<\theta<1$.
For any sufficiently small \(r>0\), take \(k\in\N\) such that $2^{-(k+1)/\theta}<r\le2^{-k/\theta}$.
For any $x\in K^\om$, choose $\sd\in\Sigma_{k+1}^\om$ such that $x\in I_\sd\subseteq B(x,r^\theta)$.
Since $r^{\theta}\le2^{-k}$, we have
\begin{equation*}
4^{-1}\min_{\sd\in\Sigma_{k+1}^\om} |\Sigma_{\lfloor k/\theta\rfloor}^\om(\sd)|\le N_r(B(x,r^\theta)\cap K^\om)\le4\max_{\sd\in\Sigma_k^\om} |\Sigma_{\lceil(k+1)/\theta\rceil}^\om(\sd)| \quad \forall x\in K^\om.
\end{equation*}
Together with \eqref{eq:delta}, \eqref{eq:bad-descendant-polynomial1} and \eqref{eq:bad-descendant-polynomial2}, we have
\begin{equation*}
4^{-1}\lambda_{2,2}^{\lfloor k/\theta\rfloor-k-3-\log_2\lfloor k/\theta\rfloor} \le N_r(B(x,r^\theta)\cap K^\om) \le8\lambda_{2,2}^{\lceil(k+1)/\theta\rceil-k} \quad\forall x\in K^\om.
\end{equation*}
Since $2^{-(k+1)/\theta}<r\le2^{-k/\theta}$, by the definitions of $\dim_A^\theta K^\om$ and $\dim_L^\theta K^\om$, it follows that
\begin{equation*}
\dim_A^\theta K^\om =\dim_L^\theta K^\om =\frac{\log\lambda_{2,2}}{\log2}>0 \quad\forall 0<\theta<1.
\end{equation*}
\end{example}

\section{Dimension bounds, regularity and stability}
\label{sec:Ahlfors regular}

In this section, we prove Theorems \ref{thm:dimension-bounds}, \ref{thm:H=P=B=AOPup} and \ref{thm:invariance of dimensions}.
We first establish dimension bounds for $K^\omega$.
We then derive dimension formulas when the overlap indicator sequence is eventually periodic and establish Ahlfors regularity if $\om$ is not bad.
Finally, we study dimension stability under sparse perturbations of the overlap indicators.

\begin{lemma}\label{lem:spectral-radii}
For any $m,b\in\N_{\ge2}$, let $\lambda_{m,b}$ and $\eta_{m,b}$ be the largest real roots of
\begin{equation*}
x^m-(b-1)(x^{m-1}+x^{m-2}+\cdots+x+1)=0 \quad\text{and}\quad x^m-bx^{m-1}+1=0,
\end{equation*}
respectively.
Then $\lambda_{m,b}\in(b-1,b)$. Moreover, $\eta_{2,2}=1$ and if $(m,b)\ne(2,2)$, then $\max\{3/2,b-1\}\leq\eta_{m,b}<b$.
Furthermore,
\begin{equation}\label{eq:A1 and A0}
\rho\bigl(A_{m,b}(\mathbf1^{m-1})\bigr) =\rho\bigl(\widetilde A_{m,b}(\mathbf1^{m-1})\bigr) =\lambda_{m,b}, \quad \rho\bigl(A_{m,b}(\mathbf0^{m-1})\bigr) =\rho\bigl(\widetilde A_{m,b}(\mathbf0^{m-1})\bigr) =\eta_{m,b}.
\end{equation}
\end{lemma}
\begin{proof}
Let $f(x):=x^m-(b-1)\sum_{j=0}^{m-1}x^j$.
It is easy to verify that $f(b-1)<0$ and $f(x)\ge f(b)=1$ for all $x\ge b$.
By the intermediate value theorem, $\lambda_{m,b}\in(b-1,b)$.

Let $g(x):=x^m-bx^{m-1}+1$.
If $(m,b)=(2,2)$, then $g(x)=(x-1)^2$, so $\eta_{2,2}=1$.
If $(m,b)\neq (2,2)$, we have $g(x)\ge g(b)=1$ for all $x\ge b$ and
\begin{equation*}
g(b-1)=1-(b-1)^{m-1}\le0,\quad  g(3/2)=1-\left(b-3/2\right)\left(3/2\right)^{m-1}\le-1/8<0.
\end{equation*}
By the intermediate value theorem, we have $\max \left\{3/2, b-1\right\}\leq \eta_{m,b}<b$ if $(m,b)\neq (2,2)$.

By \eqref{eq:A_{m,b}^{(n)}}, the characteristic polynomials of $A_{m,b}(\mathbf1^{m-1})$ and $A_{m,b}(\mathbf0^{m-1})$ are $f$ and $g$, respectively.
Since $\widetilde A_{m,b}(\boldsymbol x)=T_m^{-1}A_{m,b}(\boldsymbol x)T_m $ is nonnegative, the Perron--Frobenius theorem gives \eqref{eq:A1 and A0}.
\end{proof}

\begin{proof}[Proof of Theorem  \ref{thm:dimension-bounds}]
By Theorems \ref{thm:general-result} and \ref{thm:local-dimension-spectra}, it suffices to show that
\begin{equation*}
\eta_{m,b}^n \le |\Sigma_{k+n}^\omega|/|\Sigma_k^\omega| \le b^{m-1}\lambda_{m,b}^n \quad\forall k,n\in\N_0.
\end{equation*}

For the lower bound, it suffices to show that $|\Sigma_{n+1}^\omega|\ge\eta_{m,b}|\Sigma_n^\omega|$ for all $n\in\N_0$.
For $0\le n<m-1$, this follows from $|\Sigma_{n+1}^\omega|=b|\Sigma_n^\omega|$ and $\eta_{m,b}<b$.
Let $n\in \N_{\ge m-1}$ and suppose that the inequality holds for all $0\le i<n$.
By \eqref{eq:upperandlower}, we obtain
\begin{equation*}
|\Sigma_{n+1}^\omega| \ge b|\Sigma_n^\omega|-|\Sigma_{n-m+1}^\omega| \ge\bigl(b-\eta_{m,b}^{-(m-1)}\bigr)|\Sigma_n^\omega| =\eta_{m,b}|\Sigma_n^\omega|,
\end{equation*}
where the last equality follows from $\eta_{m,b}^m-b\eta_{m,b}^{m-1}+1=0$.

For the upper bound, fix $k\in\N_0$.
For $0\le n<m$, this follows from \eqref{eq:b-1leqn+1leqb} and $\lambda_{m,b}\ge1$.
Let $n\ge m$ and suppose that the inequality holds for all $0\le i<n$.
By \eqref{eq:upperandlower}, we obtain
\begin{equation*}
|\Sigma_{k+n}^\omega| \le(b-1)\sum_{j=1}^m|\Sigma_{k+n-j}^\omega| \le b^{m-1}|\Sigma_k^\omega|(b-1) \sum_{j=1}^m\lambda_{m,b}^{n-j} =b^{m-1}\lambda_{m,b}^n|\Sigma_k^\omega|,
\end{equation*}
where the last equality follows from $\lambda_{m,b}^m=(b-1)\sum_{j=0}^{m-1}\lambda_{m,b}^j$.
This completes the proof.
\end{proof}

\begin{example}
  Let \(\om=\om^0\om^1\cdots\in(D_b^m)^{\N_0}\) with $\om^k=0^m$ for all \(k\in\N_0\).
Then \(\boldsymbol\chi(\om^k)=\mathbf1^{m-1}\) for all \(k\in\N_{\geq m}\), and \(\om\) is not bad.
By Theorem \ref{thm:local-dimension-spectra}, Gelfand's formula \cite[Corollary~5.6.14]{Horn-Johnson-2013} and \eqref{eq:A1 and A0}, we obtain
\begin{equation*}
\dim_L K^\om=\dim_A K^\om=\lim_{n\to\infty}\frac{\log\|A_{m,b}(\mathbf1^{m-1})^n\|}{n\log b}=\frac{\log\rho(A_{m,b}(\mathbf1^{m-1}))}{\log b} =\frac{\log\lambda_{m,b}}{\log b}.
\end{equation*}

Let \(\tau=\tau^0\tau^1\cdots\in(D_b^m)^{\N_0}\) with $\tau^k=0^{m-1}1$ for all \(k\in\N_0\).
Then \(\boldsymbol\chi(\tau^k)=\mathbf0^{m-1}\) for all \(k\in\N\).
By the same argument, we have
\begin{equation*}
\dim_A K^\tau=\lim_{n\to\infty}\frac{\log\|A_{m,b}(\mathbf0^{m-1})^n\|}{n\log b}=\frac{\log\rho(A_{m,b}(\mathbf0^{m-1}))}{\log b} =\frac{\log\eta_{m,b}}{\log b}.
\end{equation*}
Moreover, if \(b\ge3\), then \(\tau\) is not bad and \(\dim_L K^\tau=\frac{\log\eta_{m,b}}{\log b}\); if \(b=2\), then \(\tau\) is bad and \(\dim_L K^{\tau}=0\).
\end{example}

\begin{proposition}\label{prop:Ahlfors-regular}
Let $\om\in(D_b^m)^{\N_0}$ and $s>0$.
Then $K^\om$ is $s$-Ahlfors regular if and only if $\om$ is not bad and there exists $C\ge1$ such that
\begin{equation}\label{eq:CbsNCbs}
C^{-1}b^{sn}\le|\Sigma_n^\om|\le Cb^{sn}\quad\forall n\in\N_0.
\end{equation}
\end{proposition}
\begin{proof}
Suppose first that $K^\om$ is $s$-Ahlfors regular for some $s>0$.
Then $\dim_L K^\om=s>0$, and hence $\om$ is not bad by Theorem~\ref{thm:local-dimension-spectra}.
Moreover, there exists $c\ge1$ such that
\begin{equation*}
c^{-1}r^s\le\mathcal H^s(K^\om\cap B(x,r))\le cr^s\quad\forall x\in K^\om,\quad 0<r<1.
\end{equation*}
For any $n\in\N$ and any $\sd\in\Sigma_n^\om$, we can choose $x_\sd\in K^\om\cap I_\sd$ such that $I_\sd\subseteq B(x_\sd,b^{-n})$ and then
\begin{equation*}
\mathcal H^s(K^\om)\le\sum_{\sd\in\Sigma_n^\om}\mathcal H^s(K^\om\cap B(x_\sd,b^{-n}))\le cb^{-sn}|\Sigma_n^\om|.
\end{equation*}
For $x\in K^\om$, $B(x,b^{-n})$ intersects at most four intervals in $\{I_\sd:\sd\in\Sigma_n^\om\}$, it follows that
\begin{equation*}
\mathcal H^s(K^\om)\geq 4^{-1} \sum_{\sd\in\Sigma_n^\om}\mathcal H^s(K^\om\cap B(x_\sd,b^{-n}))\geq (4c)^{-1}b^{-sn}|\Sigma_n^\om|.
\end{equation*}
Since $0<\mathcal H^s(K^\om)<\infty$ by the $s$-Ahlfors regularity, we obtain \eqref{eq:CbsNCbs}.

Conversely, suppose that $\om$ is not bad and \eqref{eq:CbsNCbs} holds for some $C\ge1$.
 By \eqref{eq:nonbad-count-comparison} and \eqref{eq:CbsNCbs}, we have
\begin{equation}\label{eq:preceding estimate}
C_1^{-1}C^{-2}b^{sn}\le|\Sigma_{k+n}^\om(\sd)|\le C_1C^2b^{sn}\quad\forall k,n\in\N_0,\quad\forall\sd\in\Sigma_k^\om.
\end{equation}
It suffices to show that there exists a constant $c\ge1$ such that
\begin{equation}\label{eq:Ahlfors-regular1}
c^{-1}r^s\le\mathcal H^s(K^\om\cap B(x,r))\le cr^s \quad \forall 0<r<b^{-m}, \quad \forall x\in K^\om.
\end{equation}

Fix $0<r<b^{-m}$ and $x\in K^\om$.
Choose $k_0\in\N_{\ge m}$ such that
\begin{equation}\label{eq:r}
b^{-k_0-1}\le r<b^{-k_0}.
\end{equation}
We first show the upper bound in \eqref{eq:Ahlfors-regular1}.
Since $r<b^{-k_0}$, the ball $B(x,r)$ intersects at most three intervals in $\{I_\sd:\sd\in\Sigma_{k_0}^\om\}$, denoted by $I_{\mathbf{c}_1}, I_{\mathbf{c}_2}, I_{\mathbf{c}_3}$ with $\mathbf{c}_i\in\Sigma_{k_0}^\omega$ for $1\le i\le3$.
That is, $K^\om\cap B(x,r)\subset I_{\sc_1}\cup I_{\sc_2}\cup I_{\sc_3}$.
For $n\in\N$, the family of intervals $\mathcal I_n:=\{I_\sd:\sd\in\Sigma_{k_0+n}^\om(\sc_1)\cup\Sigma_{k_0+n}^\om(\sc_2)\cup\Sigma_{k_0+n}^\om(\sc_3)\}$ forms a $b^{-(k_0+n)}$-covering of $K^\om\cap B(x,r)$.
Since $s\leq 1$, by \eqref{eq:preceding estimate} and \eqref{eq:r}, we obtain
\begin{equation*}
\sum_{I \in \mathcal{I}_n} (\diam(I))^s \leq |\mathcal{I}_n| b^{-s(k_0+n)}\leq \sum_{i=1}^3|\Sigma_{k_0+n}^\om(\sc_i)|b^{-s(k_0+n)} \le3C_1C^2b^{sn}b^{-s(k_0+n)} \le3C_1C^2br^s.
\end{equation*}
This implies that $\mathcal H^s(K^\om\cap B(x,r))\le3bC_1C^2r^s$.

For the lower bound in \eqref{eq:Ahlfors-regular1}, since $K^\om\cap B(x,r)$ is compact, it suffices to show that for any finite open $b^{-k_0}$-covering $\{U_i\}_{i=1}^q$ of $K^\om\cap B(x,r)$,
\begin{equation*}
\sum_{i=1}^q\bigl(\diam(U_i)\bigr)^s \ge c^{-1}r^s.
\end{equation*}
Let $\{U_i\}_{i=1}^q$ be an open $b^{-k_0}$-covering of $K^\om\cap B(x,r)$.
For each $1\le i\le q$, choose $k_i\in\N_{\ge k_0}$ such that
\begin{equation}\label{eq:diam-U-i}
b^{-(k_i+1)}\le\diam(U_i)<b^{-k_i}.
\end{equation}
Then the set $U_i$ intersects at most two intervals in $\{I_\sd:\sd\in\Sigma_{k_i}^\om\}$, denoted by $I_{\sc_i},I_{\widetilde{\sc}_i}$, with $\sc_i,\widetilde{\sc}_i\in\Sigma_{k_i}^\om$.
Since $r\ge b^{-(k_0+1)}$, we can find $\sc\in\Sigma_{k_0+1}^\om$ such that $x\in I_\sc\subseteq B(x,r)$.
Fix an integer $k>\max\{k_0+1,k_1,\ldots,k_q\}$.
Since $K^\om\cap I_\sc\subseteq K^\om\cap B(x,r)$ and $\{U_i\}_{i=1}^q$ is a cover of $K^\om\cap B(x,r)$, we have
\begin{equation*}
\Sigma_k^\om(\sc)\subseteq \bigcup_{i=1}^q \bigl(\Sigma_k^\om(\sc_i) \cup\Sigma_k^\om(\widetilde{\sc}_i)\bigr).
\end{equation*}
By \eqref{eq:preceding estimate}, we obtain
\begin{equation*}
C_1^{-1}C^{-2}b^{s(k-k_0-1)} \le|\Sigma_k^\om(\sc)| \le\sum_{i=1}^q \bigl(|\Sigma_k^\om(\sc_i)| +|\Sigma_k^\om(\widetilde{\sc}_i)|\bigr) \le2C_1C^2\sum_{i=1}^qb^{s(k-k_i)}.
\end{equation*}
It follows that
\begin{equation*}
\frac{b^{-s(k_0+1)}}{2C_1^2C^4} \le\sum_{i=1}^qb^{-sk_i}.
\end{equation*}
This, together with \eqref{eq:r} and \eqref{eq:diam-U-i}, implies that
\begin{equation*}
\sum_{i=1}^q\bigl(\diam(U_i)\bigr)^s \ge\sum_{i=1}^q b^{-s(k_i+1)}  \ge\frac{b^{-s(k_0+2)}}{2C_1^2C^4} \ge\frac{r^s}{2C_1^2C^4b^{2s}}\ge\frac{r^s}{2C_1^2C^4b^2},
\end{equation*}
where the last inequality follows from $s\leq 1$.
Hence, \eqref{eq:Ahlfors-regular1} holds by taking $c=\max\{3bC_1C^2,2C_1^2C^4b^2\}$, completing the proof.
\end{proof}

For $m\in\N_{\ge2}$, set
\begin{equation}\label{eq:U}
V:=\left\{\mathbf v=(v_m,\ldots,v_1)\in\R^m: \|\mathbf v\|=1,\ v_1>0,\ \frac32v_i\le v_{i+1}\le bv_i \quad\forall 1\le i<m\right\}.
\end{equation}

\begin{lemma}\label{lem:prebound-positive}
Fix $p\in\N$ and $\boldsymbol x^1,\boldsymbol x^2,\ldots,\boldsymbol x^p \in D_2^{m-1}$.
If $(m,b)\ne(2,2)$ or $\sum_{i=1}^{p}\|\boldsymbol x^i\|>0$, there exists $C_2\ge1$ such that  for any $n\in\N$ and any $\mathbf v\in V$,
\begin{equation*}
C_2^{-1}\rho\left(\prod_{i=1}^p A_{m,b}(\boldsymbol x^i)\right)^n \le \left\|\mathbf v\left(\prod_{i=1}^p A_{m,b}(\boldsymbol x^i)\right)^n\right\| \le C_2\rho\left(\prod_{i=1}^p A_{m,b}(\boldsymbol x^i)\right)^n.
\end{equation*}
\end{lemma}
\begin{proof}
For any $\mathbf v=(v_m,\ldots,v_1)\in V$, by \eqref{eq:U} we have $1=\sum_{j=1}^m v_j\le\sum_{j=0}^{m-1}b^jv_1\le b^mv_1$.
It follows that
\begin{equation*}
v_{j+1}-v_j\ge v_j/2\geq v_1/2\geq (2b^m)^{-1} \quad \forall 1\leq j<m.
\end{equation*}
By \eqref{eq:T} we obtain $\mathbf vT_m=(v_m-v_{m-1},\ldots,v_2-v_1,v_1)$ and hence
\begin{equation}\label{eq:vT-bounds1}
(2b^m)^{-1}\le(\mathbf vT_m)_j\le1 \quad\forall 1\le j\le m,\quad\forall\mathbf v\in V.
\end{equation}
Fix $n\in\N$ and $\mathbf v\in V$.
Since $\widetilde A_{m,b}(\boldsymbol x)$ is nonnegative, by \eqref{eq:B} and \eqref{eq:vT-bounds1}, we have
\begin{equation}\label{eq:vT-bounds}
(2b^m)^{-1}\left\|\left(\prod_{i=1}^p \widetilde A_{m,b}(\boldsymbol x^i)\right)^n\right\|\leq \left\|(\mathbf vT_m)\left(\prod_{i=1}^p \widetilde A_{m,b}(\boldsymbol x^i)\right)^n\right\|\leq \left\|\left(\prod_{i=1}^p \widetilde A_{m,b}(\boldsymbol x^i)\right)^n\right\|.
\end{equation}
Since $\widetilde A_{m,b}(\boldsymbol x) =T_m^{-1}A_{m,b}(\boldsymbol x)T_m$, we obtain
\begin{equation*}
\|T_m\|^{-1} \left\|(\mathbf vT_m)\left(\prod_{i=1}^p \widetilde A_{m,b}(\boldsymbol x^i)\right)^n\right\|\leq \left\|\mathbf v\left(\prod_{i=1}^p A_{m,b}(\boldsymbol x^i)\right)^n\right\| \le\|T_m^{-1}\| \left\|(\mathbf vT_m)\left(\prod_{i=1}^p \widetilde A_{m,b}(\boldsymbol x^i)\right)^n\right\|.
\end{equation*}
Combining this with \eqref{eq:vT-bounds} gives
\begin{equation}\label{eq:vector-product-comparison}
\frac{1}{2b^m\|T_m\|} \left\|\left(\prod_{i=1}^p \widetilde A_{m,b}(\boldsymbol x^i)\right)^n\right\| \le \left\|\mathbf v\left(\prod_{i=1}^p A_{m,b}(\boldsymbol x^i)\right)^n\right\| \le \|T_m^{-1}\| \left\|\left(\prod_{i=1}^p \widetilde A_{m,b}(\boldsymbol x^i)\right)^n\right\|.
\end{equation}
Since \(\prod_{i=1}^p\widetilde A_{m,b}(\boldsymbol x^i)=T_m^{-1}\left(\prod_{i=1}^p A_{m,b}(\boldsymbol x^i)\right)T_m\), by \eqref{eq:vector-product-comparison}, it suffices to show that there exists $c\ge1$ such that
\begin{equation*}
c^{-1}\rho\left(\prod_{i=1}^p \widetilde A_{m,b}(\boldsymbol x^i)\right)^n \le \left\|\left(\prod_{i=1}^p \widetilde A_{m,b}(\boldsymbol x^i)\right)^n\right\| \le c\rho\left(\prod_{i=1}^p \widetilde A_{m,b}(\boldsymbol x^i)\right)^n \quad\forall n\in\N.
\end{equation*}

Suppose first that $b=2$, $m\in \N_{\ge3}$ and $\sum_{i=1}^p\|\boldsymbol x^i\|=0$.
Then $\boldsymbol x^i=\mathbf0^{m-1}$ for all $1\le i\le p$.
Let
\begin{equation*}
\mathbf w=\left(w_1,w_2,\ldots, w_m\right)=\left(1,\eta_{m,2}^{-1},\ldots, \eta_{m,2}^{-(m-2)}, \eta_{m,2}^{-(m-2)}/(\eta_{m,2}-1)\right).
\end{equation*}
By \eqref{eq:B} and Lemma \ref{lem:spectral-radii}, we obtain $\mathbf w\widetilde A_{m,2}(\mathbf0^{m-1}) =\eta_{m,2}\mathbf w$ and
\begin{equation*}
\min_{1\le j\le m}w_j=\eta_{m,2}^{-(m-2)} \ge2^{-(m-2)}, \qquad \max_{1\le j\le m}w_j=1.
\end{equation*}
Note that $\widetilde A_{m,b}(\boldsymbol x)$ is nonnegative. It follows that
\begin{equation*}
2^{-2(m-2)} \left\|\widetilde A_{m,2}(\mathbf0^{m-1})^{pn}\right\|\le \mathbf w\widetilde A_{m,2}(\mathbf0^{m-1})^{pn} \mathbf w^{\mathsf T} =\eta_{m,2}^{pn}\sum_{j=1}^m w_j^2\le \left\|\widetilde A_{m,2}(\mathbf0^{m-1})^{pn}\right\|.
\end{equation*}
Together with $\rho\bigl(\widetilde A_{m,2}(\mathbf0^{m-1})\bigr)=\eta_{m,2}$ by \eqref{eq:A1 and A0}, this yields the desired conclusion.

Next, suppose that $b\ge3$ or $\sum_{i=1}^p\|\boldsymbol x^i\|>0$.
Let $e_1,e_2,\ldots,e_m$ denote the standard basis row vectors.
For any $\boldsymbol x=(x_1,\ldots, x_{m-1})\in D_2^{m-1}$, by \eqref{eq:B}, it follows that
\begin{equation}\label{eq:ej to ej+1}
e_j\widetilde A_{m,b}(\boldsymbol x) =\left(b-1+(b-1)\sum_{i=1}^{j-1}x_i-x_j\right)e_1 +e_{j+1} \ge e_{j+1} \quad\forall 1\le j<m,
\end{equation}
and
\begin{equation}\label{eq:ej to ej+12}
e_m\widetilde A_{m,b}(\boldsymbol x) =\left(b-2+(b-1)\|\boldsymbol x\|\right)e_1+e_m \ge e_m.
\end{equation}
Since
\begin{equation*}
(e_1+e_m)\widetilde A_{m,b}(\boldsymbol x) =\left(2b-3-x_1+(b-1)\|\boldsymbol x\|\right)e_1 +e_2+e_m \ge e_1+e_2+e_m,
\end{equation*}
by \eqref{eq:ej to ej+1}, we have
\begin{equation}\label{eq:1-je to j+1}
\left(\sum_{i=1}^j e_i+e_m\right) \widetilde A_{m,b}(\boldsymbol x) \ge\sum_{i=1}^{j+1}e_i+e_m \quad\forall 1\le j<m.
\end{equation}
Since $b\ge3$ or $\sum_{i=1}^p\|\boldsymbol x^i\|>0$, we have $b-2+(b-1)\|\boldsymbol x^{i_0}\|\ge1$ for some $1\leq i_0\leq p$.
By \eqref{eq:ej to ej+12}, it follows that
\begin{equation*}
e_m\widetilde A_{m,b}(\boldsymbol x^{i_0}) =\left(b-2+(b-1)\|\boldsymbol x^{i_0}\|\right)e_1+e_m \ge e_1+e_m.
\end{equation*}
Using \eqref{eq:ej to ej+12} and \eqref{eq:1-je to j+1}, we obtain
\begin{equation}\label{eq:ej to ej+13}
e_m\prod_{i=1}^p \widetilde A_{m,b}(\boldsymbol x^i) \ge e_1+e_m.
\end{equation}
Note that $\widetilde A_{m,b}(\boldsymbol x^i)$ is nonnegative and has no zero columns.
By \eqref{eq:ej to ej+1}--\eqref{eq:ej to ej+13}, it follows that for $1\le j\le m$,
\begin{equation*}
e_j\left(\prod_{i=1}^p \widetilde A_{m,b}(\boldsymbol x^i)\right)^{2m-1} \ge e_m\left(\prod_{i=1}^p \widetilde A_{m,b}(\boldsymbol x^i)\right)^m \ge (e_1+e_m)\left(\prod_{i=1}^p \widetilde A_{m,b}(\boldsymbol x^i)\right)^{m-1} \ge\sum_{i=1}^m e_i.
\end{equation*}
Thus $\prod_{i=1}^p\widetilde A_{m,b}(\boldsymbol x^i)$ is a primitive nonnegative matrix (cf. \cite[Theorem 4.5.8]{Lind_Marcus_1995}).
By the Perron--Frobenius theorem \cite[Theorem 4.5.12]{Lind_Marcus_1995}, this yields the desired conclusion.
\end{proof}

\begin{proof}[Proof of Theorem \ref{thm:H=P=B=AOPup}]
Let $\om=\om^0\om^1\cdots\in(D_b^m)^{\N_0}$ satisfy
\begin{equation*}
\boldsymbol{\chi}(\omega^{k+p})=\boldsymbol{\chi}(\omega^k) \quad\forall k\ge n_0.
\end{equation*}
By Lemma \ref{lem:bound-cardinality}, it follows that
\begin{equation}\label{eq:k+p=k}
\mathbf N_{j+pn}^\om=\mathbf N_j^\om\left(\prod_{i=1}^p A_{m,b}(\boldsymbol{\chi}(\omega^{j+i}))\right)^n \quad \forall j\in \N_{\geq n_0} ,\quad\forall n\in\N_0.
\end{equation}
Set $\rho:=\rho\left(\prod_{i=1}^p A_{m,b}(\boldsymbol{\chi}(\omega^{n_0+i}))\right)^{1/p}$.
We claim that if $(m,b)\ne(2,2)$ or $\sum_{i=n_0+1}^{n_0+p}\|\boldsymbol{\chi}(\omega^i)\|>0$, then $\rho>1$ and there exists $c_1>1$ such that
\begin{equation*}
c_1^{-1}\rho^n\le|\Sigma_n^\om|\le c_1\rho^n \quad\forall n\in\N_0.
\end{equation*}

If $(m,b)=(2,2)$, then $\sum_{i=n_0+1}^{n_0+p}\|\boldsymbol{\chi}(\omega^i)\|>0$, so $\boldsymbol{\chi}(\omega^{i_0})=\mathbf1^1$ for some $i_0\in\{n_0+1,\ldots,n_0+p\}$.
By Lemma \ref{lem:bound-cardinality}, it follows that $|\Sigma_{i_0+2}^\om|=|\Sigma_{i_0+1}^\om|+|\Sigma_{i_0}^\om|$, and hence, by \eqref{eq:b-1leqn+1leqb},
\begin{equation*}
\frac32\le |\Sigma_{i_0+2}^\om|/|\Sigma_{i_0+1}^\om| =1+|\Sigma_{i_0}^\om|/|\Sigma_{i_0+1}^\om| \le2.
\end{equation*}
Thus $\mathbf N_{i_0}^\om/\|\mathbf N_{i_0}^\om\|\in V$.
If $(m,b)\ne(2,2)$, by \eqref{eq:uniform-step-growth}, we also have $\mathbf N_{i_0}^\om/\|\mathbf N_{i_0}^\om\|\in V$.
By Lemma \ref{lem:prebound-positive} and \eqref{eq:k+p=k}, we obtain
\begin{equation}\label{eq:Nn0mtoNn0mpn}
C_2^{-1}\|\mathbf N_{i_0}^\om\|\rho^{np}\le\|\mathbf N_{i_0+pn}^\om\|\le C_2\|\mathbf N_{i_0}^\om\|\rho^{np} \quad\forall n\in\N_0.
\end{equation}
By \eqref{eq:b-1leqn+1leqb} and \eqref{eq:kleqk+1}, it follows that
\begin{equation}\label{eq:S to N to S}
k+1 \le|\Sigma_k^\om|\le\|\mathbf N_k^\om\|\le\sum_{i=1}^m b^i|\Sigma_k^\om|\le b^{m+1}|\Sigma_k^\om|\le b^{k+m+1}\quad \forall k\in\N_0.
\end{equation}
Since $i_0+pn+1\le\|\mathbf N_{i_0+pn}^\om\|\le C_2\|\mathbf N_{i_0}^\om\|\rho^{np}$ for all $n\in\N_0$, we have $\rho>1$.
For any $k\in \N_{\ge i_0}$, choose $n\in\N_0$ such that $i_0+np\le k<i_0+(n+1)p$.
By \eqref{eq:b-1leqn+1leqb}, \eqref{eq:Nn0mtoNn0mpn} and \eqref{eq:S to N to S},
\begin{equation*}
|\Sigma_k^\om|\ge|\Sigma_{i_0+np}^\om|\ge b^{-(m+1)}\|\mathbf N_{i_0+np}^\om\|\ge C_2^{-1}b^{-(m+1)}\|\mathbf N_{i_0}^\om\|\rho^{np}\ge C_2^{-1}b^{-(m+1)}\rho^{k-i_0-p}
\end{equation*}
and
\begin{equation*}
|\Sigma_k^\om|\le b^p|\Sigma_{i_0+np}^\om|\le b^p\|\mathbf N_{i_0+np}^\om\|\le C_2b^p\|\mathbf N_{i_0}^\om\|\rho^{np}\le C_2b^{i_0+m+p+1}\rho^{k-i_0}.
\end{equation*}
Since $1\le|\Sigma_k^\om|\le b^k$ for $0\le k<i_0$, the claim follows.

If $(m,b)\ne(2,2)$ or $\sum_{i=n_0+1}^{n_0+p}\|\boldsymbol{\chi}(\omega^i)\|>0$, by the claim and Theorems \ref{thm:general-result} and \ref{thm:local-dimension-spectra}, we obtain
\begin{equation*}
\dim_H K^\om=\dim_A K^\om =\frac{\log\rho}{\log b}=s.
\end{equation*}
If $(m,b)=(2,2)$ and $\sum_{i=n_0+1}^{n_0+p}\|\boldsymbol{\chi}(\omega^i)\|=0$, then $\boldsymbol{\chi}(\omega^n)=\mathbf0^{m-1}$ for all $n\ge n_0$.
Since $\widetilde A_{2,2}(\mathbf0^1)=\begin{pmatrix}1&1\\0&1\end{pmatrix}$, we have  $\widetilde A_{2,2}(\mathbf0^1)^n=\begin{pmatrix}1&n\\0&1\end{pmatrix}$ for all $n\in\N$ and $\rho=\rho(A_{2,2}(\mathbf0^1))=\rho(\widetilde A_{2,2}(\mathbf0^1))=1$.
Thus there exists $c_2\ge1$ such that
\begin{equation*}
c_2^{-1}\le\left\|\prod_{i=k+1}^{k+n}\widetilde A_{2,2}(\boldsymbol{\chi}(\omega^i))\right\|\le c_2(n+2) \quad\forall k,n\in\N.
\end{equation*}
By \eqref{eq:conjugate-products} and Theorems \ref{thm:general-result} and \ref{thm:local-dimension-spectra}, we obtain
\begin{equation*}
\dim_H K^\om=\dim_A K^\om=0=\frac{\log\rho}{\log2}=s.
\end{equation*}

Since $|\Sigma_n^\om|\ge n+1$ by \eqref{eq:kleqk+1}, $K^\om$ is infinite and hence $s>0$.
If $\om$ is not bad, then $(m,b)\ne(2,2)$ or $\sum_{i=n_0+1}^{n_0+p}\|\boldsymbol{\chi}(\omega^i)\|>0$.
By Proposition \ref{prop:Ahlfors-regular} and the claim, $K^\om$ is $\frac{\log\rho}{\log b}$-Ahlfors regular.
Conversely, if $K^\om$ is $s$-Ahlfors regular, by Proposition~\ref{prop:Ahlfors-regular}, $\om$ is not bad.
\end{proof}

\begin{proof}[Proof of Theorem \ref{thm:invariance of dimensions}]
For $\om=\om^0\om^1\cdots,\tau=\tau^0\tau^1\cdots\in(D_b^m)^{\mathbb N_0}$, we write $\Gamma_{k,k+n}:=\Gamma_{k,k+n}(\om,\tau)$ for simplicity for any $k,n\in\N$.
Fix $k,n\in\N$ and let $k_1<k_2<\cdots<k_{\Gamma_{k,k+n}}$ be the indices at which $\boldsymbol\chi(\om^i)\ne\boldsymbol\chi(\tau^i)$ for $k\le i\le k+n$.
Set $k_0=k$ and $k_{\Gamma_{k,k+n}+1}=k+n$.
Then
\begin{equation*}
\sum_{j=0}^{\Gamma_{k,k+n}}(k_{j+1}-k_j+1)=n+\Gamma_{k,k+n}+1.
\end{equation*}
By Jensen's inequality, we obtain
\begin{equation}\label{eq:Jensen inequality}
\frac{\sum_{j=0}^{\Gamma_{k,k+n}}\log(k_{j+1}-k_j+1)}{\Gamma_{k,k+n}+1}\le\log\left(\frac{n}{\Gamma_{k,k+n}+1}+1\right).
\end{equation}
For any $n_1,n_2\in\N$ with $n_1+1<n_2$, if $\boldsymbol\chi(\om^i)=\boldsymbol\chi(\tau^i)$ for all $n_1<i<n_2$, then Lemma \ref{lem:matrix-count-comparison} and \eqref{eq:b-1leqn+1leqb} give
\begin{equation*}
\begin{aligned}
\frac{|\Sigma_{n_2}^\om|}{|\Sigma_{n_1}^\om|}&\le b\frac{|\Sigma_{n_2-1}^\om|}{|\Sigma_{n_1}^\om|}\le bm^4b^{2m}\left\|\prod_{i=n_1+1}^{n_2-1}A_{m,b}(\boldsymbol\chi(\om^i))\right\|=bm^4b^{2m}\left\|\prod_{i=n_1+1}^{n_2-1}A_{m,b}(\boldsymbol\chi(\tau^i))\right\|\\
&\le m^8b^{4m+1}(n_2-n_1+1)\frac{|\Sigma_{n_2-1}^\tau|}{|\Sigma_{n_1}^\tau|}\le m^8b^{4m+1}(n_2-n_1+1)\frac{|\Sigma_{n_2}^\tau|}{|\Sigma_{n_1}^\tau|}.
\end{aligned}
\end{equation*}
The resulting comparison also holds when $n_1\le n_2\le n_1+1$ by \eqref{eq:b-1leqn+1leqb}.
It follows that
\begin{equation*}
\frac{|\Sigma_{k+n}^\om|}{|\Sigma_k^\om|}=\prod_{j=0}^{\Gamma_{k,k+n}}\frac{|\Sigma_{k_{j+1}}^\om|}{|\Sigma_{k_j}^\om|}\le(m^8b^{4m+1})^{\Gamma_{k,k+n}+1}\left(\prod_{j=0}^{\Gamma_{k,k+n}}(k_{j+1}-k_j+1)\right)\frac{|\Sigma_{k+n}^\tau|}{|\Sigma_k^\tau|}.
\end{equation*}
Using \eqref{eq:Jensen inequality} and interchanging $\om$ and $\tau$ gives
\begin{equation}\label{eq:sparse-window-log-comparison}
\frac{\left|\log\bigl(|\Sigma_{k+n}^\om|/|\Sigma_k^\om|\bigr)-\log\bigl(|\Sigma_{k+n}^\tau|/|\Sigma_k^\tau|\bigr)\right|}{\Gamma_{k,k+n}+1}\le\log(m^8b^{4m+1})+\log\left(\frac{n}{\Gamma_{k,k+n}+1}+1\right).
\end{equation}

For {\rm(i)}, since $|\Sigma_1^\om|=|\Sigma_1^\tau|=b$ and $\lim_{n\to\infty}\frac{1}{n}\Gamma_{1,n}(\om,\tau)=0$, the conclusion follows from \eqref{eq:sparse-window-log-comparison} and Theorems~\ref{thm:general-result} and \ref{thm:local-dimension-spectra}.

For {\rm(ii)}, since $\lim_{n\to\infty}\sup_{k\ge m}\frac{1}{n}\Gamma_{k,k+n}=0$, it follows from \eqref{eq:sparse-window-log-comparison} that
\begin{equation*}
\lim_{n\to\infty}\frac1n\sup_{k\ge m}\left|\log\bigl(|\Sigma_{k+n}^\om|/|\Sigma_k^\om|\bigr)-\log\bigl(|\Sigma_{k+n}^\tau|/|\Sigma_k^\tau|\bigr)\right|=0.
\end{equation*}
The conclusion now follows from Theorem~\ref{thm:local-dimension-spectra}.
\end{proof}

\begin{example}\label{rem:D}
Even if $\lim_{n\to\infty}\Gamma_{1,n}(\omega,\tau)/n=0$, the lower and Assouad dimensions of $K^\omega$ and $K^\tau$ need not coincide.
Let $\Delta$ be as in Example \ref{ex:bad-lower-spectrum} and take \(\omega=\omega^0\omega^1\cdots,\tau=\tau^0\tau^1\cdots \in(D_2^m)^{\mathbb N_0}\) such that $\omega^i=\tau^i$ for $i\notin\Delta$.
Since $\boldsymbol\chi(\omega^i)$ depends only on $\omega^{\max\{0,i-m+1\}},\ldots,\omega^i$, by \eqref{eq:delta}, it follows that
\begin{equation*}
\Gamma_{1,n}(\omega,\tau)\le m\,\#(\Delta\cap[0,n+1))\leq m\log_2(n+1).
\end{equation*}

For the lower dimension, define $\tau^i=0^m$ for all $i\in\N_0$, while $\omega^i=0^{m-1}1$ for $i\in\Delta$ and $\omega^i=0^m$ for $i\notin\Delta$.
For any $j\in \N_{\ge m}$, we have
\begin{equation*}
\boldsymbol\chi(\omega^i)=\mathbf0^{m-1},\qquad\boldsymbol\chi(\omega^i_{-})=\mathbf1^{m-2}\quad\forall\,2^{j^2}+m-1\le i<2^{j^2}+j.
\end{equation*}
Then $\omega$ is bad.
Since $\boldsymbol\chi(\tau^i)=\mathbf1^{m-1}$ for $i\in\N_{\ge m-1}$, $\tau$ is not bad.
By Theorem \ref{thm:local-dimension-spectra}, we obtain
\begin{equation*}
\dim_L K^\omega =0 <\dim_L K^\tau.
\end{equation*}

For the Assouad dimension, define $\tau^i=10^{m-1}$ for all $i\in\N_0$, while $\omega^i=0^m$ for $i\in\Delta$ and $\omega^i=10^{m-1}$ for $i\notin\Delta$.
Then $\boldsymbol\chi(\tau^i)=\mathbf0^{m-1}$ for all $i\ge1$.
By Theorem \ref{thm:H=P=B=AOPup}, it follows that
\begin{equation*}
\dim_A K^\tau = \frac{\log\rho(A_{m,2}(\mathbf0^{m-1}))}{\log2}.
\end{equation*}
For any $j\in \N_{\ge m}$, since $\omega^i=0^m$ for $2^{j^2}\le i<2^{j^2}+j$, we have
\begin{equation*}
\boldsymbol\chi(\omega^i)=\mathbf1^{m-1}, \quad\forall 2^{j^2}+m-1\le i<2^{j^2}+j.
\end{equation*}
Since $\eta_{m,2}^m-\sum_{i=0}^{m-1}\eta_{m,2}^i=-1<0$, the intermediate value theorem gives $\eta_{m,2}<\lambda_{m,2}$.
By Theorem \ref{thm:local-dimension-spectra}, Lemma \ref{lem:spectral-radii} and Gelfand's formula, we obtain
\begin{equation*}
\dim_A K^\omega \ge \frac{\log\rho(A_{m,2}(\mathbf1^{m-1}))}{\log2}>\frac{\log\rho(A_{m,2}(\mathbf0^{m-1}))}{\log2} = \dim_A K^\tau.
\end{equation*}
\end{example}

\section{Prescribed dimensions and Ahlfors regularity}
\label{sec:prescribed-dimensions}

In this section, we prove Theorem \ref{thm:intermediate value}.
We first construct $s$-Ahlfors regular survivor sets and then use this construction to prescribe $\dim_L K^\omega$, $\dim_H K^\omega$, $\dim_P K^\omega$ and $\dim_A K^\omega$ simultaneously.
In both cases, the corresponding sets of parameters $\omega$ have Hausdorff dimension at least $1/m$.

Note that the characteristic polynomial of $A_{m,b}(\mathbf0^{m-1})$ is $x^m-bx^{m-1}+1$.
Since $0$ is not a root of this polynomial and $(x^m-bx^{m-1}+1)'=x^{m-2}(mx-b(m-1))$, every eigenvalue of \(A_{m,b}(\mathbf0^{m-1})\) has algebraic multiplicity at most two.
Thus, by Lemma \ref{lem:spectral-radii} and the Jordan canonical form, there exists \(C_3>1\) such that
\begin{equation}\label{eq:bound n of eta}
\|A_{m,b}(\mathbf0^{m-1})^n\|\le C_3n\eta_{m,b}^n\quad\forall n\in\mathbb N.
\end{equation}
Fix $m,b\in\N_{\ge2}$ and $\frac{\log\eta_{m,b}}{\log b}<s\le\frac{\log\lambda_{m,b}}{\log b}$.
If $s=\frac{\log\lambda_{m,b}}{\log b}$, let $\ell=2m-1$ and
\begin{equation}\label{eq:s=lambda}
\boldsymbol x^i=
\begin{cases}
\mathbf0^{m-1},&1\le i<m-1,\\
\mathbf1^{m-1},&i\ge m-1.
\end{cases}
\end{equation}
If $s<\frac{\log\lambda_{m,b}}{\log b}$, choose $\ell\in\N_{\ge2m-1}$ such that
\begin{equation}\label{eq:lambdaleq2sleqlambda}
C_3m^4b^{2m}(\ell+1)\eta_{m,b}^{\ell} <b^{s\ell} <\frac{\lambda_{m,b}^{\ell-m+1}}{m^4b^{2m}(\ell-m+3)},
\end{equation}
and for any $j\in\N_0$ and $1\le i\le\ell$, define
\begin{equation}\label{eq:sleqlambda}
\boldsymbol x^{j\ell+i}=
\begin{cases}
\mathbf1^{m-1},&\text{if }m\le i\le\ell\text{ and }|\Sigma_{j\ell}^\om|\le b^{sj\ell},\\
\mathbf0^{m-1},&\text{otherwise}.
\end{cases}
\end{equation}

Let $L_s\subset(D_b^m)^{\N_0}$ denote the set of $\om$ satisfying $\boldsymbol\chi(\om^i)=\boldsymbol x^i$ for all $i\in \N$, with $\boldsymbol x^i$ given by \eqref{eq:sleqlambda} when $s<\frac{\log\lambda_{m,b}}{\log b}$, and by \eqref{eq:s=lambda} when $s=\frac{\log\lambda_{m,b}}{\log b}$.

\begin{lemma}\label{lem:dim_H L_sge1/m}
For any $m,b\in\N_{\ge2}$ and any $\frac{\log\eta_{m,b}}{\log b}<s\le\frac{\log\lambda_{m,b}}{\log b}$, we have $\dim_H L_s\ge1/m$.
\end{lemma}
\begin{proof}
For any $\mathbf d=(d_i)_{i=1}^{\infty}\in D_b^\N$, define $\Upsilon(\mathbf d)=\om^0\om^1\cdots$ by $\om^0=d_1d_2\cdots d_m$ and
\begin{equation*}
\om^k=a_kd_{k+2}\cdots d_{k+m}\quad\forall k\in\N,
\end{equation*}
where $a_k=d_{k+1}$ if $\boldsymbol x^k=\mathbf1^{m-1}$ and $a_k=(d_{k+1}+1)\bmod b$ if $\boldsymbol x^k=\mathbf0^{m-1}$.
For $k\in\N$ and $1\le j\le\min\{k,m-1\}$, we have
\begin{equation*}
\om_1^k\cdots\om_{m-j}^k=a_kd_{k+2}\cdots d_{k+m-j},\qquad\om_{j+1}^{k-j}\cdots\om_m^{k-j}=d_{k+1}d_{k+2}\cdots d_{k+m-j}.
\end{equation*}
Thus $\chi_j(\om^k)=1$ if and only if $a_k=d_{k+1}$ for $1\le j\le\min\{k,m-1\}$.
For $k<j\le m-1$, we have $\chi_j(\om^k)=0$ by \eqref{eq:overlap indicator}, and $\boldsymbol x^k=\mathbf0^{m-1}$ since $k<m-1$.
Thus $\boldsymbol\chi(\om^k)=\boldsymbol x^k$ for all $k\in\N$, and therefore $\Upsilon(\mathbf d)\in L_s$.

We equip $D_b^\N$ with the metric
\begin{equation*}
\widetilde{\varrho}(\mathbf d,\mathbf c)=b^{-\inf\{i\in\N:d_i\ne c_i\}}\quad\forall\mathbf d=(d_i)_{i=1}^{\infty},\mathbf c=(c_i)_{i=1}^{\infty}\in D_b^\N,
\end{equation*}
with $\inf\emptyset=\infty$.
Then $\dim_H D_b^\N=1$ under $\widetilde{\varrho}$.
Recall the metric $\varrho$ defined in \eqref{eq:metric-varrho}.
For any $\mathbf d\ne\mathbf c$, let $i_0=\inf\{i\in\N:d_i\ne c_i\}$.
Then
\begin{equation*}
\varrho\bigl(\Upsilon(\mathbf d),\Upsilon(\mathbf c)\bigr)\ge b^{-m\max\{0,i_0-m\}}\ge b^{-mi_0}=\bigl(\widetilde{\varrho}(\mathbf d,\mathbf c)\bigr)^m.
\end{equation*}
Therefore, we conclude that $\dim_H L_s\ge 1/m$.
\end{proof}

\begin{lemma}\label{lem:preAhlforregular}
Let $m,b\in\N_{\ge2}$ and $\frac{\log\eta_{m,b}}{\log b}<s\le\frac{\log\lambda_{m,b}}{\log b}$.
If $\om\in L_s$, then $\om$ is not bad and
\begin{equation}\label{eq:Ls-counts1}
b^{sn-2\ell}\le|\Sigma_n^\om|\le b^{sn+\ell} \quad\forall n\in\N_0.
\end{equation}
\end{lemma}
\begin{proof}
Fix $\om\in L_s$.
If $s=\frac{\log\lambda_{m,b}}{\log b}$, then $\om$ is not bad by \eqref{eq:s=lambda}.
We prove \eqref{eq:Ls-counts1} by induction.
Since $\ell=2m-1$ and $0<s<1$, by \eqref{eq:b-1leqn+1leqb}, we have
\begin{equation*}
b^{sn-2\ell}\le1\le|\Sigma_n^\om|\le b^n\le b^{sn+\ell}\quad\forall\,0\le n\le2m-2.
\end{equation*}
Let $n\ge m-1$ and suppose that \eqref{eq:Ls-counts1} holds for $0\le i\le n+m-1$.
By  Lemma~\ref{lem:bound-cardinality} and \eqref{eq:s=lambda}, we obtain
\begin{equation*}
\begin{aligned}
b^{s(n+m)-2\ell}&=(b-1)\sum_{j=0}^{m-1}b^{s(n+j)-2\ell}\leq|\Sigma_{n+m}^\om|=(b-1)\sum_{j=0}^{m-1}|\Sigma_{n+j}^\om|\\
&\le(b-1)\sum_{j=0}^{m-1}b^{s(n+j)+\ell}=b^{s(n+m)+\ell}.
\end{aligned}
\end{equation*}
This completes the induction.

Consider now $\frac{\log\eta_{m,b}}{\log b}<s<\frac{\log\lambda_{m,b}}{\log b}$.
We prove by induction that
\begin{equation}\label{eq:Ls-block-counts}
b^{sj\ell}\le|\Sigma_{(j+1)\ell}^\om|\le b^{sj\ell+\ell}\quad\forall j\in\N_0.
\end{equation}
For $j=0$, this follows from $1\le|\Sigma_\ell^\om|\le b^\ell$.
Suppose that $b^{s(j-1)\ell}\le|\Sigma_{j\ell}^\om|\le b^{s(j-1)\ell+\ell}$ for some $j\in\N$.
If $|\Sigma_{j\ell}^\om|\le b^{sj\ell}$, then $\boldsymbol{\chi}(\omega^{j\ell+i})=\mathbf1^{m-1}$ for $m\le i\le\ell$ by \eqref{eq:sleqlambda}.
By \eqref{eq:b-1leqn+1leqb}, \eqref{eq:lambdaleq2sleqlambda} and Lemmas \ref{lem:matrix-count-comparison} and \ref{lem:spectral-radii}, we obtain
\begin{equation*}
\frac{|\Sigma_{(j+1)\ell}^\om|}{|\Sigma_{j\ell}^\om|}\ge\frac{|\Sigma_{(j+1)\ell}^\om|}{|\Sigma_{j\ell+m-1}^\om|}\ge\frac{\|A_{m,b}(\mathbf1^{m-1})^{\ell-m+1}\|}{m^4b^{2m}(\ell-m+3)}\ge\frac{\lambda_{m,b}^{\ell-m+1}}{m^4b^{2m}(\ell-m+3)}>b^{s\ell},
\end{equation*}
where the penultimate inequality follows from $\rho(A)^n=\rho(A^n)\le\|A^n\|$.
Thus, by \eqref{eq:b-1leqn+1leqb} and the induction hypothesis,
\begin{equation*}
b^{sj\ell}\le b^{s\ell}|\Sigma_{j\ell}^\om|<|\Sigma_{(j+1)\ell}^\om|\le b^\ell|\Sigma_{j\ell}^\om|\le b^{sj\ell+\ell}.
\end{equation*}
If $|\Sigma_{j\ell}^\om|>b^{sj\ell}$, then $\boldsymbol{\chi}(\omega^{j\ell+i})=\mathbf0^{m-1}$ for $1\le i\le\ell$ by \eqref{eq:sleqlambda}.
By Lemma \ref{lem:matrix-count-comparison}, \eqref{eq:bound n of eta} and \eqref{eq:lambdaleq2sleqlambda}, we obtain
\begin{equation*}
\frac{|\Sigma_{(j+1)\ell}^\om|}{|\Sigma_{j\ell}^\om|}\le m^4b^{2m}\|A_{m,b}(\mathbf0^{m-1})^\ell\|\le C_3m^4b^{2m}(\ell+1)\eta_{m,b}^\ell<b^{s\ell}.
\end{equation*}
Thus, by \eqref{eq:b-1leqn+1leqb} and the induction hypothesis,
\begin{equation*}
b^{sj\ell}<|\Sigma_{j\ell}^\om|\le|\Sigma_{(j+1)\ell}^\om|<b^{s\ell}|\Sigma_{j\ell}^\om|\le b^{sj\ell+\ell}.
\end{equation*}
This proves \eqref{eq:Ls-block-counts}.

For any $n\in\N_0$, choose $j\in\N_0$ such that $j\ell\le n<(j+1)\ell$.
By \eqref{eq:b-1leqn+1leqb} and \eqref{eq:Ls-block-counts} we have
\begin{equation*}
b^{sn-2\ell}\le b^{s(n-2\ell)}< b^{s(j-1)\ell}\le |\Sigma_{j\ell}^\om|\le|\Sigma_n^\om|\le|\Sigma_{(j+1)\ell}^\om|\le b^{sj\ell+\ell}\le b^{sn+\ell}.
\end{equation*}
It remains to show that $\om$ is not bad.
Suppose, for a contradiction, that $\om$ is bad.
Then $b=2$ and for any $n\in\N$ there exists $k\in \N_{\ge m}$ such that $\boldsymbol{\chi}(\omega^i)=\mathbf0^{m-1}$ for $k<i\le k+n$.
By \eqref{eq:bound n of eta}, \eqref{eq:Ls-counts1} and Lemma \ref{lem:matrix-count-comparison}, we obtain
\begin{equation*}
b^{sn-3\ell}\le\frac{|\Sigma_{k+n}^\om|}{|\Sigma_k^\om|}\le m^4b^{2m}\|A_{m,b}(\mathbf0^{m-1})^n\|\le C_3m^4b^{2m}(n+1)\eta_{m,b}^n,
\end{equation*}
contradicting $s>\frac{\log\eta_{m,b}}{\log b}$.
The proof is complete.
\end{proof}

\begin{proof}[Proof of Theorem \ref{thm:intermediate value} (i)]
For any $s\in\left(\frac{\log\eta_{m,b}}{\log b},\frac{\log\lambda_{m,b}}{\log b}\right]$ and $\om\in L_s$, by Proposition \ref{prop:Ahlfors-regular} and Lemma \ref{lem:preAhlforregular}, we obtain $K^\om$ is $s$-Ahlfors regular.
By Lemma \ref{lem:dim_H L_sge1/m}, it suffices to show that for any $s\in(0,1)$ there exists $m\in\N_{\geq2}$ such that $\eta_{m,2}<2^s\leq\lambda_{m,2}$.

By Lemma \ref{lem:spectral-radii}, we have $\eta_{2,2}=1$ and $3/2\leq\eta_{m,2}<2$ for $m\in\N_{\geq3}$.
It follows that
\begin{equation*}
0<2-\eta_{m,2}=\eta_{m,2}^{-(m-1)}\leq(2/3)^{m-1}\quad\forall m\in\N_{\geq3}.
\end{equation*}
Thus $\lim_{m\to\infty}\eta_{m,2}=2$.
For $s\in(0,1)$, let $j:=\min\{i\in\N_{\ge2}:2^s\le\eta_{i+1,2}\}$.
Then $2^s>\eta_{j,2}$.
Since $(x-1)(x^j-\sum_{i=0}^{j-1}x^i)=x^{j+1}-2x^j+1$ and $\lambda_{j,2}>1$, we have $2^s\leq \eta_{j+1,2}=\lambda_{j,2}$, as required.
\end{proof}

Fix $m,b\in\N_{\ge2}$ and $s_L,s_H,s_P,s_A$ satisfying
\begin{equation*}
\frac{\log\eta_{m,b}}{\log b} \le s_L\le s_H\le s_P\le s_A \le\frac{\log\lambda_{m,b}}{\log b}.
\end{equation*}
We construct a nonempty class $\mathcal L(s_L,s_H,s_P,s_A)\subseteq(D_b^m)^{\N_0}$ of sequences $\omega$ for which the lower, Hausdorff, packing and Assouad dimensions of $K^\omega$ are $s_L,s_H,s_P$ and $s_A$, respectively.
Let
\begin{equation}\label{eq:ell_j}
\ell_0:=0,\qquad \ell_j:=\sum_{i=1}^j(i+2m) \quad\forall j\in\N.
\end{equation}

\begin{lemma}\label{lem:s_j}
There exists a sequence $(s_j)_{j\in\N}\in\{s_L,s_A\}^{\N}$ such that
\begin{equation}\label{occurs infty}
\#\{j:s_j=s_L\}=\#\{j:s_j=s_A\}=\infty
\end{equation}
and
\begin{equation}\label{eq:limiting averages}
\liminf_{j\to\infty}\frac{\sum_{i=1}^j s_i(i+2m)}{\ell_j}=s_H,\qquad \limsup_{j\to\infty}\frac{\sum_{i=1}^j s_i(i+2m)}{\ell_j}=s_P.
\end{equation}
\end{lemma}
\begin{proof}
If $s_L=s_A$, take $s_j=s_L$ for all $j$.
Consider now $s_L<s_A$.
Set $s_1=s_L$ and
\begin{equation}\label{eq:s_j-recursion}
s_{j+1}:=
\begin{cases}
s_A & \text{if }s_j=s_L\text{ and }\sum_{i=1}^j s_i(i+2m)\le s_H\ell_j+j,\\
s_L & \text{if }s_j=s_A\text{ and }\sum_{i=1}^j s_i(i+2m)\ge s_P\ell_j-j,\\
s_j & \text{otherwise}
\end{cases}\quad\forall j\in\N.
\end{equation}
Suppose, to the contrary, that \eqref{occurs infty} fails.
Since $s_L<s_A$, there exists $k\in\N$ such that $s_j=s_k$ for all $j\ge k$.
By \eqref{eq:ell_j}, it follows that
\begin{equation}\label{eq:s_j-recursion1}
\sum_{i=1}^j s_i(i+2m)=\sum_{i=1}^k s_i(i+2m)+\sum_{i=k+1}^j s_i(i+2m)=\sum_{i=1}^k s_i(i+2m)+s_k(\ell_j-\ell_k)\quad\forall j\ge k.
\end{equation}
By \eqref{eq:s_j-recursion} and \eqref{eq:s_j-recursion1}, if $s_k=s_L$, then $\sum_{i=1}^k s_i(i+2m)+s_L(\ell_j-\ell_k)>s_H\ell_j+j$ for all $j\ge k$, contradicting $s_H\ge s_L$; if $s_k=s_A$, then $\sum_{i=1}^k s_i(i+2m)+s_A(\ell_j-\ell_k)<s_P\ell_j-j$ for all $j\ge k$, contradicting $s_A\geq s_P$.

By \eqref{occurs infty}, for all sufficiently large $j$, define
\begin{equation*}
k_j:=\max\{2\le k\le j:s_k=s_L\}.
\end{equation*}
By \eqref{eq:s_j-recursion}, if $s_{k_j-1}=s_L$, then $\sum_{i=1}^{k_j-1}s_i(i+2m)>s_H\ell_{k_j-1}+(k_j-1)$; if $s_{k_j-1}=s_A$, then $\sum_{i=1}^{k_j-1}s_i(i+2m)\ge s_P\ell_{k_j-1}-(k_j-1)$.
Since $s_H\le s_P$, in either case we have
\begin{equation}\label{eq:k_j-1}
\sum_{i=1}^{k_j-1}s_i(i+2m)-s_H\ell_{k_j-1}\ge-(k_j-1).
\end{equation}
Note that $s_i=s_A$ for all $k_j<i\le j$.
Thus, by \eqref{eq:ell_j} and $s_A\ge s_H$,
\begin{equation*}
\sum_{i=1}^j s_i(i+2m)-\sum_{i=1}^{k_j-1}s_i(i+2m) =s_L(k_j+2m)+s_A(\ell_j-\ell_{k_j}) \ge s_H(\ell_j-\ell_{k_j-1})-(s_H-s_L)(k_j+2m).
\end{equation*}
Since $0\le s_L\le s_H\le1$ and $k_j\le j$, by \eqref{eq:k_j-1}, we obtain
\begin{equation*}
\sum_{i=1}^j s_i(i+2m)-s_H\ell_j\ge-(k_j-1)-(s_H-s_L)(k_j+2m)\ge-2(j+2m).
\end{equation*}
Together with \eqref{eq:ell_j}, we obtain
\begin{equation}\label{eq:bound of sh of upper}
\liminf_{j\to\infty}\frac{\sum_{i=1}^j s_i(i+2m)}{\ell_j}\ge s_H.
\end{equation}
On the other hand, by \eqref{occurs infty}, there are infinitely many $j$ such that $(s_j,s_{j+1})=(s_L,s_A)$.
For each such $j$, by \eqref{eq:s_j-recursion}, we have $\sum_{i=1}^j s_i(i+2m)\le s_H\ell_j+j$.
Combining this with \eqref{eq:bound of sh of upper} gives
\begin{equation*}
\liminf_{j\to\infty}\frac{\sum_{i=1}^j s_i(i+2m)}{\ell_j}=s_H.
\end{equation*}
Similarly, we obtain
\begin{equation*}
\limsup_{j\to\infty}\frac{\sum_{i=1}^j s_i(i+2m)}{\ell_j}=s_P.
\end{equation*}
The proof is complete.
\end{proof}

For any $s\in\{s_L,s_A\}$, choose $\omega(s)=\omega(s)^0\omega(s)^1\cdots\in(D_b^m)^{\mathbb N_0}$ such that \(\omega(s)\in L_s\) if \(s>\frac{\log\eta_{m,b}}{\log b}\), and \(\omega(s)=(10^{m-1})^\infty\) if \(s=\frac{\log\eta_{m,b}}{\log b}\).
Let $(s_j)_{j\in\mathbb N}$ be the sequence defined in Lemma \ref{lem:s_j} satisfying \eqref{occurs infty} and \eqref{eq:limiting averages}.
Define $\xi =\xi ^0\xi ^1\cdots\in (D_b^m)^{\mathbb N_0}$ by
\begin{equation}\label{eq:def of xi}
\xi ^k=\omega(s_j)^{k-\ell_{j-1}} \quad\forall j\in\mathbb N,\quad \ell_{j-1}\le k<\ell_j.
\end{equation}
  For $k,n\in\N$ with $k\ge m-1$, let
\begin{equation}\label{eq:def of nj and r}
\psi_j(k,n):= \# \bigl([\ell_{j-1},\ell_j) \cap\{k-m+1,\ldots,k+n-m\}\bigr)\quad \forall j\in \N.
\end{equation}

\begin{lemma}\label{lem:Sigmak+nomegas_jd}
There exists $C_4\ge1$ such that for any $k\in\N_{\ge m-1}$ and $n\in\N$, we have
\begin{equation}\label{eq:key equ}
C_4^{-(1+\sqrt{2n})}b^{\sum_{j\ge1}s_j\psi_j(k,n)}\le|\Sigma_{k+n}^\xi|/|\Sigma_k^\xi|\le[C_4(n+1)]^{1+\sqrt{2n}}b^{\sum_{j\ge1}s_j\psi_j(k,n)},
\end{equation}
and, for any $\sd\in \Sigma_k^\xi$,
\begin{equation}\label{eq:key equsd}
C_4^{-(1+\sqrt{2n})}b^{\sum_{j\ge1}s_j\psi_j(k,n)}\le|\Sigma_{k+n}^\xi(\sd)|\le[C_4(n+1)]^{1+\sqrt{2n}}b^{\sum_{j\ge1}s_j\psi_j(k,n)}.
\end{equation}
\end{lemma}
\begin{proof}
We claim that there exists $C_4\ge1$ such that for any $s\in\{s_L,s_A\}$,
\begin{equation}\label{eq:omega(s)-counts}
C_4^{-1}b^{sn}\le|\Sigma_{k+n}^{\omega(s)}(\sd)|\le C_4(n+1)b^{sn}\quad\forall k,n\in\N_0,\quad\forall\sd\in\Sigma_k^{\omega(s)}.
\end{equation}

If $s>\frac{\log\eta_{m,b}}{\log b}$, the claim follows from Lemma \ref{lem:preAhlforregular} and \eqref{eq:nonbad-count-comparison}.
If $s=\frac{\log\eta_{m,b}}{\log b}>0$, then $(m,b)\ne(2,2)$ by Lemma \ref{lem:spectral-radii}.
For $b=2$ and $m\ge3$, we have $\chi_1(\omega(s)^k_-)=0$ for $k\in\N$.
It follows that $\omega(s)=(10^{m-1})^\infty$ is not bad.
Since $\boldsymbol\chi(\omega(s)^k)=\mathbf0^{m-1}$ for $k\in\N$, \eqref{eq:A1 and A0} and Theorem~\ref{thm:H=P=B=AOPup} imply that $K^{\omega(s)}$ is $s$-Ahlfors regular.
The claim then follows from Proposition~\ref{prop:Ahlfors-regular} and \eqref{eq:nonbad-count-comparison}.
If $s=\frac{\log\eta_{m,b}}{\log b}=0$, then $m=b=2$ by Lemma \ref{lem:spectral-radii}.
Since $\omega(0)=(10)^\infty$, we have $\Sigma_n^{\omega(0)}=\{0^j1^{n-j}:0\le j\le n\}$.
For any $d_1d_2\cdots d_{k+n}\in\Sigma_{k+n}^{\omega(0)}$, we have $d_{k+i+1}d_{k+i+2}\ne\omega(0)^{k+i}=10=\omega(0)^i$ for all $0\le i\le n-2$.
Hence $d_{k+1}d_{k+2}\cdots d_{k+n}\in\Sigma_n^{\omega(0)}$.
Thus
\begin{equation*}
1\le|\Sigma_{k+n}^{\omega(0)}(\sd)|\le|\Sigma_n^{\omega(0)}|=n+1\quad\forall k,n\in\N_0,\quad\forall\sd\in\Sigma_k^{\omega(0)}.
\end{equation*}
This proves the claim.

Fix $j,k,n\in\N$ satisfying $\ell_{j-1}+m-1\le k<k+n\le\ell_j+m-1$.
Fix $\sd=d_1d_2\cdots d_{k}\in\Sigma_k^\xi$.
For any $d_1d_2\cdots d_{k+n}\in\Sigma_{k+n}^\xi(\sd)$, by \eqref{eq:def of xi}, we have
\begin{equation*}
d_{i+1}\cdots d_{i+m}\ne\xi^i=\omega(s_j)^{i-\ell_{j-1}}\quad\forall \ell_{j-1}\le i\le k+n-m.
\end{equation*}
Then
\begin{equation*}
d_{\ell_{j-1}+1}\cdots d_{k+n}\in\Sigma_{k-\ell_{j-1}+n}^{\omega(s_j)}(d_{\ell_{j-1}+1}\cdots d_{k}).
\end{equation*}
Conversely, for any $d_{\ell_{j-1}+1}\cdots d_{k+n}\in\Sigma_{k-\ell_{j-1}+n}^{\omega(s_j)}(d_{\ell_{j-1}+1}\cdots d_{k})$, by \eqref{eq:def of xi}, we have
\begin{equation*}
d_{i+1}\cdots d_{i+m}\ne\omega(s_j)^{i-\ell_{j-1}}=\xi^i\quad\forall\,k-m+1\le i\le k+n-m.
\end{equation*}
Since $\sd\in\Sigma_k^\xi$, we obtain
\begin{equation*}
d_1d_2\cdots d_{k+n}=\sd d_{k+1}\cdots d_{k+n}\in\Sigma_{k+n}^\xi(\sd).
\end{equation*}
It follows that
\begin{equation*}
|\Sigma_{k+n}^\xi(\sd)|=|\Sigma_{k-\ell_{j-1}+n}^{\omega(s_j)}(d_{\ell_{j-1}+1}\cdots d_{k})|\quad \forall \sd=d_1d_2\cdots d_{k}\in\Sigma_k^\xi.
\end{equation*}
Thus, by \eqref{eq:omega(s)-counts},
\begin{equation}\label{eq:add of sd}
C_4^{-1}b^{s_jn}\le|\Sigma_{k+n}^\xi(\sd)|= |\Sigma_{k-\ell_{j-1}+n}^{\omega(s_j)}(d_{\ell_{j-1}+1}\cdots d_k)|\le C_4(n+1)b^{s_jn}.
\end{equation}
Since $\Sigma_{k+n}^\xi=\bigcup_{\mathbf d\in\Sigma_k^\xi}\Sigma_{k+n}^\xi(\mathbf d)$ is a disjoint union, we obtain
\begin{equation}\label{eq:k+n/k}
C_4^{-1}b^{s_jn}\le|\Sigma_{k+n}^\xi|/|\Sigma_k^\xi|\le C_4(n+1)b^{s_jn}\quad\forall\,\ell_{j-1}+m-1\le k<k+n\le\ell_j+m-1.
\end{equation}

Fix $k\in\N_{\ge m-1}$ and $n\in\N$, and let $r:=\#\{j\in\N:\psi_j(k,n)>0\}$.
By \eqref{eq:ell_j} and \eqref{eq:def of nj and r}, we have
\begin{equation*}
n=\sum_{j\ge1}\psi_j(k,n)\ge\sum_{i=1}^{r-1}i=\frac{r(r-1)}2\ge\frac{(r-1)^2}2.
\end{equation*}
It follows that $r\le1+\sqrt{2n}$.
For any $j$ with $\psi_j(k,n)>0$, we have
\begin{equation*}
\ell_{j-1}+m-1\le k+\sum_{i<j}\psi_i(k,n)<k+\sum_{i\le j}\psi_i(k,n)\le\ell_j+m-1.
\end{equation*}
By \eqref{eq:k+n/k}, using $\sum_{j\ge1}\psi_j(k,n)=n$, we obtain
\begin{equation*}
  \begin{aligned}
C_4^{-(1+\sqrt{2n})}b^{\sum_{j\ge1}s_j\psi_j(k,n)}&\le\prod_{j:\psi_j(k,n)>0}\frac{|\Sigma_{k+\sum_{i\le j}\psi_i(k,n)}^\xi|}{|\Sigma_{k+\sum_{i<j}\psi_i(k,n)}^\xi|}=\frac{|\Sigma_{k+n}^\xi|}{|\Sigma_k^\xi|}\\
&\le[C_4(n+1)]^{1+\sqrt{2n}}b^{\sum_{j\ge1}s_j\psi_j(k,n)}.
    \end{aligned}
\end{equation*}
This proves \eqref{eq:key equ}.
For any $\sd\in\Sigma_k^\xi$ and $0\le i<n$, we have the disjoint union
\begin{equation*}
\Sigma_{k+n}^\xi(\sd)=\bigcup_{\sd'\in\Sigma_{k+i}^\xi(\sd)}\Sigma_{k+n}^\xi(\sd').
\end{equation*}
By the same argument, using \eqref{eq:add of sd} and $|\Sigma_k^\xi(\sd)|=1$, we obtain \eqref{eq:key equsd}.
This completes the proof.
\end{proof}

\begin{proposition}\label{prop:dim=s_}
  We have
\begin{equation*}
\dim_LK^\xi=s_L,\quad\dim_HK^\xi=s_H,\quad\dim_PK^\xi=s_P,\quad\dim_AK^\xi=s_A.
\end{equation*}
\end{proposition}
\begin{proof}
By \eqref{eq:key equ}, we have
\begin{equation}\label{eq:uniform-block-average}
\sup_{k\ge m-1}\left|\frac{\log (|\Sigma_{k+n}^\xi|/|\Sigma_k^\xi|)}{n\log b}-\frac1n\sum_{i\ge1}s_i\psi_i(k,n)\right|\le \frac{(1+\sqrt{2n})\log(C_4(n+1))}{n\log b}.
\end{equation}
We first prove that $\dim_H K^\xi=s_H$ and $\dim_P K^\xi=s_P$.
Taking $k=m-1$ and $\ell_j\le n<\ell_{j+1}$ with $j\in\N$, by \eqref{eq:ell_j} and \eqref{eq:def of nj and r}, we have
\begin{equation*}
\sum_{i\ge1}s_i\psi_i(m-1,n)=\sum_{i=1}^j s_i(i+2m)+s_{j+1}(n-\ell_j).
\end{equation*}
Since $s_i\in\{s_L,s_A\}$ and $0\le s_L\le s_A\le1$, we obtain
\begin{equation*}
\lim_{j\to\infty}\sup_{\ell_j\le n<\ell_{j+1}}\left|\frac1n\sum_{i\ge1}s_i\psi_i(m-1,n)-\frac{\sum_{i=1}^j s_i(i+2m)}{\ell_j}\right|\le\lim_{j\to\infty}\frac{j+1+2m}{\ell_j}=0.
\end{equation*}
Since $|\Sigma_{m-1}^\xi|=b^{m-1}$, by \eqref{eq:limiting averages}, \eqref{eq:uniform-block-average} and Theorem~\ref{thm:general-result}, we obtain
\begin{equation*}
\dim_H K^\xi=\liminf_{j\to\infty}\frac{\sum_{i=1}^j s_i(i+2m)}{\ell_j}=s_H,\qquad\dim_P K^\xi=\limsup_{j\to\infty}\frac{\sum_{i=1}^j s_i(i+2m)}{\ell_j}=s_P.
\end{equation*}

We next consider the Assouad and lower dimensions.
Fix $n\in\N$.
For any $s\in\{s_L,s_A\}$, by \eqref{occurs infty}, we can choose $j\in\N_{\ge2}$ such that $s_j=s$ and $\ell_j-\ell_{j-1}\ge n$.
Taking $k=\ell_{j-1}+m-1\ge m$, we have $\psi_j(k,n)=n$ and $\psi_i(k,n)=0$ for all $i\in\N\setminus\{j\}$.
Since $\sum_{i\ge1}\psi_i(k,n)=n$ and $s_i\in\{s_L,s_A\}$ for $i\in \N$, it follows that
\begin{equation*}
\inf_{k\ge m}\frac1n\sum_{i\ge1}s_i\psi_i(k,n)=s_L,\qquad\sup_{k\ge m}\frac1n\sum_{i\ge1}s_i\psi_i(k,n)=s_A\quad \text{for any } n\in\N.
\end{equation*}
By \eqref{eq:uniform-block-average}, we obtain
\begin{equation*}
\lim_{n\to\infty}\inf_{k\ge m}\frac{\log(|\Sigma_{k+n}^\xi|/|\Sigma_k^\xi|)}{n\log b}=s_L,\qquad\lim_{n\to\infty}\sup_{k\ge m}\frac{\log(|\Sigma_{k+n}^\xi|/|\Sigma_k^\xi|)}{n\log b}=s_A.
\end{equation*}
Hence, by Theorem~\ref{thm:local-dimension-spectra}, we have $\dim_A K^\xi=s_A$ and, if $\xi$ is not bad, $\dim_L K^\xi=s_L$.
Suppose now that $\xi$ is bad.
By \eqref{eq:=1}, for every sufficiently large $n$ there exist $k_n\in \N_{\ge m}$ and $\sd\in\Sigma_{k_n}^\xi$ such that $|\Sigma_{k_n+n}^\xi(\sd)|=1$.
Since $s_i\in \left\{s_L,s_A\right\}$ for $i\in \N$, by \eqref{eq:key equsd} and $\sum_{i\ge1}\psi_i(k_n,n)=n$,
\begin{equation*}
1=|\Sigma_{k_n+n}^\xi(\sd)|\ge C_4^{-(1+\sqrt{2n})}b^{\sum_{i\ge1}s_i \psi_i(k_n,n)}\ge C_4^{-(1+\sqrt{2n})}b^{s_Ln}.
\end{equation*}
Thus Theorem~\ref{thm:local-dimension-spectra} gives $\dim_L K^\xi=0=s_L$.
\end{proof}

\begin{proof}[Proof of Theorem~\ref{thm:intermediate value} {\rm(ii)}]
For any $\mathbf d=(d_i)_{i=1}^{\infty}\in D_b^{\N}$, define $\xi(\mathbf d)=\xi^0(\mathbf d)\xi^1(\mathbf d)\cdots\in(D_b^m)^{\N_0}$ by
\begin{equation}\label{eq:translated-words}
\xi_i^k(\mathbf d)=(\xi_i^k+d_{k+i})\bmod b\quad\forall k\in\N_0,\quad\forall\,1\le i\le m.
\end{equation}
Set
\begin{equation*}
\mathcal L(s_L,s_H,s_P,s_A):=\{\xi(\mathbf d):\mathbf d\in D_b^{\N}\}.
\end{equation*}
Fix $\mathbf d\in D_b^\N$, $k\in\N_0$ and $1\le j\le m-1$.
If $k<j$, then $\chi_j(\xi^k(\mathbf d))=\chi_j(\xi^k)=0$.
If $k\ge j$, then by \eqref{eq:translated-words}, we have
\begin{equation*}
\xi_i^k(\mathbf d)=\xi_{j+i}^{k-j}(\mathbf d)\quad\text{if and only if}\quad\xi_i^k=\xi_{j+i}^{k-j}\quad\forall\,1\le i\le m-j.
\end{equation*}
Therefore, $\boldsymbol\chi(\xi^k(\mathbf d))=\boldsymbol\chi(\xi^k)$ for all $k\in\N_0$.
The same argument gives $\boldsymbol\chi((\xi^k(\mathbf d))_{-})=\boldsymbol\chi(\xi^k_{-})$ for all $k\in\N_0$.
Thus $\xi(\mathbf d)$ is bad if and only if $\xi$ is bad.
By Theorem \ref{thm:invariance of dimensions} and Proposition~\ref{prop:dim=s_}, it remains to prove that $\dim_H\mathcal L(s_L,s_H,s_P,s_A)\ge1/m$.

With the metrics $\widetilde\varrho$ and $\varrho$ used in the proof of Lemma \ref{lem:dim_H L_sge1/m}, we have $\dim_H D_b^\N=1$.
By \eqref{eq:translated-words}, we have
\begin{equation*}
\varrho(\xi(\mathbf d),\xi(\mathbf c))\ge\bigl(\widetilde\varrho(\mathbf d,\mathbf c)\bigr)^m\quad\forall\mathbf d,\mathbf c\in D_b^\N.
\end{equation*}
Therefore, we conclude that $\dim_H\mathcal L(s_L,s_H,s_P,s_A)\ge1/m$.
\end{proof}

\section{The finiteness property of the joint spectral radius}\label{sec:proof-FP}

In this section, we prove Theorems~\ref{thm:finiteness-property} and \ref{thm:FPb=2}.
For multiple forbidden words of length two, we reformulate the finiteness property in terms of the overlap structure and show that it can fail when the number of forbidden words is sufficiently large.

\begin{proof}[Proof of Theorem \ref{thm:finiteness-property}]
The equivalence of {\rm(i)} and {\rm(ii)} follows from \cite[Theorem 4]{Jungers-Blondel-2008}.
Since $A_{\mathcal F}$ is a binary matrix, {\rm(ii)} implies {\rm(iii)}.
It remains to prove {\rm(iii)}$\Rightarrow${\rm(ii)}.
Assume that {\rm(iii)} holds for some $m\ge2$.
Let $d\in \N_{\ge2}$ and $B_0,B_1\in\{0,1\}^{d\times d}$.
For $i=0,1$, define
\begin{equation*}
\mathcal F_i=\left\{a_1a_2\cdots a_m\in D_{2d}^m: \bigl(\operatorname{diag}(B_i,B_{1-i})\bigr)_{a_{m-1},a_m}=0 \right\},
\end{equation*}
where $\operatorname{diag}(B_i,B_{1-i})$ denotes the block diagonal matrix with diagonal blocks $B_i$ and $B_{1-i}$.
Consequently, $|\mathcal F_0|=|\mathcal F_1|$.
For any $n\in\N$ and $i_1,i_2,\ldots,i_n\in\{0,1\}$, by \eqref{eq:adjacency}, we have
\begin{equation*}
\begin{aligned}
\|A_{\mathcal F_{i_1}}A_{\mathcal F_{i_2}}\cdots A_{\mathcal F_{i_n}}\| &=\sum_{a_1,\ldots,a_{n+m-1}\in D_{2d}} \prod_{j=1}^n (A_{\mathcal F_{i_j}})_{a_j\cdots a_{j+m-2},\,a_{j+1}\cdots a_{j+m-1}}\\
&=\sum_{a_1,\ldots,a_{n+m-1}\in D_{2d}} \prod_{j=1}^n \bigl(\operatorname{diag}(B_{i_j},B_{1-i_j})\bigr)_{a_{j+m-2},a_{j+m-1}}\\
&=(2d)^{m-2} \sum_{a_{m-1},\ldots,a_{n+m-1}\in D_{2d}} \prod_{j=1}^n \bigl(\operatorname{diag}(B_{i_j},B_{1-i_j})\bigr)_{a_{j+m-2},a_{j+m-1}}\\
&=(2d)^{m-2} \left( \|B_{i_1}\cdots B_{i_n}\| +\|B_{1-i_1}\cdots B_{1-i_n}\| \right).
\end{aligned}
\end{equation*}
Using Gelfand's formula, we obtain
\begin{equation*}
\rho(A_{\mathcal F_{i_1}}\cdots A_{\mathcal F_{i_n}}) =\lim_{k\to\infty} \|(A_{\mathcal F_{i_1}}\cdots A_{\mathcal F_{i_n}})^k\|^{1/k}=\max\left\{ \rho(B_{i_1}\cdots B_{i_n}), \rho(B_{1-i_1}\cdots B_{1-i_n}) \right\}.
\end{equation*}
Since $i_1,i_2,\ldots,i_n\in\{0,1\}$ are arbitrary, we have
\begin{equation*}
\max_{i_1,\ldots,i_n\in D_2} \|B_{i_1}\cdots B_{i_n}\|\le (2d)^{-(m-2)}\max_{i_1,\ldots,i_n\in D_2} \|A_{\mathcal F_{i_1}}A_{\mathcal F_{i_2}}\cdots A_{\mathcal F_{i_n}}\|\le 2\max_{i_1,\ldots,i_n\in D_2} \|B_{i_1}\cdots B_{i_n}\|.
\end{equation*}
Therefore
\begin{equation*}
\widehat\rho(\{A_{\mathcal F_0},A_{\mathcal F_1}\}) =\widehat\rho(\{B_0,B_1\}).
\end{equation*}
Consequently, $\{A_{\mathcal F_0},A_{\mathcal F_1}\}$ has the finiteness property if and only if $\{B_0,B_1\}$ does.
This proves {\rm(ii)}.
\end{proof}

\begin{remark}\label{rem:transcendental-jsr}
Let $B_0,B_1\in\{0,1\}^{d\times d}$ be the binary matrices constructed by Li \cite{Li-2026}.
For any $m\in\N_{\ge2}$, the construction in the preceding proof gives $\mathcal F_0,\mathcal F_1\subseteq D_{2d}^m$ with $|\mathcal F_0|=|\mathcal F_1|$ and
\begin{equation*}
\widehat\rho(\{A_{\mathcal F_0},A_{\mathcal F_1}\})=\widehat\rho(\{B_0,B_1\}).
\end{equation*}
Note that \(A_{\mathcal F_0}\) and \(A_{\mathcal F_1}\) are square matrices of order \((2d)^{m-1}\), which varies with \(m\).
However, \(\widehat\rho(\{A_{\mathcal F_0},A_{\mathcal F_1}\})\) is the same transcendental number for all \(m\ge2\).
\end{remark}

For any \(k\in\mathbb N\), let \(\mathbf1_k\) denote the all-ones column vector in \(\mathbb R^k\).
Fix \(b\in\mathbb N_{\ge2}\) and \(k\in\mathbb N\).
For \(i\in\{1,2\}\), let \(\mathcal F_i\subseteq D_b^2\) with \(|\mathcal F_i|=k\) and write
\begin{equation}\label{eq:def of fi}
\mathcal F_i=\{\omega_1^{i,p}\omega_2^{i,p}:1\le p\le k\}.
\end{equation}
For \(i,j\in\{1,2\}\), define the overlap matrix \(H_{i,j}\in\{0,1\}^{k\times k}\) by
\begin{equation*}
(H_{i,j})_{p,q}:=
\begin{cases}
1,&\text{if }\omega_2^{i,p}=\omega_1^{j,q},\\
0,&\text{otherwise},
\end{cases}\qquad 1\le p,q\le k,
\end{equation*}
and set
\begin{equation*}
B_{i,j}:=
\begin{pmatrix}
b&\mathbf1_k^T\\
-\mathbf1_k&-H_{i,j}
\end{pmatrix}.
\end{equation*}

Using the overlap structure, we express the spectral radius of any product of adjacency matrices as that of a cyclic product of matrices whose order $k+1$ is independent of $b$.
\begin{proposition}\label{prop:finite-overlap}
For any $n\in\N$ and $i_1,i_2,\ldots,i_n\in\{1,2\}$, we have
\begin{equation*}
\rho\left(A_{\mathcal F_{i_1}}\cdots A_{\mathcal F_{i_n}}\right) = \rho\left(B_{i_1,i_2}\cdots B_{i_{n-1},i_n}B_{i_n,i_1}\right).
\end{equation*}
\end{proposition}

\begin{proof}
Let \(e_j\) denote the \(j\)-th standard basis column vector of \(\mathbb R^b\) for \(1\le j\le b\). Set
\begin{equation*}
P_i=(\mathbf1_b,e_{\omega_1^{i,1}+1},\ldots,e_{\omega_1^{i,k}+1}), \qquad L_i=(\mathbf1_b,-e_{\omega_2^{i,1}+1},\ldots,-e_{\omega_2^{i,k}+1})^T\quad \forall i\in\{1,2\}.
\end{equation*}
By \eqref{eq:adjacency} and \eqref{eq:def of fi}, we have
\begin{equation*}
P_iL_i=\mathbf1_b\mathbf1_b^T -\sum_{p=1}^k e_{\omega_1^{i,p}+1}e_{\omega_2^{i,p}+1}^T =A_{\mathcal F_i}\quad \forall i\in\{1,2\}.
\end{equation*}
For \(i,j\in\{1,2\}\), we have \((L_iP_j)_{1,1}=\mathbf1_b^T\mathbf1_b=b\).
For \(1\le p,q\le k\), we obtain
\begin{equation*}
(L_iP_j)_{1,q+1}=\mathbf1_b^Te_{\omega_1^{j,q}+1}=1, \qquad (L_iP_j)_{p+1,1}=-e_{\omega_2^{i,p}+1}^T\mathbf1_b=-1
\end{equation*}
and
\begin{equation*}
(L_iP_j)_{p+1,q+1} =-e_{\omega_2^{i,p}+1}^Te_{\omega_1^{j,q}+1} =
\begin{cases}
-1,&\text{if }\omega_2^{i,p}=\omega_1^{j,q},\\
0,&\text{otherwise}
\end{cases}=-(H_{i,j})_{p,q}.
\end{equation*}
Thus
\begin{equation*}
L_iP_j=
\begin{pmatrix}
b&\mathbf1_k^T\\
-\mathbf1_k&-H_{i,j}
\end{pmatrix}=B_{i,j}.
\end{equation*}
Using \(\rho(XY)=\rho(YX)\) for rectangular matrices of compatible sizes, we obtain
\begin{equation*}
\begin{aligned}
\rho\left(A_{\mathcal F_{i_1}}\cdots A_{\mathcal F_{i_n}}\right) &=\rho\left(P_{i_1}L_{i_1}\cdots P_{i_n}L_{i_n}\right)=\rho\left((L_{i_1}P_{i_2})\cdots(L_{i_{n-1}}P_{i_n})(L_{i_n}P_{i_1})\right)\\
&=\rho\left(B_{i_1,i_2}\cdots B_{i_{n-1},i_n}B_{i_n,i_1}\right).
\end{aligned}
\end{equation*}
This completes the proof.
\end{proof}

\begin{proof}[Proof of Theorem \ref{thm:FPb=2}]
Take $k=1$.
Then $H_{i,j}=(h_{i,j})$ with $h_{i,j}\in\{0,1\}$ for all $i,j\in\{1,2\}$.
For any $i,j\in\{1,2\}$, let
\begin{equation}\label{eq:Mhij}
M_{h_{i,j}}:=T_2^{-1}B_{i,j}T_2
=T_2^{-1}\begin{pmatrix}b&1\\-1&-h_{i,j}\end{pmatrix}T_2
=\begin{pmatrix}b-1&1\\b-2+h_{i,j}&1-h_{i,j}\end{pmatrix},
\end{equation}
where $T_2$ is defined in \eqref{eq:T}.
It follows from Proposition \ref{prop:finite-overlap} that
\begin{equation}\label{eq:FP-cyclic-product}
\rho\left(A_{\mathcal F_{i_1}}\cdots A_{\mathcal F_{i_n}}\right)
=\rho\left(M_{h_{i_1,i_2}}\cdots M_{h_{i_{n-1},i_n}}M_{h_{i_n,i_1}}\right)\quad \forall n\in\N \quad \forall i_1,\ldots,i_n\in\{1,2\}.
\end{equation}

If $h_{i,j}=0$ for all $i,j\in\{1,2\}$, then by \eqref{eq:FP-cyclic-product}, we have
\begin{equation*}
\rho\left(A_{\mathcal F_{i_1}}\cdots A_{\mathcal F_{i_n}}\right)
=\rho(M_0^n)=\rho(M_0)^n
\quad\forall\,n\in\N,\quad i_1,\ldots,i_n\in\{1,2\}.
\end{equation*}
Hence, by the Berger--Wang formula, we obtain
\begin{equation*}
\widehat\rho(\{A_{\mathcal F_1},A_{\mathcal F_2}\})=\sup_{n\in\N}\max_{i_1,\ldots,i_n\in\{1,2\}}
\rho\left(A_{\mathcal F_{i_1}}\cdots A_{\mathcal F_{i_n}}\right)^{1/n}=\rho(M_0)=\rho(A_{\mathcal F_1}).\end{equation*}

Otherwise, we can choose $p,q\in\{1,2\}$ such that
\begin{equation}\label{eq:set of max}
h_{p,q}+h_{q,p}
=\max_{i,j\in\{1,2\}}(h_{i,j}+h_{j,i})\ge1,
\qquad h_{q,p}\geq h_{p,q}.
\end{equation}
Note that $h_{i,j}\in\{0,1\}$ for all $i,j\in\{1,2\}$.
Then $h_{q,p}=1$.
Recall that $\lambda_{2,b}$ is the largest real root of $x^2-(b-1)(x+1)=0$.
Then $\rho(M_1)=\lambda_{2,b}$. 
By \eqref{eq:Mhij}, we have
\begin{equation*}
M_{h_{p,q}}M_1
=\begin{pmatrix}b(b-1)&b-1\\(b-1)^2&b-2+h_{p,q}\end{pmatrix}
\le M_1^2.
\end{equation*}
It follows that $\lambda:=\rho(M_{h_{p,q}}M_1)^{1/2}\le\lambda_{2,b}$ and $M_{h_{p,q}}M_1$ is irreducible. By the Perron--Frobenius theorem there exists
$\mathbf v=(v_1,v_2)^{\mathsf T}>0$ such that $M_{h_{p,q}}M_1\mathbf v=\lambda^2\mathbf v$. 
Then
\begin{equation*}
(b-1)(bv_1+v_2)=b(b-1)v_1+(b-1)v_2=\lambda^2v_1\le(b-1)(\lambda+1)v_1,
\end{equation*}
where the inequality follows from $\lambda^2\le(b-1)(\lambda+1)$ since $0<\lambda\le\lambda_{2,b}$.
It follows that 
\begin{equation}\label{eq:M0leqlamv1}
  (b-1)v_1+v_2\le\lambda v_1.
\end{equation}
Since $M_{h_{p,q}}M_1\mathbf v=\lambda^2\mathbf v$ and $h_{p,q}\in \left\{0,1\right\}$, we have
\begin{equation*}
\lambda^2(v_1-v_2)=\lambda^2(1,-1)\mathbf v=(1,-1)M_{h_{p,q}}M_1\mathbf v
=(b-1)v_1+(1-h_{p,q})v_2\le\lambda v_1,
\end{equation*}
which gives $\lambda v_1-v_1\le\lambda v_2$.
Together with \eqref{eq:M0leqlamv1}, it follows that
\begin{equation}\label{eq:M0v}
M_0\mathbf v
=\bigl((b-1)v_1+v_2,(b-2)v_1+v_2\bigr)^{\mathsf T}
\le\bigl(\lambda v_1,\lambda v_1-v_1\bigr)^{\mathsf T}\leq \lambda(v_1,v_2)^{\mathsf T}
=\lambda\mathbf v.
\end{equation}
We claim that
$$\rho(M_{h_{i_1,i_2}}\cdots M_{h_{i_{n-1},i_n}}M_{h_{i_n,i_1}})
\le\lambda^n \quad\forall\,n\in\N,\quad i_1,\ldots,i_n\in\{1,2\}.$$

If $h_{p,q}=1$, then $\lambda=\lambda_{2,b}$ and, by \eqref{eq:Mhij}, we have
\begin{equation*}
(b-1)(M_1+I_2)\mathbf v=M_1^2\mathbf v=\lambda^2\mathbf v=(b-1)(\lambda+1)\mathbf v,
\end{equation*}
where $I_2$ denotes the $2\times2$ identity matrix.
Thus $M_1\mathbf v=\lambda\mathbf v$.
By \eqref{eq:M0v}, it follows that
\begin{equation*}
M_{h_{i_1,i_2}}\cdots M_{h_{i_{n-1},i_n}}M_{h_{i_n,i_1}}\mathbf v
\le\lambda^n\mathbf v \quad\forall\,n\in\N,\quad i_1,\ldots,i_n\in\{1,2\}.
\end{equation*}
Since $\mathbf v>0$, the claim follows from the Collatz--Wielandt inequality \cite[Theorem~8.1.26]{Horn-Johnson-2013}.

If $h_{p,q}=0$, then $M_0M_1\mathbf v=\lambda^2\mathbf v$.
By \eqref{eq:set of max}, we have $2h_{i,i}\le h_{p,q}+h_{q,p}=1$ for all $i\in\{1,2\}$.
Since $h_{i,j}\in\{0,1\}$ for all $i,j\in\{1,2\}$, it follows that $h_{p,q}=h_{1,1}=h_{2,2}=0$.
Hence
\begin{equation}\label{eq:mo=0}
M_{h_{i,q}}M_{h_{q,p}}\mathbf v=M_0M_1\mathbf v=\lambda^2\mathbf v
\quad\forall\,i\in\{1,2\}.
\end{equation}
Since the spectral radius is invariant under cyclic permutations, we may assume that $h_{i_1,i_2}=0$.
By \eqref{eq:M0v} and \eqref{eq:mo=0}, we have
\begin{equation*}
M_{h_{i_1,i_2}}\cdots M_{h_{i_{n-1},i_n}}M_{h_{i_n,i_1}}\mathbf v
\le\lambda^n\mathbf v.
\end{equation*}
Since $\mathbf v>0$, the claim follows from the Collatz--Wielandt inequality \cite[Theorem~8.1.26]{Horn-Johnson-2013}.

By the claim and \eqref{eq:FP-cyclic-product}, it follows that
\begin{equation*}
\rho(A_{\mathcal F_{i_1}}\cdots A_{\mathcal F_{i_n}})=\rho(M_{h_{i_1,i_2}}\cdots M_{h_{i_{n-1},i_n}}M_{h_{i_n,i_1}})
\le\lambda^n \quad\forall\,n\in\N,\quad i_1,\ldots,i_n\in\{1,2\}.
\end{equation*}
Since $h_{q,p}=1$, by the Berger--Wang formula and \eqref{eq:FP-cyclic-product}, we obtain
\begin{equation*}
\widehat\rho(\{A_{\mathcal F_1},A_{\mathcal F_2}\})
\le\lambda=\rho(M_{h_{p,q}}M_1)^{1/2}
=\rho\left(A_{\mathcal F_p}A_{\mathcal F_q}\right)^{1/2}
\le\widehat\rho(\{A_{\mathcal F_1},A_{\mathcal F_2}\}).
\end{equation*}
This completes the proof.
\end{proof}

By Proposition \ref{prop:finite-overlap} and the Berger--Wang formula, we obtain
\begin{equation}\label{eq:overlap-JSR}
\widehat\rho(\{A_{\mathcal F_1},A_{\mathcal F_2}\})=\sup_{n\ge1}\max_{i_1,\ldots,i_n\in\{1,2\}}\rho\left(B_{i_1,i_2}\cdots B_{i_{n-1},i_n}B_{i_n,i_1}\right)^{1/n}.
\end{equation}
Thus $\{A_{\mathcal F_1},A_{\mathcal F_2}\}$ has the finiteness property if and only if  the supremum in \eqref{eq:overlap-JSR} is attained.
For \(k=1\), Theorem \ref{thm:FPb=2} shows that the supremum in \eqref{eq:overlap-JSR} is attained for some \(n\le2\).
For every sufficiently large $k$, however, there exist $b\in\N_{\ge2}$ and $\mathcal F_1,\mathcal F_2\subseteq D_b^2$ with $|\mathcal F_1|=|\mathcal F_2|=k$ for which the supremum in \eqref{eq:overlap-JSR} is not attained.

Indeed, by Li's counterexample \cite{Li-2026}, there exist
$d\in\N_{\geq2}$ and $W_1,W_2\in\{0,1\}^{d\times d}$
such that the pair $\{W_1,W_2\}$ fails to have the finiteness property.
Fix $k\in\N_{\geq16d^2}$ and set $b=\lceil\sqrt{k+d^2}\rceil\geq4d+1$.
Then
\begin{equation*}
0\leq b^2-k-d^2\leq b^2-k-\|W_i\|\leq b^2-k<d^2+2b-1\le\frac{(b-d)(b-d-1)}2\quad\forall i\in\{1,2\}.
\end{equation*}
Thus, for each $i\in\{1,2\}$, we can choose a strictly upper triangular matrix $U_i\in\{0,1\}^{(b-d)\times(b-d)}$ such that $\|U_i\|=b^2-k-\|W_i\|$.
By \eqref{eq:adjacency}, there exists $\mathcal F_i\subseteq D_b^2$ such that $A_{\mathcal F_i}=\operatorname{diag}(W_i,U_i)$ and
\begin{equation*}
|\mathcal F_i|=(d^2-\|W_i\|)+2d(b-d)+((b-d)^2-\|U_i\|)=b^2-\|W_i\|-\|U_i\|=k\quad\forall i\in\{1,2\}.
\end{equation*}
For any $n\in\N$ and $i_1,\ldots,i_n\in\{1,2\}$, since $\rho(\prod_{j=1}^n U_{i_j})=0$, by Proposition \ref{prop:finite-overlap} we have
\begin{equation*}
\rho\left(B_{i_1,i_2}\cdots B_{i_{n-1},i_n}B_{i_n,i_1}\right)=\rho\left(A_{\mathcal F_{i_1}}\cdots A_{\mathcal F_{i_n}}\right)=\rho\left(W_{i_1}\cdots W_{i_n}\right).
\end{equation*}
Note that $\rho(W_{i_1}\cdots W_{i_n})^{1/n}$ is algebraic since the matrices have integer entries.
Hence, by the Berger--Wang formula and the transcendence of $\widehat\rho(\{W_1,W_2\})$, we obtain
\begin{equation*}
\widehat\rho(\{A_{\mathcal F_1},A_{\mathcal F_2}\})=\widehat\rho(\{W_1,W_2\})>\rho\left(W_{i_1}\cdots W_{i_n}\right)^{1/n}=\rho\left(B_{i_1,i_2}\cdots B_{i_{n-1},i_n}B_{i_n,i_1}\right)^{1/n}.
\end{equation*}
This leads to the following question.

\begin{question}\label{ques:uniform-FP}
\begin{enumerate}[{\rm(i)}]
  \item For which $k\in\N$ does the pair $\{A_{\mathcal F_1},A_{\mathcal F_2}\}$ have the finiteness property for all $b\in\N_{\ge2}$ and $\mathcal F_1,\mathcal F_2\subseteq D_b^2$ with $|\mathcal F_1|=|\mathcal F_2|=k$?
 \item If the finiteness property in {\rm(i)} fails for some $k\in\N$, does it also fail for $k+1$?
  \item For which $k\in\N$ does there exist $\ell(k)\in\N$ such that for all $b\in\N_{\ge2}$ and $\mathcal F_1,\mathcal F_2\subseteq D_b^2$ with $|\mathcal F_1|=|\mathcal F_2|=k$,
\begin{equation*}
\widehat\rho(\{A_{\mathcal F_1},A_{\mathcal F_2}\})=\max_{1\le n\le\ell(k)} \max_{i_1,i_2,\ldots,i_n\in\{1,2\}} \rho\left( A_{\mathcal F_{i_1}}A_{\mathcal F_{i_2}}\cdots A_{\mathcal F_{i_n}} \right)^{1/n}?
\end{equation*}
\end{enumerate}
\end{question}

\section*{Acknowledgements}
The author is deeply grateful to her supervisor, Derong Kong, for his guidance and encouragement throughout this research.
In particular, the author would like to thank him for suggesting the study of the Assouad and lower spectra of survivor sets.
The author is also grateful to Zhiqiang Wang for helpful discussions.

\end{document}